\documentclass[11pt, reqno]{amsart}
\usepackage{indentfirst, amssymb, amsmath, amsthm, mathrsfs, setspace, enumerate}
\usepackage[bookmarksnumbered, colorlinks, plainpages]{hyperref}
\usepackage{cite}
\usepackage{booktabs}
\usepackage{xcolor}
\usepackage{tikz}
\usepackage{float}
\usetikzlibrary{arrows.meta, positioning, shapes.geometric, calc, decorations.pathreplacing, fit, backgrounds}
\usetikzlibrary{fadings}
\usepackage{pgfplots}
\pgfplotsset{compat=1.16}
\usepackage[most]{tcolorbox}

\definecolor{navy}{RGB}{20,45,110}
\definecolor{crimson}{RGB}{170,30,50}
\definecolor{teal}{RGB}{0,115,115}
\definecolor{sand}{RGB}{245,238,220}

\newtheorem*{quesA}{Question A}
\newtheorem*{quesB}{Question B}

\newtheorem{theo}{Theorem}[section]
\newtheorem{lem}{Lemma}[section]

\newtheorem{rem}{Remark}[section]

\newcommand{\ol}{\overline}
\newcommand{\be}{\begin{equation}}
	\newcommand{\ee}{\end{equation}}
\newcommand{\bea}{\begin{eqnarray}}
	\newcommand{\eea}{\end{eqnarray}}

\numberwithin{equation}{section}

\pgfplotsset{spacefig/.style={axis lines=none, clip=false,
		every axis plot/.append style={line join=round}}}
\newcommand{\ovalO}{%
  (0.679,0.000) (0.674,0.055) (0.657,0.108) (0.633,0.158) (0.604,0.205) (0.570,0.249)
  (0.533,0.291) (0.493,0.329) (0.451,0.365) (0.405,0.397) (0.357,0.425) (0.307,0.449)
  (0.256,0.469) (0.202,0.485) (0.148,0.495) (0.093,0.500) (0.037,0.500) (-0.018,0.495)
  (-0.073,0.484) (-0.126,0.468) (-0.177,0.446) (-0.225,0.419) (-0.270,0.386) (-0.312,0.349)
  (-0.349,0.308) (-0.381,0.263) (-0.408,0.215) (-0.430,0.163) (-0.445,0.110) (-0.455,0.055)
  (-0.458,0.000) (-0.455,-0.055) (-0.445,-0.110) (-0.430,-0.163) (-0.408,-0.215) (-0.381,-0.263)
  (-0.349,-0.308) (-0.312,-0.349) (-0.270,-0.386) (-0.225,-0.419) (-0.177,-0.446) (-0.126,-0.468)
  (-0.073,-0.484) (-0.018,-0.495) (0.037,-0.500) (0.093,-0.500) (0.148,-0.495) (0.202,-0.485)
  (0.256,-0.469) (0.307,-0.449) (0.357,-0.425) (0.405,-0.397) (0.451,-0.365) (0.493,-0.329)
  (0.533,-0.291) (0.570,-0.249) (0.604,-0.205) (0.633,-0.158) (0.657,-0.108) (0.674,-0.055)
  (0.679,0.000)}
\newcommand{\ovalU}{%
  (1.114,0.139) (1.123,0.132) (1.133,0.130) (1.144,0.130) (1.154,0.135) (1.163,0.142)
  (1.168,0.152) (1.169,0.163) (1.167,0.174) (1.161,0.183) (1.152,0.190) (1.142,0.193)
  (1.131,0.192) (1.121,0.187) (1.113,0.180) (1.107,0.170) (1.106,0.159) (1.108,0.148)
  (1.114,0.139)}
\newcommand{\ovalL}{%
  (1.114,-0.139) (1.123,-0.132) (1.133,-0.130) (1.144,-0.130) (1.154,-0.135) (1.163,-0.142)
  (1.168,-0.152) (1.169,-0.163) (1.167,-0.174) (1.161,-0.183) (1.152,-0.190) (1.142,-0.193)
  (1.131,-0.192) (1.121,-0.187) (1.113,-0.180) (1.107,-0.170) (1.106,-0.159) (1.108,-0.148)
  (1.114,-0.139)}
\newcommand{\stepbox}[4]{%
	\fill[#4!80!black] (#2,0)--(#2+0.32,0.24)--(#2+0.32,#3+0.24)--(#2,#3)--cycle;
	\fill[#4!25!white] (#1,#3)--(#1+0.32,#3+0.24)--(#2+0.32,#3+0.24)--(#2,#3)--cycle;
	\fill[#4!60!white] (#1,0)--(#2,0)--(#2,#3)--(#1,#3)--cycle;
	\draw[#4!60!black, thin] (#1,0)--(#2,0)--(#2,#3)--(#1,#3)--cycle;
	\draw[#4!60!black, thin] (#1,#3)--(#1+0.32,#3+0.24)--(#2+0.32,#3+0.24)--(#2,#3);
}
\begin{document}

\title[C\MakeLowercase {haracterizing of unique range sets......}]{\LARGE
C\Large\MakeLowercase {haracterizing of unique range sets of meromorphic functions in several complex variables}}

\author[S. M\MakeLowercase{ajumder}, A. B\MakeLowercase{anerjee and} S. P\MakeLowercase{anja}]{S\MakeLowercase{ujoy} M\MakeLowercase{ajumder}$^{1}$, A\MakeLowercase{bhijit} B\MakeLowercase{anerjee$^{2}$ and} S\MakeLowercase{hantanu} P\MakeLowercase{anja}$^{3}$$^{*}$}
\address{$^{1}$ Department of Mathematics, Raiganj University, Raiganj, West Bengal-733134, India.}
\email{sm05math@gmail.com, sjm@raiganjuniversity.ac.in}

\address{$^{2}$ Department of Mathematics, University of Kalyani, West Bengal 741235, India.}
\email{abanerjee\_kal@yahoo.co.in, abanerjeekal@gmail.com}

\address{$^{3}$ Department of Mathematics, University of Kalyani, West Bengal 741235, India.}
\email{panjasantu07@gmail.com, shantanumath26@klyuniv.ac.in}

\renewcommand{\thefootnote}{}
\footnote{*\emph{Corresponding Author}: Shantanu Panja.}

\renewcommand{\thefootnote}{\arabic{footnote}}
\setcounter{footnote}{0}
\maketitle
 
\begin{abstract}
	We show that there exist finite sets $S_1,S_2\subset\mathbb{P}^1$ with $|S_1|=1$ and $|S_2|=8$ such that any two non-constant meromorphic functions $f,g$ on $\mathbb{C}^n$ satisfying $E_f(S_j)=E_g(S_j)$ for $j=1,2$ must be identical. For $n=1$, this improves the known nine-point result of Fang and Guo to eight points. We also prove a variant in which the poles are shared ignoring multiplicities, at the cost of one extra point ($|S_2|=9$).
	\end{abstract}

	\section{{\bf Introduction}}
	
	\noindent
	One of the most striking facts in complex analysis is that just a handful of well-chosen points can completely define a meromorphic function:	Nevanlinna's celebrated five-value and four-value theorems show that a non-constant meromorphic
	function in $\mathbb C$ is determined by the inverse images of five points (ignoring multiplicities),
	or of four points counting multiplicities. The \emph{set-sharing} problem asks the sharper question:
	\emph{how little information is needed if we are allowed to choose the values cleverly and
		group them into sets?}

	\medskip
	\noindent
	Let $f$ and $g$ be non-constant meromorphic functions in $\mathbb C$ and let $S$ be a finite subset
	of $\mathbb P^1=\mathbb C\cup\{\infty\}$. We say that $f$ and $g$ \emph{share $S$ ignoring multiplicities}
	(IM) if $f^{-1}(S)=g^{-1}(S)$ as point sets, and \emph{share $S$ counting multiplicities} (CM) if the
	multiplicities also agree. The goal of the theory is to find sets $S$, as small and as explicit as possible,
	for which sharing forces $f\equiv g$. Such sets are called \emph{unique range sets}; their study
	is intimately connected with uniqueness polynomials, normal families, and the solution theory of
	functional and differential(-difference) equations.

	\subsection*{A question of Gross and the race to shrink the sets}
	
	\noindent
	In 1976, Gross \cite{FG1} posed the following question.
	
	\begin{quesA}\emph{\cite[Question 6]{FG1}} Can one find two finite sets $S_j\;(j = 1,2)$ such that any two
		non-constant entire functions $f$ and $g$ in $\mathbb{C}$ satisfying $E_f(S_j)=E_g(S_j)$
		for $j = 1, 2$ must be identical?
	\end{quesA}
	
	\noindent
	Gross also asked how large such sets must be. Yi \cite{YI-1998} and, independently, Fang and Xu
	\cite{Fang-Xu-1998} answered Question~A affirmatively. The natural next step is to pass from entire to
	meromorphic functions.
	
	\begin{quesB}
		Can one find two finite sets $S_j$ ($j = 1, 2$) such that any two non-constant meromorphic functions
		$f$ and $g$ in $\mathbb{C}$ satisfying $E_f(S_j) = E_g(S_j)$ for $j = 1, 2$ must be identical?
	\end{quesB}
	
	\noindent
	Question~B was settled in the affirmative by Yi \cite{YI-1994}, with $|S_1|=2$ and $|S_2|=9$. Li and Yang
	\cite{Li-Yang-1996} then took $S_1=\{\infty\}$ and $|S_2|=15$, and Fang and Guo \cite{Fang-Guo-1997}
	sharpened this to $S_1=\{\infty\}$ and $|S_2|=9$. Since then the size of the second set has been the
	benchmark of the problem (see Table~\ref{tab:compare}).

	\begin{table}[h]
		\centering
		\renewcommand{\arraystretch}{1.25}
		\begin{tabular}{@{}lccc@{}}
			\toprule
			Result & $|S_1|$ & $|S_2|$ & Domain \\ \midrule
			Yi \cite{YI-1994}                    & $2$            & $9$  & $\mathbb C$ \\
			Li--Yang \cite{Li-Yang-1996}         & $1$ ($\{\infty\}$) & $15$ & $\mathbb C$ \\
			Fang--Guo \cite{Fang-Guo-1997}       & $1$ ($\{\infty\}$) & $9$  & $\mathbb C$ \\
			\textbf{Theorem~\ref{t2.2}}          & $\mathbf 1$ ($\{\infty\}$) & $\mathbf 8$ & $\mathbb C^n$ \\
			\bottomrule
		\end{tabular}
		\caption{Unique range set pairs for non-constant meromorphic functions. The present theorem
			reduces the size to $8$ and works in all dimensions.}
		\label{tab:compare}
	\end{table}
	
	\subsection*{From one variable to several variables}
	
\begin{figure}[H]
	\centering
	\begin{tikzpicture}
		\begin{axis}[spacefig, name=ball, width=9.5cm, view={26}{18}, axis equal image,
			xmin=-1.75, xmax=1.75, ymin=-1.75, ymax=1.75, zmin=-1.6, zmax=1.6]
			\addplot3[surf, z buffer=sort, shader=faceted interp, opacity=0.16, line width=0.1pt, faceted color=navy!55, point meta=z,
			colormap={g}{color=(navy!55) color=(navy!8)}, domain=0:360, y domain=-90:90, samples=25, samples y=13]
			({1.6*cos(x)*cos(y)},{1.6*sin(x)*cos(y)},{1.6*sin(y)});
			\addplot3[black, thick] coordinates {(-2.15,0,0) (-1.00,0,0)};
			\addplot3[surf, z buffer=sort, shader=faceted interp, line width=0.12pt, faceted color=crimson!70!black, opacity=0.80, mesh/cols=31,
			point meta=x, colormap={c}{color=(crimson!35) color=(crimson!85)}] coordinates {
  (-1.00,0.00,0.00) (-1.00,0.00,0.00) (-1.00,0.00,0.00) (-1.00,0.00,0.00) (-1.00,0.00,0.00) (-1.00,0.00,0.00)
  (-1.00,0.00,0.00) (-1.00,0.00,0.00) (-1.00,0.00,0.00) (-1.00,0.00,0.00) (-1.00,0.00,0.00) (-1.00,0.00,0.00)
  (-1.00,0.00,0.00) (-1.00,0.00,0.00) (-1.00,0.00,0.00) (-1.00,0.00,0.00) (-1.00,0.00,0.00) (-1.00,0.00,0.00)
  (-1.00,0.00,0.00) (-1.00,0.00,0.00) (-1.00,0.00,0.00) (-1.00,0.00,0.00) (-1.00,0.00,0.00) (-1.00,0.00,0.00)
  (-1.00,0.00,0.00) (-1.00,0.00,0.00) (-1.00,0.00,0.00) (-1.00,0.00,0.00) (-1.00,0.00,0.00) (-1.00,0.00,0.00)
  (-1.00,0.00,0.00) (-0.91,0.28,0.00) (-0.92,0.27,0.06) (-0.92,0.25,0.11) (-0.93,0.22,0.16) (-0.95,0.18,0.20)
  (-0.96,0.13,0.23) (-0.98,0.08,0.24) (-0.99,0.03,0.25) (-1.01,-0.03,0.25) (-1.02,-0.08,0.23) (-1.04,-0.12,0.20)
  (-1.05,-0.15,0.17) (-1.05,-0.18,0.13) (-1.06,-0.19,0.09) (-1.06,-0.20,0.04) (-1.06,-0.20,0.00) (-1.06,-0.20,-0.04)
  (-1.06,-0.19,-0.09) (-1.05,-0.18,-0.13) (-1.05,-0.15,-0.17) (-1.04,-0.12,-0.20) (-1.02,-0.08,-0.23) (-1.01,-0.03,-0.25)
  (-0.99,0.03,-0.25) (-0.98,0.08,-0.24) (-0.96,0.13,-0.23) (-0.95,0.18,-0.20) (-0.93,0.22,-0.16) (-0.92,0.25,-0.11)
  (-0.92,0.27,-0.06) (-0.91,0.28,0.00) (-0.84,0.56,0.00) (-0.84,0.55,0.12) (-0.86,0.51,0.23) (-0.88,0.44,0.32)
  (-0.90,0.36,0.40) (-0.93,0.26,0.45) (-0.96,0.16,0.49) (-0.99,0.05,0.50) (-1.01,-0.05,0.49) (-1.04,-0.15,0.46)
  (-1.07,-0.24,0.41) (-1.09,-0.30,0.34) (-1.10,-0.35,0.26) (-1.11,-0.38,0.17) (-1.12,-0.40,0.09) (-1.12,-0.41,0.00)
  (-1.12,-0.40,-0.09) (-1.11,-0.38,-0.17) (-1.10,-0.35,-0.26) (-1.09,-0.30,-0.34) (-1.07,-0.24,-0.41) (-1.04,-0.15,-0.46)
  (-1.01,-0.05,-0.49) (-0.99,0.05,-0.50) (-0.96,0.16,-0.49) (-0.93,0.26,-0.45) (-0.90,0.36,-0.40) (-0.88,0.44,-0.32)
  (-0.86,0.51,-0.23) (-0.84,0.55,-0.12) (-0.84,0.56,0.00) (-0.79,0.84,0.00) (-0.79,0.82,0.17) (-0.81,0.76,0.34)
  (-0.84,0.66,0.48) (-0.87,0.53,0.59) (-0.91,0.39,0.68) (-0.95,0.24,0.73) (-0.98,0.08,0.75) (-1.02,-0.08,0.74)
  (-1.05,-0.23,0.69) (-1.09,-0.35,0.61) (-1.12,-0.46,0.51) (-1.14,-0.53,0.38) (-1.16,-0.58,0.26) (-1.17,-0.60,0.13)
  (-1.17,-0.61,0.00) (-1.17,-0.60,-0.13) (-1.16,-0.58,-0.26) (-1.14,-0.53,-0.38) (-1.12,-0.46,-0.51) (-1.09,-0.35,-0.61)
  (-1.05,-0.23,-0.69) (-1.02,-0.08,-0.74) (-0.98,0.08,-0.75) (-0.95,0.24,-0.73) (-0.91,0.39,-0.68) (-0.87,0.53,-0.59)
  (-0.84,0.66,-0.48) (-0.81,0.76,-0.34) (-0.79,0.82,-0.17) (-0.79,0.84,0.00) (-0.76,1.12,0.00) (-0.77,1.09,0.23)
  (-0.79,1.01,0.45) (-0.83,0.88,0.64) (-0.87,0.71,0.79) (-0.91,0.52,0.90) (-0.95,0.32,0.97) (-0.98,0.11,1.00)
  (-1.02,-0.10,0.99) (-1.05,-0.30,0.93) (-1.09,-0.47,0.82) (-1.13,-0.61,0.67) (-1.16,-0.71,0.51) (-1.19,-0.77,0.34)
  (-1.21,-0.80,0.17) (-1.21,-0.82,0.00) (-1.21,-0.80,-0.17) (-1.19,-0.77,-0.34) (-1.16,-0.71,-0.51) (-1.13,-0.61,-0.67)
  (-1.09,-0.47,-0.82) (-1.05,-0.30,-0.93) (-1.02,-0.10,-0.99) (-0.98,0.11,-1.00) (-0.95,0.32,-0.97) (-0.91,0.52,-0.90)
  (-0.87,0.71,-0.79) (-0.83,0.88,-0.64) (-0.79,1.01,-0.45) (-0.77,1.09,-0.23) (-0.76,1.12,0.00) (-0.77,1.40,0.00)
  (-0.78,1.37,0.29) (-0.80,1.27,0.56) (-0.84,1.10,0.80) (-0.89,0.89,0.99) (-0.93,0.65,1.13) (-0.97,0.39,1.21)
  (-0.99,0.13,1.25) (-1.01,-0.13,1.23) (-1.04,-0.38,1.16) (-1.08,-0.59,1.02) (-1.13,-0.76,0.84) (-1.17,-0.88,0.64)
  (-1.21,-0.96,0.43) (-1.23,-1.01,0.21) (-1.23,-1.02,0.00) (-1.23,-1.01,-0.21) (-1.21,-0.96,-0.43) (-1.17,-0.88,-0.64)
  (-1.13,-0.76,-0.84) (-1.08,-0.59,-1.02) (-1.04,-0.38,-1.16) (-1.01,-0.13,-1.23) (-0.99,0.13,-1.25) (-0.97,0.39,-1.21)
  (-0.93,0.65,-1.13) (-0.89,0.89,-0.99) (-0.84,1.10,-0.80) (-0.80,1.27,-0.56) (-0.78,1.37,-0.29) (-0.77,1.40,0.00)};
			\addplot3[crimson!70!black, thick] coordinates {
  (-0.77,1.40,0.00) (-0.77,1.39,0.15) (-0.78,1.37,0.29) (-0.79,1.32,0.43) (-0.80,1.27,0.56) (-0.82,1.19,0.69)
  (-0.84,1.10,0.80) (-0.86,1.00,0.90) (-0.89,0.89,0.99) (-0.91,0.77,1.06) (-0.93,0.65,1.13) (-0.95,0.52,1.18)
  (-0.97,0.39,1.21) (-0.98,0.26,1.24) (-0.99,0.13,1.25) (-1.00,0.00,1.25) (-1.01,-0.13,1.23) (-1.02,-0.26,1.20)
  (-1.04,-0.38,1.16) (-1.06,-0.49,1.10) (-1.08,-0.59,1.02) (-1.10,-0.68,0.94) (-1.13,-0.76,0.84) (-1.15,-0.83,0.74)
  (-1.17,-0.88,0.64) (-1.19,-0.93,0.53) (-1.21,-0.96,0.43) (-1.22,-0.99,0.32) (-1.23,-1.01,0.21) (-1.23,-1.02,0.11)
  (-1.23,-1.02,0.00) (-1.23,-1.02,-0.11) (-1.23,-1.01,-0.21) (-1.22,-0.99,-0.32) (-1.21,-0.96,-0.43) (-1.19,-0.93,-0.53)
  (-1.17,-0.88,-0.64) (-1.15,-0.83,-0.74) (-1.13,-0.76,-0.84) (-1.10,-0.68,-0.94) (-1.08,-0.59,-1.02) (-1.06,-0.49,-1.10)
  (-1.04,-0.38,-1.16) (-1.02,-0.26,-1.20) (-1.01,-0.13,-1.23) (-1.00,0.00,-1.25) (-0.99,0.13,-1.25) (-0.98,0.26,-1.24)
  (-0.97,0.39,-1.21) (-0.95,0.52,-1.18) (-0.93,0.65,-1.13) (-0.91,0.77,-1.06) (-0.89,0.89,-0.99) (-0.86,1.00,-0.90)
  (-0.84,1.10,-0.80) (-0.82,1.19,-0.69) (-0.80,1.27,-0.56) (-0.79,1.32,-0.43) (-0.78,1.37,-0.29) (-0.77,1.39,-0.15)
  (-0.77,1.40,0.00)};
			\addplot3[black, thick] coordinates {(-1.00,0,0) (0.25,0,0)};
			\addplot3[surf, z buffer=sort, shader=faceted interp, line width=0.12pt, faceted color=teal!70!black, opacity=0.80, mesh/cols=31,
			point meta=x, colormap={c}{color=(teal!35) color=(teal!85)}] coordinates {
  (0.25,0.00,0.00) (0.25,0.00,0.00) (0.25,0.00,0.00) (0.25,0.00,0.00) (0.25,0.00,0.00) (0.25,0.00,0.00)
  (0.25,0.00,0.00) (0.25,0.00,0.00) (0.25,0.00,0.00) (0.25,0.00,0.00) (0.25,0.00,0.00) (0.25,0.00,0.00)
  (0.25,0.00,0.00) (0.25,0.00,0.00) (0.25,0.00,0.00) (0.25,0.00,0.00) (0.25,0.00,0.00) (0.25,0.00,0.00)
  (0.25,0.00,0.00) (0.25,0.00,0.00) (0.25,0.00,0.00) (0.25,0.00,0.00) (0.25,0.00,0.00) (0.25,0.00,0.00)
  (0.25,0.00,0.00) (0.25,0.00,0.00) (0.25,0.00,0.00) (0.25,0.00,0.00) (0.25,0.00,0.00) (0.25,0.00,0.00)
  (0.25,0.00,0.00) (0.28,0.32,0.00) (0.28,0.31,0.07) (0.28,0.29,0.13) (0.27,0.26,0.19) (0.27,0.21,0.24)
  (0.26,0.16,0.28) (0.25,0.10,0.30) (0.24,0.03,0.32) (0.23,-0.03,0.32) (0.22,-0.10,0.30) (0.21,-0.16,0.28)
  (0.20,-0.21,0.24) (0.20,-0.26,0.19) (0.19,-0.29,0.13) (0.18,-0.31,0.07) (0.18,-0.32,0.00) (0.18,-0.31,-0.07)
  (0.19,-0.29,-0.13) (0.20,-0.26,-0.19) (0.20,-0.21,-0.24) (0.21,-0.16,-0.28) (0.22,-0.10,-0.30) (0.23,-0.03,-0.32)
  (0.24,0.03,-0.32) (0.25,0.10,-0.30) (0.26,0.16,-0.28) (0.27,0.21,-0.24) (0.27,0.26,-0.19) (0.28,0.29,-0.13)
  (0.28,0.31,-0.07) (0.28,0.32,0.00) (0.27,0.64,0.00) (0.27,0.63,0.13) (0.27,0.58,0.26) (0.26,0.52,0.38)
  (0.25,0.43,0.47) (0.24,0.32,0.55) (0.23,0.20,0.61) (0.21,0.07,0.64) (0.20,-0.07,0.64) (0.18,-0.20,0.61)
  (0.16,-0.32,0.55) (0.14,-0.43,0.48) (0.12,-0.52,0.38) (0.11,-0.58,0.26) (0.10,-0.62,0.13) (0.09,-0.64,0.00)
  (0.10,-0.62,-0.13) (0.11,-0.58,-0.26) (0.12,-0.52,-0.38) (0.14,-0.43,-0.48) (0.16,-0.32,-0.55) (0.18,-0.20,-0.61)
  (0.20,-0.07,-0.64) (0.21,0.07,-0.64) (0.23,0.20,-0.61) (0.24,0.32,-0.55) (0.25,0.43,-0.47) (0.26,0.52,-0.38)
  (0.27,0.58,-0.26) (0.27,0.63,-0.13) (0.27,0.64,0.00) (0.22,0.96,0.00) (0.22,0.94,0.20) (0.22,0.88,0.39)
  (0.22,0.78,0.56) (0.21,0.64,0.71) (0.20,0.48,0.83) (0.18,0.30,0.91) (0.16,0.10,0.95) (0.15,-0.10,0.95)
  (0.13,-0.30,0.91) (0.11,-0.48,0.83) (0.08,-0.64,0.71) (0.05,-0.78,0.56) (0.02,-0.88,0.39) (0.00,-0.94,0.20)
  (-0.01,-0.95,0.00) (0.00,-0.94,-0.20) (0.02,-0.88,-0.39) (0.05,-0.78,-0.56) (0.08,-0.64,-0.71) (0.11,-0.48,-0.83)
  (0.13,-0.30,-0.91) (0.15,-0.10,-0.95) (0.16,0.10,-0.95) (0.18,0.30,-0.91) (0.20,0.48,-0.83) (0.21,0.64,-0.71)
  (0.22,0.78,-0.56) (0.22,0.88,-0.39) (0.22,0.94,-0.20) (0.22,0.96,0.00) (0.14,1.28,0.00) (0.14,1.25,0.27)
  (0.15,1.17,0.52) (0.16,1.03,0.75) (0.15,0.86,0.95) (0.13,0.64,1.11) (0.11,0.40,1.22) (0.10,0.13,1.27)
  (0.09,-0.13,1.27) (0.08,-0.40,1.22) (0.06,-0.64,1.11) (0.03,-0.86,0.95) (-0.01,-1.04,0.75) (-0.05,-1.17,0.52)
  (-0.09,-1.25,0.27) (-0.10,-1.27,0.00) (-0.09,-1.25,-0.27) (-0.05,-1.17,-0.52) (-0.01,-1.04,-0.75) (0.03,-0.86,-0.95)
  (0.06,-0.64,-1.11) (0.08,-0.40,-1.22) (0.09,-0.13,-1.27) (0.10,0.13,-1.27) (0.11,0.40,-1.22) (0.13,0.64,-1.11)
  (0.15,0.86,-0.95) (0.16,1.03,-0.75) (0.15,1.17,-0.52) (0.14,1.25,-0.27) (0.14,1.28,0.00) (0.04,1.60,0.00)
  (0.05,1.56,0.33) (0.08,1.46,0.65) (0.09,1.29,0.94) (0.09,1.07,1.19) (0.07,0.80,1.38) (0.04,0.49,1.52)
  (0.02,0.17,1.59) (0.03,-0.17,1.59) (0.04,-0.49,1.52) (0.04,-0.80,1.39) (0.02,-1.07,1.19) (-0.04,-1.29,0.94)
  (-0.10,-1.46,0.65) (-0.15,-1.56,0.33) (-0.16,-1.59,0.00) (-0.15,-1.56,-0.33) (-0.10,-1.46,-0.65) (-0.04,-1.29,-0.94)
  (0.02,-1.07,-1.19) (0.04,-0.80,-1.39) (0.04,-0.49,-1.52) (0.03,-0.17,-1.59) (0.02,0.17,-1.59) (0.04,0.49,-1.52)
  (0.07,0.80,-1.38) (0.09,1.07,-1.19) (0.09,1.29,-0.94) (0.08,1.46,-0.65) (0.05,1.56,-0.33) (0.04,1.60,0.00)};
			\addplot3[teal!70!black, thick] coordinates {
  (0.04,1.60,0.00) (0.05,1.59,0.17) (0.05,1.56,0.33) (0.06,1.52,0.49) (0.08,1.46,0.65) (0.09,1.38,0.80)
  (0.09,1.29,0.94) (0.10,1.19,1.07) (0.09,1.07,1.19) (0.08,0.94,1.29) (0.07,0.80,1.38) (0.05,0.65,1.46)
  (0.04,0.49,1.52) (0.03,0.33,1.56) (0.02,0.17,1.59) (0.02,0.00,1.60) (0.03,-0.17,1.59) (0.03,-0.33,1.56)
  (0.04,-0.49,1.52) (0.04,-0.65,1.46) (0.04,-0.80,1.39) (0.03,-0.94,1.29) (0.02,-1.07,1.19) (-0.01,-1.19,1.07)
  (-0.04,-1.29,0.94) (-0.07,-1.38,0.80) (-0.10,-1.46,0.65) (-0.13,-1.52,0.49) (-0.15,-1.56,0.33) (-0.16,-1.58,0.17)
  (-0.16,-1.59,0.00) (-0.16,-1.58,-0.17) (-0.15,-1.56,-0.33) (-0.13,-1.52,-0.49) (-0.10,-1.46,-0.65) (-0.07,-1.38,-0.80)
  (-0.04,-1.29,-0.94) (-0.01,-1.19,-1.07) (0.02,-1.07,-1.19) (0.03,-0.94,-1.29) (0.04,-0.80,-1.39) (0.04,-0.65,-1.46)
  (0.04,-0.49,-1.52) (0.03,-0.33,-1.56) (0.03,-0.17,-1.59) (0.02,0.00,-1.60) (0.02,0.17,-1.59) (0.03,0.33,-1.56)
  (0.04,0.49,-1.52) (0.05,0.65,-1.46) (0.07,0.80,-1.38) (0.08,0.94,-1.29) (0.09,1.07,-1.19) (0.10,1.19,-1.07)
  (0.09,1.29,-0.94) (0.09,1.38,-0.80) (0.08,1.46,-0.65) (0.06,1.52,-0.49) (0.05,1.56,-0.33) (0.05,1.59,-0.17)
  (0.04,1.60,0.00)};
			\addplot3[black, thick] coordinates {(0.25,0,0) (1.05,0,0)};
			\addplot3[surf, z buffer=sort, shader=faceted interp, line width=0.12pt, faceted color=orange!70!black, opacity=0.80, mesh/cols=31,
			point meta=x, colormap={c}{color=(orange!35) color=(orange!85)}] coordinates {
  (1.05,0.00,0.00) (1.05,0.00,0.00) (1.05,0.00,0.00) (1.05,0.00,0.00) (1.05,0.00,0.00) (1.05,0.00,0.00)
  (1.05,0.00,0.00) (1.05,0.00,0.00) (1.05,0.00,0.00) (1.05,0.00,0.00) (1.05,0.00,0.00) (1.05,0.00,0.00)
  (1.05,0.00,0.00) (1.05,0.00,0.00) (1.05,0.00,0.00) (1.05,0.00,0.00) (1.05,0.00,0.00) (1.05,0.00,0.00)
  (1.05,0.00,0.00) (1.05,0.00,0.00) (1.05,0.00,0.00) (1.05,0.00,0.00) (1.05,0.00,0.00) (1.05,0.00,0.00)
  (1.05,0.00,0.00) (1.05,0.00,0.00) (1.05,0.00,0.00) (1.05,0.00,0.00) (1.05,0.00,0.00) (1.05,0.00,0.00)
  (1.05,0.00,0.00) (0.98,0.26,0.00) (0.98,0.26,0.05) (0.99,0.24,0.11) (0.99,0.21,0.15) (1.01,0.17,0.19)
  (1.02,0.12,0.21) (1.03,0.07,0.23) (1.05,0.02,0.23) (1.06,-0.02,0.23) (1.07,-0.07,0.21) (1.08,-0.11,0.19)
  (1.09,-0.14,0.15) (1.10,-0.16,0.12) (1.10,-0.17,0.08) (1.11,-0.18,0.04) (1.11,-0.18,0.00) (1.11,-0.18,-0.04)
  (1.10,-0.17,-0.08) (1.10,-0.16,-0.12) (1.09,-0.14,-0.15) (1.08,-0.11,-0.19) (1.07,-0.07,-0.21) (1.06,-0.02,-0.23)
  (1.05,0.02,-0.23) (1.03,0.07,-0.23) (1.02,0.12,-0.21) (1.01,0.17,-0.19) (0.99,0.21,-0.15) (0.99,0.24,-0.11)
  (0.98,0.26,-0.05) (0.98,0.26,0.00) (0.93,0.52,0.00) (0.93,0.51,0.11) (0.94,0.47,0.21) (0.95,0.41,0.30)
  (0.97,0.33,0.37) (1.00,0.24,0.42) (1.02,0.15,0.45) (1.05,0.05,0.47) (1.07,-0.05,0.46) (1.10,-0.14,0.43)
  (1.12,-0.22,0.37) (1.14,-0.28,0.31) (1.15,-0.32,0.23) (1.16,-0.35,0.15) (1.16,-0.36,0.08) (1.16,-0.37,0.00)
  (1.16,-0.36,-0.08) (1.16,-0.35,-0.15) (1.15,-0.32,-0.23) (1.14,-0.28,-0.31) (1.12,-0.22,-0.37) (1.10,-0.14,-0.43)
  (1.07,-0.05,-0.46) (1.05,0.05,-0.47) (1.02,0.15,-0.45) (1.00,0.24,-0.42) (0.97,0.33,-0.37) (0.95,0.41,-0.30)
  (0.94,0.47,-0.21) (0.93,0.51,-0.11) (0.93,0.52,0.00) (0.90,0.79,0.00) (0.90,0.77,0.16) (0.91,0.71,0.32)
  (0.94,0.62,0.45) (0.96,0.50,0.56) (0.99,0.37,0.63) (1.02,0.22,0.68) (1.06,0.07,0.70) (1.09,-0.07,0.68)
  (1.12,-0.21,0.64) (1.15,-0.32,0.56) (1.17,-0.42,0.46) (1.19,-0.48,0.35) (1.21,-0.52,0.23) (1.22,-0.54,0.12)
  (1.22,-0.55,0.00) (1.22,-0.54,-0.12) (1.21,-0.52,-0.23) (1.19,-0.48,-0.35) (1.17,-0.42,-0.46) (1.15,-0.32,-0.56)
  (1.12,-0.21,-0.64) (1.09,-0.07,-0.68) (1.06,0.07,-0.70) (1.02,0.22,-0.68) (0.99,0.37,-0.63) (0.96,0.50,-0.56)
  (0.94,0.62,-0.45) (0.91,0.71,-0.32) (0.90,0.77,-0.16) (0.90,0.79,0.00) (0.89,1.05,0.00) (0.90,1.02,0.22)
  (0.92,0.95,0.42) (0.94,0.83,0.60) (0.97,0.67,0.74) (1.01,0.49,0.85) (1.04,0.29,0.91) (1.07,0.10,0.93)
  (1.10,-0.10,0.91) (1.13,-0.28,0.85) (1.17,-0.43,0.75) (1.20,-0.55,0.62) (1.23,-0.64,0.46) (1.25,-0.69,0.31)
  (1.27,-0.72,0.15) (1.27,-0.73,0.00) (1.27,-0.72,-0.15) (1.25,-0.69,-0.31) (1.23,-0.64,-0.46) (1.20,-0.55,-0.62)
  (1.17,-0.43,-0.75) (1.13,-0.28,-0.85) (1.10,-0.10,-0.91) (1.07,0.10,-0.93) (1.04,0.29,-0.91) (1.01,0.49,-0.85)
  (0.97,0.67,-0.74) (0.94,0.83,-0.60) (0.92,0.95,-0.42) (0.90,1.02,-0.22) (0.89,1.05,0.00) (0.92,1.31,0.00)
  (0.92,1.28,0.27) (0.94,1.18,0.53) (0.96,1.03,0.75) (1.00,0.84,0.93) (1.03,0.61,1.06) (1.07,0.37,1.13)
  (1.09,0.12,1.16) (1.12,-0.12,1.14) (1.14,-0.35,1.06) (1.18,-0.54,0.94) (1.22,-0.69,0.77) (1.26,-0.80,0.58)
  (1.29,-0.87,0.39) (1.31,-0.90,0.19) (1.31,-0.92,0.00) (1.31,-0.90,-0.19) (1.29,-0.87,-0.39) (1.26,-0.80,-0.58)
  (1.22,-0.69,-0.77) (1.18,-0.54,-0.94) (1.14,-0.35,-1.06) (1.12,-0.12,-1.14) (1.09,0.12,-1.16) (1.07,0.37,-1.13)
  (1.03,0.61,-1.06) (1.00,0.84,-0.93) (0.96,1.03,-0.75) (0.94,1.18,-0.53) (0.92,1.28,-0.27) (0.92,1.31,0.00)};
			\addplot3[orange!70!black, thick] coordinates {
  (0.92,1.31,0.00) (0.92,1.30,0.14) (0.92,1.28,0.27) (0.93,1.24,0.40) (0.94,1.18,0.53) (0.95,1.12,0.64)
  (0.96,1.03,0.75) (0.98,0.94,0.85) (1.00,0.84,0.93) (1.02,0.73,1.00) (1.03,0.61,1.06) (1.05,0.49,1.10)
  (1.07,0.37,1.13) (1.08,0.25,1.16) (1.09,0.12,1.16) (1.10,0.00,1.16) (1.12,-0.12,1.14) (1.13,-0.24,1.11)
  (1.14,-0.35,1.06) (1.16,-0.45,1.01) (1.18,-0.54,0.94) (1.20,-0.62,0.86) (1.22,-0.69,0.77) (1.24,-0.75,0.68)
  (1.26,-0.80,0.58) (1.27,-0.84,0.48) (1.29,-0.87,0.39) (1.30,-0.89,0.29) (1.31,-0.90,0.19) (1.31,-0.91,0.10)
  (1.31,-0.92,0.00) (1.31,-0.91,-0.10) (1.31,-0.90,-0.19) (1.30,-0.89,-0.29) (1.29,-0.87,-0.39) (1.27,-0.84,-0.48)
  (1.26,-0.80,-0.58) (1.24,-0.75,-0.68) (1.22,-0.69,-0.77) (1.20,-0.62,-0.86) (1.18,-0.54,-0.94) (1.16,-0.45,-1.01)
  (1.14,-0.35,-1.06) (1.13,-0.24,-1.11) (1.12,-0.12,-1.14) (1.10,0.00,-1.16) (1.09,0.12,-1.16) (1.08,0.25,-1.16)
  (1.07,0.37,-1.13) (1.05,0.49,-1.10) (1.03,0.61,-1.06) (1.02,0.73,-1.00) (1.00,0.84,-0.93) (0.98,0.94,-0.85)
  (0.96,1.03,-0.75) (0.95,1.12,-0.64) (0.94,1.18,-0.53) (0.93,1.24,-0.40) (0.92,1.28,-0.27) (0.92,1.30,-0.14)
  (0.92,1.31,0.00)};
			\addplot3[black, thick, -{Stealth[length=2.2mm]}] coordinates {(1.05,0,0) (2.35,0,0)};
			\addplot3[surf, shader=interp, opacity=0.13, point meta=0, colormap={i}{color=(black) color=(black)},
			domain=0:360, y domain=-90:90, samples=25, samples y=11] ({0.75*cos(x)*cos(y)},{0.75*sin(x)*cos(y)},{0.75*sin(y)});
			\addplot3[black!75, dashed, thick, domain=0:360, samples=49, samples y=0] ({0.75*cos(x)},{0.75*sin(x)},{0});
			\addplot3[navy, thick, domain=0:360, samples=61, samples y=0] ({1.6*cos(x)},{1.6*sin(x)},{0});
			\addplot3[only marks, mark=*, mark size=2.3pt, mark options={fill=crimson, draw=white, line width=0.5pt}] coordinates {(-1,0,0)};
			\addplot3[only marks, mark=*, mark size=2.3pt, mark options={fill=teal, draw=white, line width=0.5pt}] coordinates {(0.25,0,0)};
			\addplot3[only marks, mark=*, mark size=2.3pt, mark options={fill=orange!90!black, draw=white, line width=0.5pt}] coordinates {(1.05,0,0)};
			\node[font=\small, anchor=west] at (axis cs:2.35,0,0) {$L$};
			\node[font=\scriptsize, crimson, anchor=south east] at (axis cs:-1.05,0,1.28) {$f^{-1}(a_1)$};
			\node[font=\scriptsize, teal!80!black, anchor=south] at (axis cs:0.25,0,1.68) {$f^{-1}(a_2)$};
			\node[font=\scriptsize, orange!75!black, anchor=south west] at (axis cs:1.05,0,1.22) {$f^{-1}(a_3)$};
		\end{axis}
		\begin{scope}[shift={($(ball.south)+(0,-1.15)$)}]
			\fill[navy!10] (0,0) ellipse (2.4 and 0.72);
			\draw[navy, thick] (0,0) ellipse (2.4 and 0.72);
			\fill[black!12] (0,0) ellipse (1.125 and 0.3375);
			\draw[black!75, dashed, thick] (0,0) ellipse (1.125 and 0.3375);
			\fill[black] (0,0) circle (1.1pt) node[below=-1pt, font=\tiny]{$0$};
			\fill[crimson, draw=white] (-1.5,0) circle (2.6pt);
			\fill[teal, draw=white] (0.375,0) circle (2.6pt);
			\fill[orange!90!black, draw=white] (1.575,0) circle (2.6pt);
			\node[font=\scriptsize, anchor=west] at (2.5,0) {$L\cong\mathbb C$};
			\node[font=\scriptsize, anchor=north] at (0,-0.78) {$L\cap f^{-1}(S)$: isolated points};
			\draw[-{Stealth[length=2mm]}, thick, gray] (0,1.35) -- (0,0.85) node[midway, right, font=\scriptsize]{restrict to $L$};
		\end{scope}
		\node[draw=navy!60, fill=sand!60, rounded corners=3pt, inner sep=7pt, font=\small, align=left,
		text width=4.9cm, anchor=west] at ($(ball.east)+(0.9,-0.8)$)
		{\textbf{If $E_f(S)=E_g(S)$}, then\\[3pt]
			$f^{-1}(S)=g^{-1}(S)=A$.\\[3pt]
			So $f$ and $g$ have the same $\ol n_\nu(t)$ and the same\\[3pt]
			$\ol N_\nu(r)=\displaystyle\int_s^r \ol n_\nu(t)\,\frac{dt}{t}$.\\[5pt]
			On $L\cong\mathbb C$ this is the one-variable statement.};
	\end{tikzpicture}
	\caption{Left: a schematic picture of $f^{-1}(S)$ in $\mathbb C^n$, with three sheets $f^{-1}(a_j)$ in the ball $\|z\|\le r$; the
		dashed circle belongs to the smaller ball $\|z\|\le s$. A complex line $L$ meets the sheets in isolated points. Below: the
		same points in $L\cong\mathbb C$, with the discs $\|z\|\le s$ and $\|z\|\le r$. Right: what $E_f(S)=E_g(S)$ gives.}
	\label{fig:ball}
\end{figure}
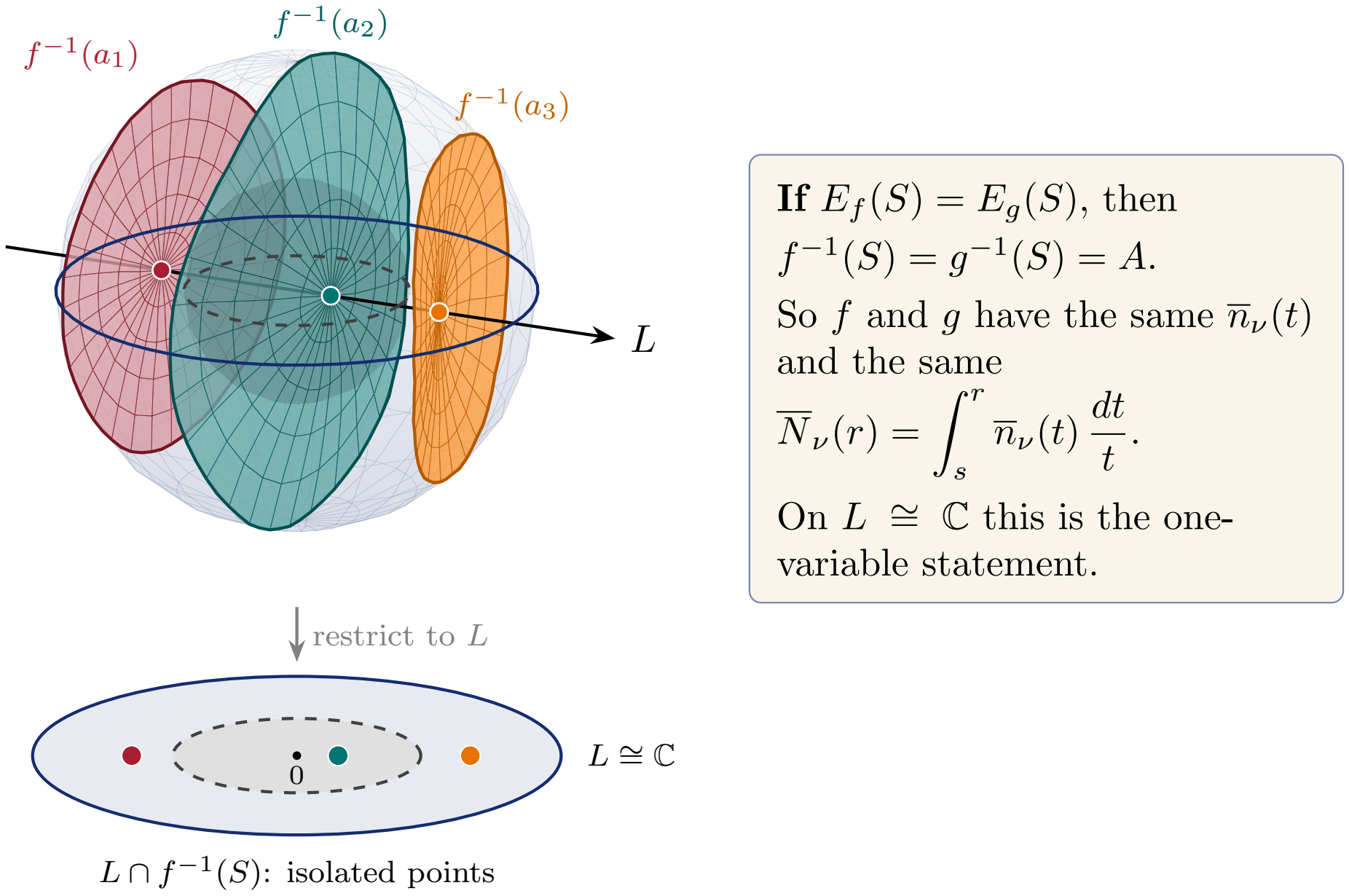

	\noindent
	In recent years considerable effort has gone into carrying set-sharing and related uniqueness
	problems from $\mathbb C$ to $\mathbb C^n$. The passage is far from routine: the inverse image
	$f^{-1}(a)$ is now an analytic hypersurface rather than a discrete set, so multiplicities become
	\emph{divisors}, the counting functions are defined by integrating over analytic sets, derivatives
	become partial derivatives, and one has to control the indeterminacy locus of $f=g/h$, of
	codimension at least $2$. Classical tools must be rebuilt in Stoll's framework
	\cite{Stoll-1974}. Figure~\ref{fig:ball} gives the general picture, and Figure~\ref{fig:cone} shows an indeterminacy point in the simplest example.

	\subsection*{Notation and basic definitions}
	
	\noindent
	We define $\mathbb{Z}_+=\mathbb{Z}[0,+\infty)=\{n\in \mathbb{Z}: 0\leq n<+\infty\}$ and
	$\mathbb{Z}^+=\mathbb{Z}(0,+\infty)=\{n\in \mathbb{Z}: 0<n<+\infty\}$. On $\mathbb{C}^n$, we define
	\begin{align*}
		\partial_{z_i}(f(z))=\frac{\partial f(z)}{\partial z_i},\ldots,\partial^{l_i}_{z_i}(f(z))=\frac{\partial^{l_i} f(z)}{\partial z_i^{l_i}}\;\;
		\text{and}\;\;
		\partial^{I}(f(z))=\frac{\partial^{|I|}f(z)}{\partial z_1^{i_1}\cdots \partial z_n^{i_n}},
	\end{align*}
	where $l_i\in \mathbb{Z}_+$, $i=1,2,\ldots,n$ and $I=(i_1,\ldots,i_n)\in\mathbb{Z}^n_+$ with $|I|=\sum_{j=1}^n i_j$.
	
	\smallskip
	\noindent
	Let $G\neq \varnothing$ be an open subset of $\mathbb{C}^n$ and let $f$ be holomorphic. Take $a\in G$, and let
	$G_a$ be the connected component of $G$ containing $a$. Assume $f\mid_{G_a}\not\equiv 0$. Then $f$
	admits a local expansion
	\[f(z)=\sideset{}{_{\lambda=p}^{\infty}}{\sum}P_\lambda(z-a),\]
	where $P_\lambda$ is homogeneous of degree $\lambda$ and $P_p\not\equiv0$. The polynomials $P_{\lambda}$
	depend on $f$ and $a$ only. The integer $\mu_f^0(a)=p$ is the \emph{zero multiplicity} of $f$ at $a$
	(see \cite[pp.~12]{Stoll-1974}).
	
	\smallskip
	\noindent
	Let $f$ be a meromorphic function on $G$, take $a\in G$ and $c\in\mathbb{P}^1=\mathbb{C}\cup\{\infty\}$,
	and let $G_a$ be the component of $G$ containing $a$. If $f\mid_{G_a}\equiv c$, define $\mu^c_f(a)=0$.
	Assume $f\mid_{G_a}\not\equiv c$. Then there exist an open connected neighborhood $U$ of $a$ in $G$
	and holomorphic functions $g\not\equiv 0$, $h\not\equiv 0$ on $U$ such that $h\cdot f\mid_U=g$ and
	$\dim\big(g^{-1}(0)\cap h^{-1}(0)\big)\leq n-2$. The \emph{$c$-multiplicity} of $f$ is
	$\mu^c_f=\mu^0_{g-ch}$ if $c\in\mathbb{C}$ and $\mu^c_f=\mu^0_h$ if $c=\infty$. The function
	$\mu^c_f:G\to \mathbb{Z}$ is non-negative and is called the \emph{$c$-divisor} of $f$
	(see \cite[pp.~12]{Stoll-1974}). If $f\not\equiv0$, the divisor of $f$ is $\mu_f=\mu_f^0-\mu_f^\infty$.
	For $k\in\mathbb{N}$, the truncated multiplicity is $\mu_{f,k}^a(z)=\min\{\mu_f^a(z),k\}$ on $G$.
	
	\smallskip
	\noindent
	A function $\nu:G\to \mathbb{Z}$ is a \emph{divisor} if for each $a\in G$ there are an open connected
	neighborhood $U$ of $a$ and a meromorphic function $f\not\equiv 0$ on $U$ with $\nu\mid_{U}=\mu_f$.
	A divisor is \emph{non-negative} if $f$ can be taken holomorphic (see \cite[pp.~13]{Stoll-1974}).
	We write $\operatorname{supp}\nu=\overline{\{z\in G:\nu(z)\ne0\}}$.
	
	\smallskip
	\noindent
	Let $f$, $g$ and $a$ be meromorphic on $\mathbb{C}^n$. Then there exist pairs of entire functions
	$(f_1,f_2)$, $(g_1,g_2)$, $(a_1,a_2)$, each coprime at every point of $\mathbb{C}^n$, such that
	$f=f_2/f_1$, $g=g_2/g_1$, $a=a_2/a_1$. We say $f$ and $g$ \emph{share $a$ counting multiplicities (CM)} if
	\[
	\mu^0_{a_1f_2-a_2f_1}=\mu^0_{a_1g_2-a_2g_1}\ (a\not\equiv\infty),\qquad
	\mu^0_{f_1}=\mu^0_{g_1}\ (a=\infty),
	\]
	and \emph{share $a$ ignoring multiplicities (IM)} if
	\[
	\mu^0_{a_1f_2-a_2f_1,1}=\mu^0_{a_1g_2-a_2g_1,1}\ (a\not\equiv\infty),\qquad
	\mu^0_{f_1,1}=\mu^0_{g_1,1}\ (a=\infty).
	\]
	For $S\subset\mathbb{P}^1$ we write
	\[E_f(S)=\bigcup_{a\in S}\{ \mu^a_f(z)\neq 0: z\in\mathbb{C}^n\},\qquad
	\ol{E}_f(S)=\bigcup_{a\in S}\{ \mu^a_{f,1}(z)\neq 0: z\in\mathbb{C}^n\},\]
	and say that $f$ and $g$ share $S$ CM\,(IM) if $E_f(S)=E_g(S)$\;($\ol{E}_f(S)=\ol{E}_g(S)$).
	
	\medskip
	\noindent
	\textbf{Our contribution.}
	We establish the existence of two finite sets $S_1,S_2\subset\mathbb P^1$ with $|S_1|=1$ and $|S_2|=8$ such that
	any two non-constant meromorphic functions $f,g$ on $\mathbb C^n$ with
	\[
	E_f(S_j)=E_g(S_j),\qquad j=1,2,
	\]
	satisfy $f\equiv g$. Equivalently, $S_1$ and $S_2$ form a unique range set pair for non-constant meromorphic
	functions on $\mathbb C^n$. For $n=1$ this improves the nine-point result of Fang and Guo
	\cite{Fang-Guo-1997} to eight points, and for $n\ge2$ it is, to our knowledge, a result of a new type in the several-variable setting.

	\section{{\bf Main result}}
	
	\noindent
	Let
	\begin{align}\label{as1} P(z)= \frac{(m-1)(m-2)}{2}z^m-m(m-2) z^{m-1}+\frac{m(m-1)}{2} z^{m-2},\end{align}
	$z\in\mathbb{C}$. Let $\alpha_1,\alpha_2$ be the roots of $\frac{(m-1)(m-2)}{2}z^2-m(m-2)z+\frac{m(m-1)}{2}=0$, so that
	\begin{align}\label{as1a} P(z)=\tfrac{(m-1)(m-2)}{2}\,z^{m-2}(z-\alpha_1)(z-\alpha_2).\end{align}
	Since
	\[P'(z)=\frac{m(m-1)(m-2)}{2}(z-1)^2z^{m-3},\]
	we have $P(1)=1$ with multiplicity $3$, and so
	\begin{align}\label{as2} P(z)-1=(z-1)^3Q_{m-3}(z),\;\;Q_{m-3}(1)\neq 0,\end{align}
	where $\deg(Q_{m-3})=m-3$. Since $S=\{z:P(z)-c=0\}$ with $c\neq 0,1$, the set $S$ has $m$ distinct elements.\\
	
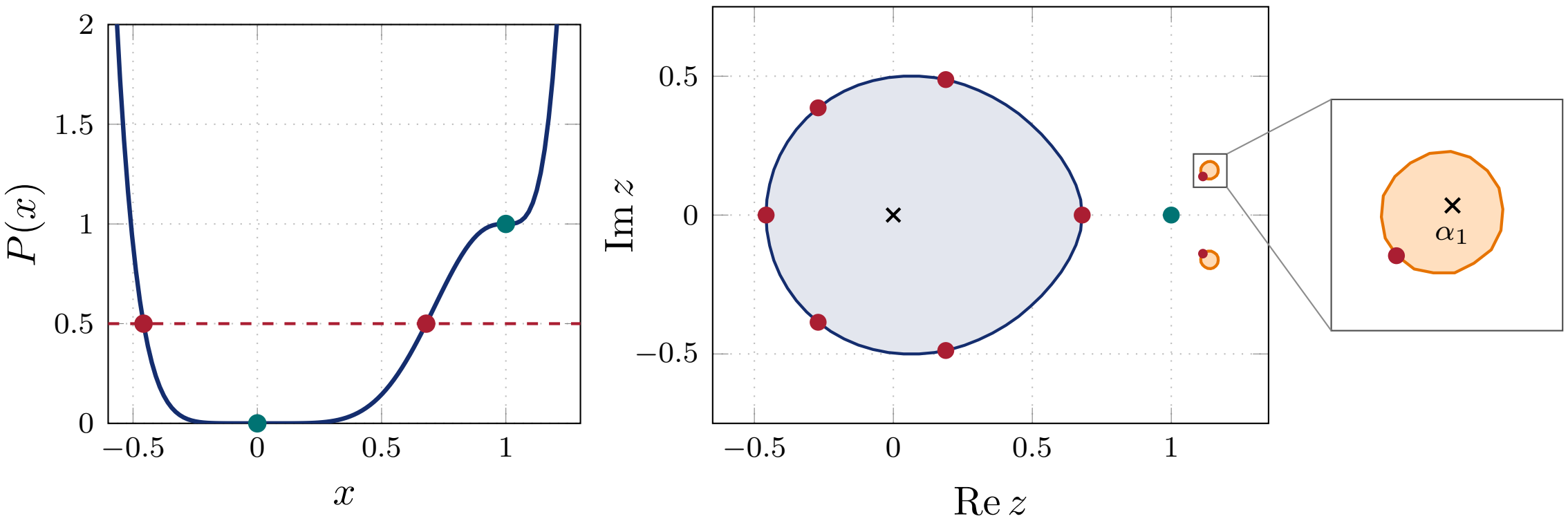
\begin{figure}[H]
	\centering
	\begin{tikzpicture}
		\begin{axis}[name=P, width=6.1cm, height=5.4cm, xlabel={$x$}, ylabel={$P(x)$},
			xmin=-0.6, xmax=1.3, ymin=0, ymax=2, samples=120, tick label style={font=\scriptsize},
			grid=both, grid style={dotted,gray!50}, ylabel style={yshift=-5pt}]
			\addplot[navy, very thick, domain=-0.6:1.3] {21*x^8-48*x^7+28*x^6};
			\addplot[crimson, dashed, thick, domain=-0.6:1.3] {0.5};
			\addplot[only marks, mark=*, mark size=2.3pt, crimson] coordinates {(-0.4577,0.5) (0.6795,0.5)};
			\addplot[only marks, mark=*, mark size=2.3pt, teal] coordinates {(0,0) (1,1)};
		\end{axis}
		\begin{axis}[name=Q, at={(P.right of south east)}, anchor=left of south west, xshift=1mm,
			width=6.9cm, axis equal image, xlabel={$\operatorname{Re} z$}, ylabel={$\operatorname{Im} z$},
			xmin=-0.65, xmax=1.35, ymin=-0.75, ymax=0.75, tick label style={font=\scriptsize},
			grid=both, grid style={dotted,gray!50}, ylabel style={yshift=-7pt}]
			\addplot[navy, thick, fill=navy!12] coordinates {\ovalO};
			\addplot[orange!90!black, thick, fill=orange!30] coordinates {\ovalU};
			\addplot[orange!90!black, thick, fill=orange!30] coordinates {\ovalL};
			\addplot[only marks, mark=*, mark size=2.1pt, crimson] coordinates {
				(0.6795,0) (0.1887,0.4877) (0.1887,-0.4877) (-0.4577,0) (-0.2706,0.3860) (-0.2706,-0.3860)};
			\addplot[only marks, mark=*, mark size=1.1pt, crimson] coordinates {(1.1138,0.1389) (1.1138,-0.1389)};
			\addplot[only marks, mark=x, mark size=2.6pt, thick, black] coordinates {(0,0)};
			\addplot[only marks, mark=*, mark size=2.1pt, teal] coordinates {(1,0)};
			\draw[black!70, thin] (axis cs:1.08,0.10) rectangle (axis cs:1.20,0.22);
			\coordinate (za) at (axis cs:1.20,0.22);
			\coordinate (zb) at (axis cs:1.20,0.10);
		\end{axis}
		\begin{axis}[name=Z, at={(Q.east)}, anchor=west, xshift=6mm, width=4.4cm, axis equal image,
			xmin=1.08, xmax=1.20, ymin=0.10, ymax=0.22, ticks=none, axis line style={black!70}]
			\addplot[orange!90!black, thick, fill=orange!25] coordinates {\ovalU};
			\addplot[only marks, mark=*, mark size=2.1pt, crimson] coordinates {(1.1138,0.1389)};
			\addplot[only marks, mark=x, mark size=2.8pt, thick, black] coordinates {(1.1429,0.1650)};
			\node[font=\scriptsize, anchor=north, yshift=-2pt] at (axis cs:1.1429,0.165) {$\alpha_1$};
		\end{axis}
		\draw[black!45, thin] (za) -- (Z.north west) (zb) -- (Z.south west);
	\end{tikzpicture}
	\caption{Left: the graph of $y=P(x)$ for $m=8$ (solid), the line $y=\frac12$ (dashed), and the points
		$(0,0)$, $(1,1)$ (green) and the two real roots (red). Middle: the curve $|P(z)|=\frac12$ and the eight roots of $P(z)=\frac12$ on it (red).
		Crosses mark the zeros $0,\alpha_1,\alpha_2$ of $P$. The oval around the zero $0$, of order $6$, carries six roots and
		each oval around a simple zero $\alpha_i$ carries one. The green
		dot is the critical point $z=1$. Right: the oval around $\alpha_1$ enlarged.}
	\label{fig:poly}
\end{figure}

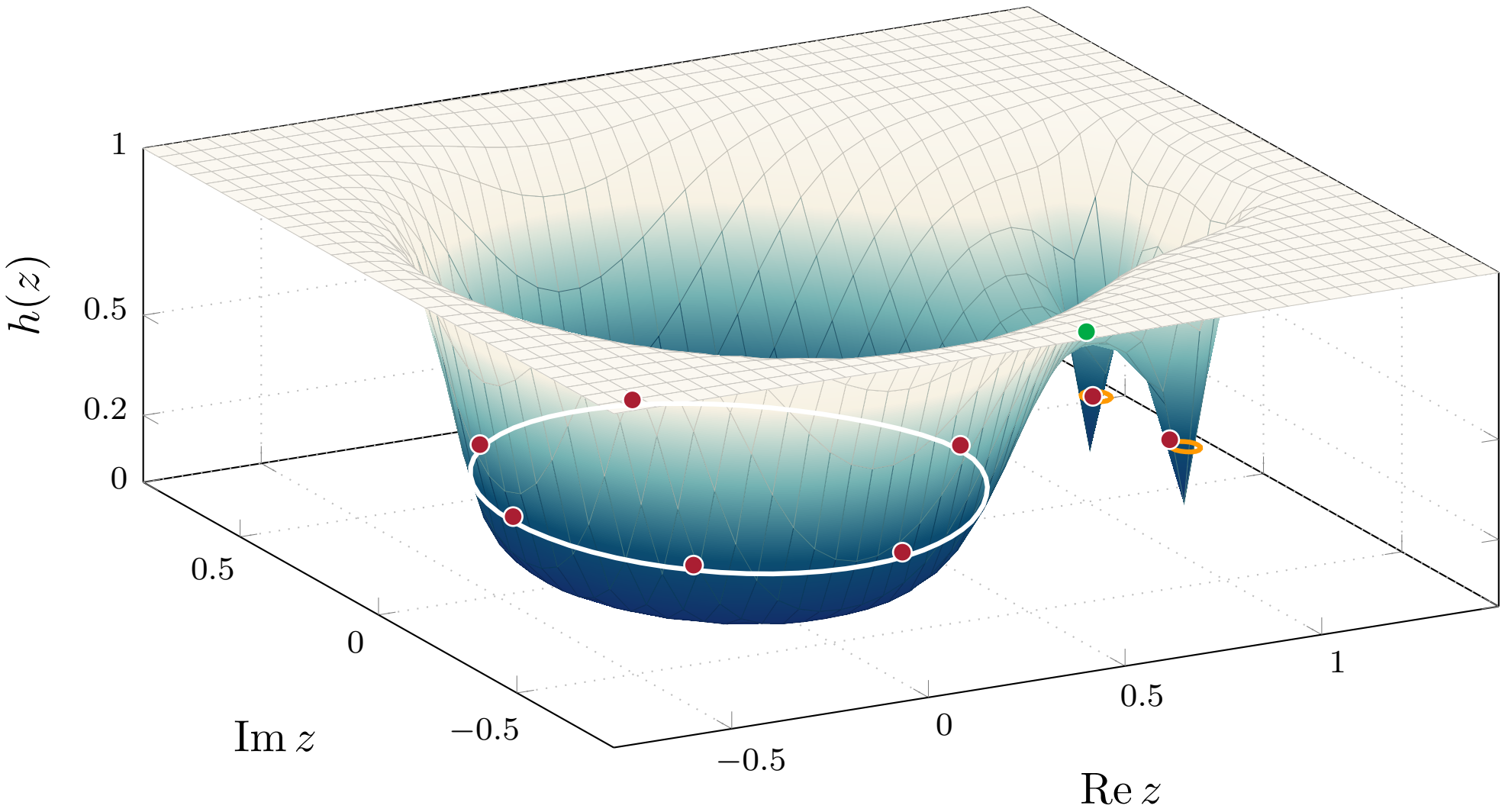
\begin{figure}[H]
	\centering
	\begin{tikzpicture}[declare function={
			PP(\x,\y) = (\x*\x + \y*\y)^6 *
			((21*\x*\x - 21*\y*\y - 48*\x + 28)^2 + (42*\x*\y - 48*\y)^2);
		}]
		\begin{axis}[
			width=0.86\textwidth, height=8cm, view={-28}{42},
			xlabel={$\operatorname{Re} z$}, ylabel={$\operatorname{Im} z$}, zlabel={$h(z)$},
			xmin=-0.8, xmax=1.45, ymin=-0.85, ymax=0.85, zmin=0, zmax=1,
			xtick={-0.5,0,0.5,1}, ytick={-0.5,0,0.5}, ztick={0,0.2,0.5,1},
			tick label style={font=\scriptsize},
			colormap={sheet}{color=(navy!95!black) color=(navy!55!teal) color=(teal!55!white) color=(sand!80!white) color=(sand!40!white)},
			samples=43, samples y=31, domain=-0.8:1.45, y domain=-0.85:0.85,
			grid=major, grid style={dotted,gray!50}]
			\addplot3[surf, shader=faceted interp, line width=0.1pt] {1-1/(1+PP(x,y))};
			\addplot3[white, very thick] coordinates {
  (0.679,0.000,0.215) (0.674,0.055,0.215) (0.657,0.108,0.215) (0.633,0.158,0.215) (0.604,0.205,0.215)
  (0.570,0.249,0.215) (0.533,0.291,0.215) (0.493,0.329,0.215) (0.451,0.365,0.215) (0.405,0.397,0.215)
  (0.357,0.425,0.215) (0.307,0.449,0.215) (0.256,0.469,0.215) (0.202,0.485,0.215) (0.148,0.495,0.215)
  (0.093,0.500,0.215) (0.037,0.500,0.215) (-0.018,0.495,0.215) (-0.073,0.484,0.215) (-0.126,0.468,0.215)
  (-0.177,0.446,0.215) (-0.225,0.419,0.215) (-0.270,0.386,0.215) (-0.312,0.349,0.215) (-0.349,0.308,0.215)
  (-0.381,0.263,0.215) (-0.408,0.215,0.215) (-0.430,0.163,0.215) (-0.445,0.110,0.215) (-0.455,0.055,0.215)
  (-0.458,0.000,0.215) (-0.455,-0.055,0.215) (-0.445,-0.110,0.215) (-0.430,-0.163,0.215) (-0.408,-0.215,0.215)
  (-0.381,-0.263,0.215) (-0.349,-0.308,0.215) (-0.312,-0.349,0.215) (-0.270,-0.386,0.215) (-0.225,-0.419,0.215)
  (-0.177,-0.446,0.215) (-0.126,-0.468,0.215) (-0.073,-0.484,0.215) (-0.018,-0.495,0.215) (0.037,-0.500,0.215)
  (0.093,-0.500,0.215) (0.148,-0.495,0.215) (0.202,-0.485,0.215) (0.256,-0.469,0.215) (0.307,-0.449,0.215)
  (0.357,-0.425,0.215) (0.405,-0.397,0.215) (0.451,-0.365,0.215) (0.493,-0.329,0.215) (0.533,-0.291,0.215)
  (0.570,-0.249,0.215) (0.604,-0.205,0.215) (0.633,-0.158,0.215) (0.657,-0.108,0.215) (0.674,-0.055,0.215)
  (0.679,0.000,0.215)};
			\addplot3[orange!80!yellow, very thick] coordinates {
  (1.114,0.139,0.215) (1.123,0.132,0.215) (1.133,0.130,0.215) (1.144,0.130,0.215) (1.154,0.135,0.215)
  (1.163,0.142,0.215) (1.168,0.152,0.215) (1.169,0.163,0.215) (1.167,0.174,0.215) (1.161,0.183,0.215)
  (1.152,0.190,0.215) (1.142,0.193,0.215) (1.131,0.192,0.215) (1.121,0.187,0.215) (1.113,0.180,0.215)
  (1.107,0.170,0.215) (1.106,0.159,0.215) (1.108,0.148,0.215) (1.114,0.139,0.215)};
			\addplot3[orange!80!yellow, very thick] coordinates {
  (1.114,-0.139,0.215) (1.123,-0.132,0.215) (1.133,-0.130,0.215) (1.144,-0.130,0.215) (1.154,-0.135,0.215)
  (1.163,-0.142,0.215) (1.168,-0.152,0.215) (1.169,-0.163,0.215) (1.167,-0.174,0.215) (1.161,-0.183,0.215)
  (1.152,-0.190,0.215) (1.142,-0.193,0.215) (1.131,-0.192,0.215) (1.121,-0.187,0.215) (1.113,-0.180,0.215)
  (1.107,-0.170,0.215) (1.106,-0.159,0.215) (1.108,-0.148,0.215) (1.114,-0.139,0.215)};
			\addplot3[only marks, mark=*, mark size=2.3pt, mark options={fill=crimson, draw=white, line width=0.5pt}] coordinates {
				(1.1138,0.1389,0.23) (1.1138,-0.1389,0.23) (0.6795,0,0.23) (0.1887,0.4877,0.23)
				(0.1887,-0.4877,0.23) (-0.4577,0,0.23) (-0.2706,0.3860,0.23) (-0.2706,-0.3860,0.23)};
			\addplot3[only marks, mark=*, mark size=2.3pt, mark options={fill=teal!60!green, draw=white, line width=0.5pt}] coordinates {(1,0,0.51)};
		\end{axis}
	\end{tikzpicture}
	\caption{The surface $h(z)=\dfrac{|P(z)|^2}{1+|P(z)|^2}$ over $\mathbb C$ for $P(z)=21z^8-48z^7+28z^6$, that is, the height of
		$P(z)$ on the Riemann sphere (diameter $1$, with $0$ at the bottom and $\infty$ at the top). The curves are the level set
		$|P(z)|=\frac12$, at height $\frac15$; the eight red points on them are the roots of $P(z)=\frac12$. The three basins are the
		zeros $0,\alpha_1,\alpha_2$ of $P$. They meet at the green point $z=1$, where $P(z)-1$ has a zero of order $3$.}
	\label{fig:poly3d}
\end{figure}

	\textbf{Example ($m=8$, $c=\tfrac12$).} Here $P(z)=21z^8-48z^7+28z^6$ and
	\[P'(z)=168\,z^5(z-1)^2 .\]
	So the only critical points of $P$ are $0$ and $1$, with critical values $P(0)=0$ and $P(1)=1$.
	Since $c\neq 0,1$, no root of $P-c$ is a critical point, so all $8$ roots are simple.
	On $\mathbb R$ we have $P(x)=x^6(21x^2-48x+28)\ge 0$, because $21x^2-48x+28$ has negative
	discriminant. $P$ increases on $(0,\infty)$ and decreases on $(-\infty,0)$. Hence $P(x)=\tfrac12$ has exactly
	two real roots, $x\approx-0.458$ and $x\approx 0.680$, and the other six roots are not real
(Figure~\ref{fig:poly}). Figure~\ref{fig:poly3d} shows the same data as a surface.

\begin{figure}[ht]
	\centering
	\begin{tikzpicture}
		\begin{axis}[spacefig, width=0.80\textwidth, height=8.6cm, view={24}{17},
			xmin=-1.75, xmax=1.75, ymin=-1.35, ymax=1.35, zmin=-1.3, zmax=1.45]
			\addplot3[draw=black!55, fill=black!9, thin] coordinates
			{(-1.7,-1.25,0) (1.7,-1.25,0) (1.7,1.25,0) (-1.7,1.25,0)} -- cycle;
			\addplot3[surf, z buffer=sort, shader=interp, colormap={na}{color=(navy!45) color=(navy!45)}, opacity=0.20, mesh/cols=31] coordinates {
  (-0.679,-0.000,-1) (-0.657,-0.108,-1) (-0.604,-0.205,-1) (-0.533,-0.291,-1) (-0.451,-0.365,-1)
  (-0.357,-0.425,-1) (-0.256,-0.469,-1) (-0.148,-0.495,-1) (-0.037,-0.500,-1) (0.073,-0.484,-1)
  (0.177,-0.446,-1) (0.270,-0.386,-1) (0.349,-0.308,-1) (0.408,-0.215,-1) (0.445,-0.110,-1)
  (0.458,-0.000,-1) (0.445,0.110,-1) (0.408,0.215,-1) (0.349,0.308,-1) (0.270,0.386,-1)
  (0.177,0.446,-1) (0.073,0.484,-1) (-0.037,0.500,-1) (-0.148,0.495,-1) (-0.256,0.469,-1)
  (-0.357,0.425,-1) (-0.451,0.365,-1) (-0.533,0.291,-1) (-0.604,0.205,-1) (-0.657,0.108,-1)
  (-0.679,-0.000,-1) (0.000,0.000,0) (0.000,0.000,0) (0.000,0.000,0) (0.000,0.000,0)
  (0.000,0.000,0) (0.000,0.000,0) (0.000,0.000,0) (0.000,0.000,0) (0.000,0.000,0)
  (-0.000,0.000,0) (-0.000,0.000,0) (-0.000,0.000,0) (-0.000,0.000,0) (-0.000,0.000,0)
  (-0.000,0.000,0) (-0.000,0.000,0) (-0.000,-0.000,0) (-0.000,-0.000,0) (-0.000,-0.000,0)
  (-0.000,-0.000,0) (-0.000,-0.000,0) (-0.000,-0.000,0) (0.000,-0.000,0) (0.000,-0.000,0)
  (0.000,-0.000,0) (0.000,-0.000,0) (0.000,-0.000,0) (0.000,-0.000,0) (0.000,-0.000,0)
  (0.000,-0.000,0) (0.000,0.000,0) (0.679,0.000,1) (0.657,0.108,1) (0.604,0.205,1)
  (0.533,0.291,1) (0.451,0.365,1) (0.357,0.425,1) (0.256,0.469,1) (0.148,0.495,1)
  (0.037,0.500,1) (-0.073,0.484,1) (-0.177,0.446,1) (-0.270,0.386,1) (-0.349,0.308,1)
  (-0.408,0.215,1) (-0.445,0.110,1) (-0.458,0.000,1) (-0.445,-0.110,1) (-0.408,-0.215,1)
  (-0.349,-0.308,1) (-0.270,-0.386,1) (-0.177,-0.446,1) (-0.073,-0.484,1) (0.037,-0.500,1)
  (0.148,-0.495,1) (0.256,-0.469,1) (0.357,-0.425,1) (0.451,-0.365,1) (0.533,-0.291,1)
  (0.604,-0.205,1) (0.657,-0.108,1) (0.679,0.000,1)};
			\addplot3[surf, z buffer=sort, shader=interp, colormap={oa}{color=(orange!70) color=(orange!70)}, opacity=0.28, mesh/cols=19] coordinates {
  (-1.114,-0.139,-1) (-1.123,-0.132,-1) (-1.133,-0.130,-1) (-1.144,-0.130,-1) (-1.154,-0.135,-1)
  (-1.163,-0.142,-1) (-1.168,-0.152,-1) (-1.169,-0.163,-1) (-1.167,-0.174,-1) (-1.161,-0.183,-1)
  (-1.152,-0.190,-1) (-1.142,-0.193,-1) (-1.131,-0.192,-1) (-1.121,-0.187,-1) (-1.113,-0.180,-1)
  (-1.107,-0.170,-1) (-1.106,-0.159,-1) (-1.108,-0.148,-1) (-1.114,-0.139,-1) (0.000,0.000,0)
  (0.000,0.000,0) (0.000,0.000,0) (0.000,0.000,0) (0.000,0.000,0) (0.000,0.000,0)
  (0.000,0.000,0) (0.000,0.000,0) (0.000,0.000,0) (0.000,0.000,0) (0.000,0.000,0)
  (0.000,0.000,0) (0.000,0.000,0) (0.000,0.000,0) (0.000,0.000,0) (0.000,0.000,0)
  (0.000,0.000,0) (0.000,0.000,0) (0.000,0.000,0) (1.114,0.139,1) (1.123,0.132,1)
  (1.133,0.130,1) (1.144,0.130,1) (1.154,0.135,1) (1.163,0.142,1) (1.168,0.152,1)
  (1.169,0.163,1) (1.167,0.174,1) (1.161,0.183,1) (1.152,0.190,1) (1.142,0.193,1)
  (1.131,0.192,1) (1.121,0.187,1) (1.113,0.180,1) (1.107,0.170,1) (1.106,0.159,1)
  (1.108,0.148,1) (1.114,0.139,1)};
			\addplot3[surf, z buffer=sort, shader=interp, colormap={oa}{color=(orange!70) color=(orange!70)}, opacity=0.28, mesh/cols=19] coordinates {
  (-1.114,0.139,-1) (-1.123,0.132,-1) (-1.133,0.130,-1) (-1.144,0.130,-1) (-1.154,0.135,-1)
  (-1.163,0.142,-1) (-1.168,0.152,-1) (-1.169,0.163,-1) (-1.167,0.174,-1) (-1.161,0.183,-1)
  (-1.152,0.190,-1) (-1.142,0.193,-1) (-1.131,0.192,-1) (-1.121,0.187,-1) (-1.113,0.180,-1)
  (-1.107,0.170,-1) (-1.106,0.159,-1) (-1.108,0.148,-1) (-1.114,0.139,-1) (0.000,-0.000,0)
  (0.000,-0.000,0) (0.000,-0.000,0) (0.000,-0.000,0) (0.000,-0.000,0) (0.000,-0.000,0)
  (0.000,-0.000,0) (0.000,-0.000,0) (0.000,-0.000,0) (0.000,-0.000,0) (0.000,-0.000,0)
  (0.000,-0.000,0) (0.000,-0.000,0) (0.000,-0.000,0) (0.000,-0.000,0) (0.000,-0.000,0)
  (0.000,-0.000,0) (0.000,-0.000,0) (0.000,-0.000,0) (1.114,-0.139,1) (1.123,-0.132,1)
  (1.133,-0.130,1) (1.144,-0.130,1) (1.154,-0.135,1) (1.163,-0.142,1) (1.168,-0.152,1)
  (1.169,-0.163,1) (1.167,-0.174,1) (1.161,-0.183,1) (1.152,-0.190,1) (1.142,-0.193,1)
  (1.131,-0.192,1) (1.121,-0.187,1) (1.113,-0.180,1) (1.107,-0.170,1) (1.106,-0.159,1)
  (1.108,-0.148,1) (1.114,-0.139,1)};
			\addplot3[draw=navy!60, fill=sand, fill opacity=0.45, thin] coordinates
			{(-1.0,-0.95,1) (1.5,-0.95,1) (1.5,0.95,1) (-1.0,0.95,1)} -- cycle;
			\addplot3[crimson, line width=1.1pt] coordinates {(-0.870,-0.000,-1.28) (0.870,0.000,1.28)};
			\addplot3[crimson, line width=1.1pt] coordinates {(0.586,-0.000,-1.28) (-0.586,0.000,1.28)};
			\addplot3[teal, line width=1.1pt] coordinates {(-0.242,-0.624,-1.28) (0.242,0.624,1.28)};
			\addplot3[teal, line width=1.1pt] coordinates {(-0.242,0.624,-1.28) (0.242,-0.624,1.28)};
			\addplot3[navy, line width=1.1pt] coordinates {(0.346,-0.494,-1.28) (-0.346,0.494,1.28)};
			\addplot3[navy, line width=1.1pt] coordinates {(0.346,0.494,-1.28) (-0.346,-0.494,1.28)};
			\addplot3[orange!90!black, line width=1.1pt] coordinates {(-1.426,-0.178,-1.28) (1.426,0.178,1.28)};
			\addplot3[orange!90!black, line width=1.1pt] coordinates {(-1.426,0.178,-1.28) (1.426,-0.178,1.28)};
			\addplot3[navy!80, thin] coordinates {
  (0.679,0.000,1) (0.657,0.108,1) (0.604,0.205,1) (0.533,0.291,1) (0.451,0.365,1)
  (0.357,0.425,1) (0.256,0.469,1) (0.148,0.495,1) (0.037,0.500,1) (-0.073,0.484,1)
  (-0.177,0.446,1) (-0.270,0.386,1) (-0.349,0.308,1) (-0.408,0.215,1) (-0.445,0.110,1)
  (-0.458,0.000,1) (-0.445,-0.110,1) (-0.408,-0.215,1) (-0.349,-0.308,1) (-0.270,-0.386,1)
  (-0.177,-0.446,1) (-0.073,-0.484,1) (0.037,-0.500,1) (0.148,-0.495,1) (0.256,-0.469,1)
  (0.357,-0.425,1) (0.451,-0.365,1) (0.533,-0.291,1) (0.604,-0.205,1) (0.657,-0.108,1)
  (0.679,0.000,1)};
			\addplot3[orange!80!black, thin] coordinates {
  (1.114,0.139,1) (1.123,0.132,1) (1.133,0.130,1) (1.144,0.130,1) (1.154,0.135,1)
  (1.163,0.142,1) (1.168,0.152,1) (1.169,0.163,1) (1.167,0.174,1) (1.161,0.183,1)
  (1.152,0.190,1) (1.142,0.193,1) (1.131,0.192,1) (1.121,0.187,1) (1.113,0.180,1)
  (1.107,0.170,1) (1.106,0.159,1) (1.108,0.148,1) (1.114,0.139,1)};
			\addplot3[orange!80!black, thin] coordinates {
  (1.114,-0.139,1) (1.123,-0.132,1) (1.133,-0.130,1) (1.144,-0.130,1) (1.154,-0.135,1)
  (1.163,-0.142,1) (1.168,-0.152,1) (1.169,-0.163,1) (1.167,-0.174,1) (1.161,-0.183,1)
  (1.152,-0.190,1) (1.142,-0.193,1) (1.131,-0.192,1) (1.121,-0.187,1) (1.113,-0.180,1)
  (1.107,-0.170,1) (1.106,-0.159,1) (1.108,-0.148,1) (1.114,-0.139,1)};
			\addplot3[only marks, mark=*, mark size=1.9pt, mark options={fill=crimson, draw=white, line width=0.4pt}] coordinates {(0.679,0.000,1)};
			\addplot3[only marks, mark=*, mark size=1.9pt, mark options={fill=crimson, draw=white, line width=0.4pt}] coordinates {(-0.458,0.000,1)};
			\addplot3[only marks, mark=*, mark size=1.9pt, mark options={fill=teal, draw=white, line width=0.4pt}] coordinates {(0.189,0.488,1)};
			\addplot3[only marks, mark=*, mark size=1.9pt, mark options={fill=teal, draw=white, line width=0.4pt}] coordinates {(0.189,-0.488,1)};
			\addplot3[only marks, mark=*, mark size=1.9pt, mark options={fill=navy, draw=white, line width=0.4pt}] coordinates {(-0.271,0.386,1)};
			\addplot3[only marks, mark=*, mark size=1.9pt, mark options={fill=navy, draw=white, line width=0.4pt}] coordinates {(-0.271,-0.386,1)};
			\addplot3[only marks, mark=*, mark size=1.9pt, mark options={fill=orange!90!black, draw=white, line width=0.4pt}] coordinates {(1.114,0.139,1)};
			\addplot3[only marks, mark=*, mark size=1.9pt, mark options={fill=orange!90!black, draw=white, line width=0.4pt}] coordinates {(1.114,-0.139,1)};
			\addplot3[only marks, mark=*, mark size=2.1pt, mark options={fill=white, draw=black, thick}] coordinates {(0,0,0)};
			\node[font=\footnotesize, anchor=west] at (axis cs:1.6,0.95,1) {$L=\{z_2=1\}\cong\mathbb C$};
			\node[font=\footnotesize, anchor=west, xshift=5mm] at (axis cs:1.76,0.85,0) {$f^{-1}(\infty)=\{z_2=0\}$};
			\node[font=\footnotesize, anchor=north east] at (axis cs:-0.10,-0.45,0) {$I_f$};
			\draw[thin] (axis cs:-0.12,-0.47,0) -- (axis cs:-0.02,-0.06,0);
			\node[font=\footnotesize, anchor=west] at (axis cs:0.75,0.6,-1.05) {$f^{-1}(S)=\bigcup_{j=1}^{8}\{z_1=a_jz_2\}$};
			\draw[-{Stealth[length=1.8mm]}, thick] (axis cs:-1.7,-1.25,0) -- (axis cs:-1.0,-1.25,0) node[below, font=\scriptsize]{$\operatorname{Re}z_1$};
			\draw[-{Stealth[length=1.8mm]}, thick] (axis cs:-1.7,-1.25,0) -- (axis cs:-1.7,-0.45,0) node[above left=-1pt, font=\scriptsize]{$\operatorname{Im}z_1$};
			\draw[-{Stealth[length=1.8mm]}, thick] (axis cs:-1.7,-1.25,0) -- (axis cs:-1.7,-1.25,0.6) node[above, font=\scriptsize]{$z_2\in\mathbb R$};
		\end{axis}
	\end{tikzpicture}
	\caption{The two shared sets seen in $\mathbb C^2$, for $f(z_1,z_2)=z_1/z_2$ and the eight-point set
		$S=\{a_1,\dots,a_8\}$ of the example above; the picture is the slice $\operatorname{Im}z_2=0$. Each sheet
		$f^{-1}(a_j)$ is a complex line, seen here as a real line, and all eight pass through the indeterminacy
		set $I_f=\{0\}$, of codimension $2$. The complex line $L$ misses $I_f$ and meets $f^{-1}(S)$ in
		eight isolated points, a copy of $S$. The translucent cones are $|P(f)|=\frac12$. In $\mathbb C^n$ the
		whole picture is multiplied by $\mathbb C^{n-2}$.}
	\label{fig:cone}
\end{figure}
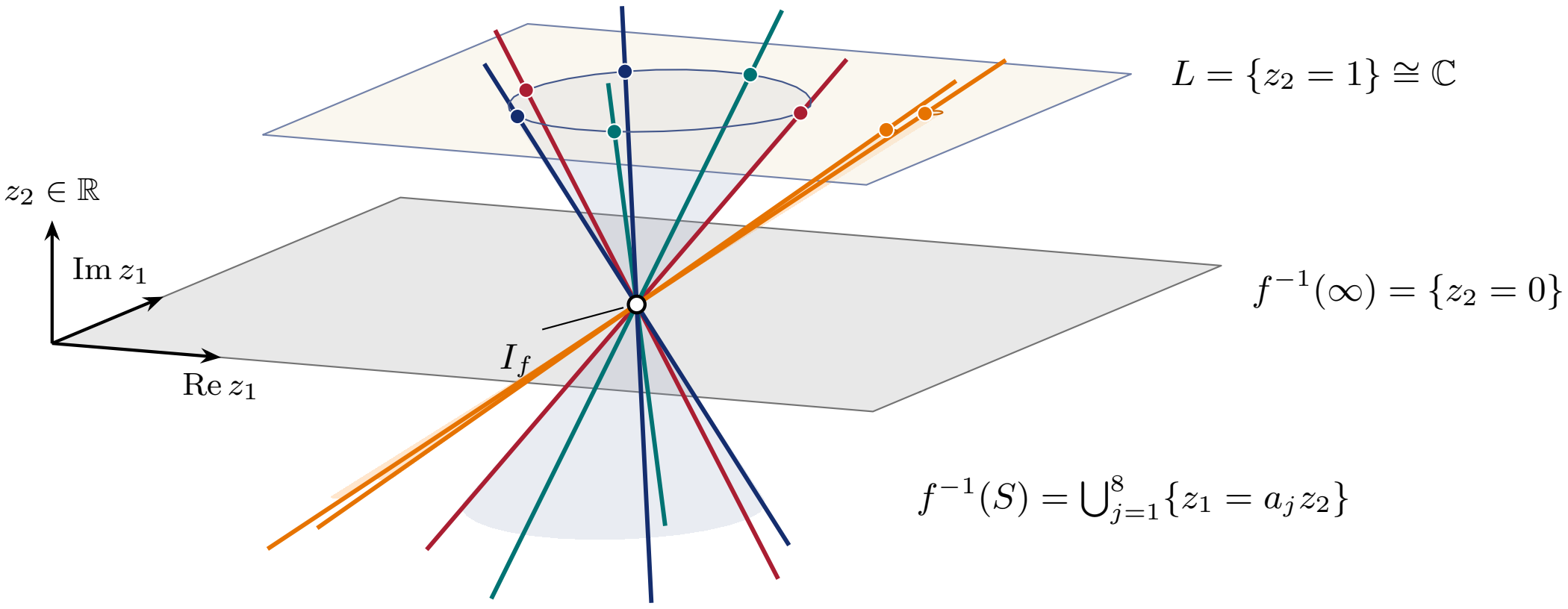

\noindent
Figure~\ref{fig:cone} shows $f^{-1}(S)$ for this set $S$ and $f=z_1/z_2$ on $\mathbb C^2$.

	\noindent
	Let $F,G:\mathbb{C}^n\to\mathbb{P}^1$ be defined by
	\begin{align}\label{as3}cF=P(f)\;\;\text{and}\;\;cG=P(g),\end{align}
	where $f$ and $g$ are non-constant meromorphic functions on $\mathbb{C}^n$. From (\ref{as1}) and (\ref{as3}),
	\begin{align}\label{rbbb6a} \partial_{z_i}F=\frac{m(m-1)(m-2)}{2c}(f-1)^2f^{m-3}\partial_{z_i}f\end{align}
	for $i \in \mathbb{Z}[1, n]$, and hence
	\begin{align}\label{rbbb6b} 
		\frac{\partial^2 F}{\partial z_j\partial z_i}&=\frac{m(m-1)(m-2)}{2c}(f-1)f^{m-4}\big\{(f-1)f\frac{\partial^2 f}{\partial z_j\partial z_i}\nonumber\\&+((m-1)f-(m-3))(\partial_{z_j}f)(\partial_{z_i}f)\big\}
	\end{align}
	for $j\in \mathbb{Z}[1, n]$.
	
	\medskip
	\noindent
	Our main results are the following.
	
	\begin{theo}\label{t2.2} Let $f,g:\mathbb{C}^n\to \mathbb{P}^1$ be non-constant meromorphic functions, let $m\geq 8$ be an integer
		and $c\neq 0,1$ a finite complex number. Let $S=\{z:P(z)-c=0\}$, where $P$ is defined by (\ref{as1}).
		If $E_f(S)=E_g(S)$ and $E_f(\{\infty\})=E_g(\{\infty\})$, then $f\equiv g$.
	\end{theo}
	
	\begin{rem}
		Theorem~\ref{t2.2} yields two finite sets $S_1$ (one element) and $S_2$ (eight elements) such that any two non-constant
		meromorphic functions $f,g$ on $\mathbb{C}^n$ with $E_f(S_j)=E_g(S_j)$, $j=1,2$, are identical.
	\end{rem}

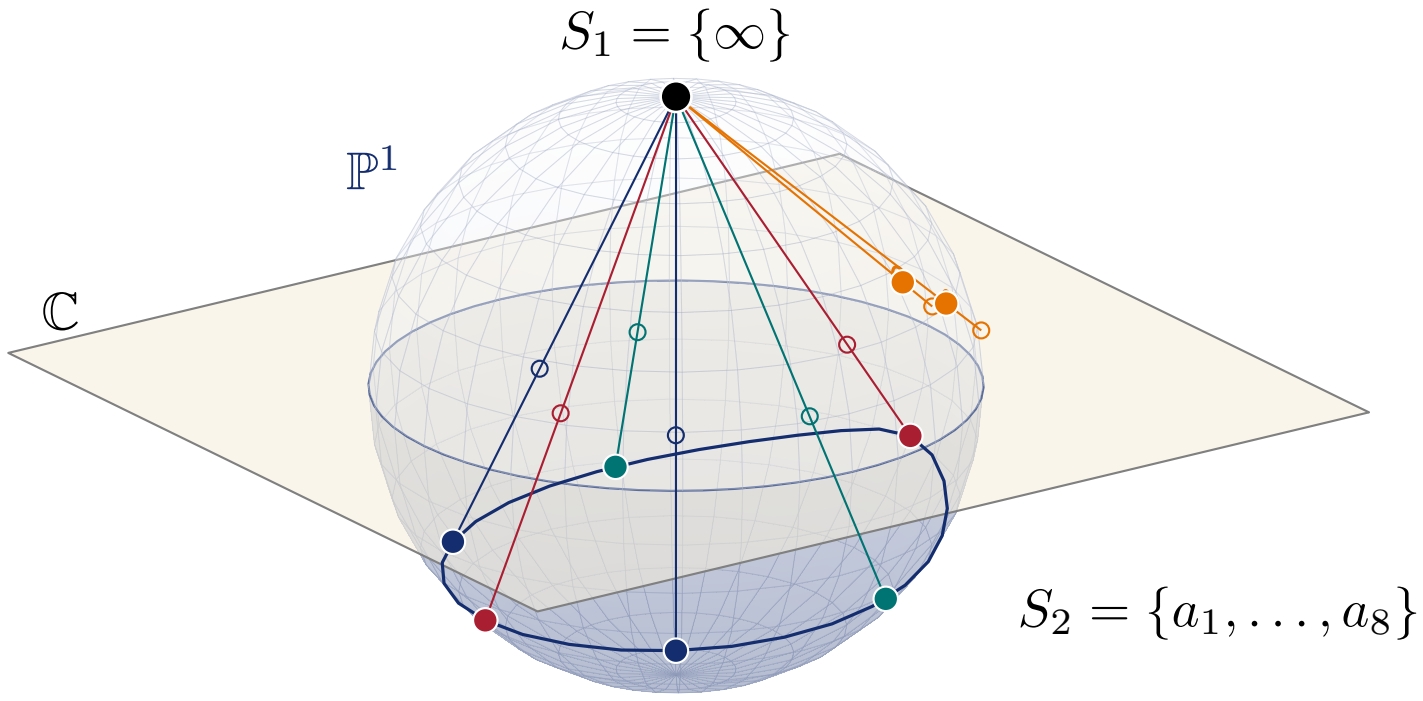
\begin{figure}[ht]
	\centering
	\begin{tikzpicture}
		\begin{axis}[spacefig, width=11.5cm, view={-35}{20}, axis equal image,
			xmin=-1.7, xmax=1.8, ymin=-1.6, ymax=1.6, zmin=-1.05, zmax=1.2]
			\addplot3[surf, z buffer=sort, shader=faceted interp, opacity=0.35, line width=0.1pt, faceted color=navy!45,
			colormap={b}{color=(navy!55) color=(navy!18)}, domain=0:360, y domain=-90:0, samples=33, samples y=9]
			({cos(x)*cos(y)},{sin(x)*cos(y)},{sin(y)});
			\addplot3[draw=black!50, fill=sand, fill opacity=0.55, thin] coordinates
			{(-1.6,-1.5,0) (1.7,-1.5,0) (1.7,1.5,0) (-1.6,1.5,0)} -- cycle;
			\addplot3[navy!70, thin, domain=0:360, samples=61, samples y=0] ({cos(x)},{sin(x)},0);
			\addplot3[surf, z buffer=sort, shader=faceted interp, opacity=0.22, line width=0.1pt, faceted color=navy!45,
			colormap={b}{color=(navy!18) color=(white)}, domain=0:360, y domain=0:90, samples=33, samples y=9]
			({cos(x)*cos(y)},{sin(x)*cos(y)},{sin(y)});
			\addplot3[navy, semithick] coordinates {
  (0.930,0.000,-0.368) (0.911,0.150,-0.385) (0.859,0.292,-0.422) (0.779,0.425,-0.461)
  (0.674,0.546,-0.497) (0.546,0.650,-0.529) (0.398,0.730,-0.556) (0.233,0.781,-0.579)
  (0.059,0.800,-0.598) (-0.117,0.781,-0.613) (-0.287,0.725,-0.626) (-0.442,0.632,-0.636)
  (-0.573,0.507,-0.644) (-0.673,0.354,-0.649) (-0.736,0.182,-0.653) (-0.757,0.000,-0.654)
  (-0.736,-0.182,-0.653) (-0.673,-0.354,-0.649) (-0.573,-0.507,-0.644) (-0.442,-0.632,-0.636)
  (-0.287,-0.725,-0.626) (-0.117,-0.781,-0.613) (0.059,-0.800,-0.598) (0.233,-0.781,-0.579)
  (0.398,-0.730,-0.556) (0.546,-0.650,-0.529) (0.674,-0.546,-0.497) (0.779,-0.425,-0.461)
  (0.859,-0.292,-0.422) (0.911,-0.150,-0.385) (0.930,0.000,-0.368)};
			\addplot3[orange!90!black, semithick] coordinates {
  (0.986,0.123,0.115) (0.986,0.116,0.122) (0.985,0.113,0.131) (0.984,0.112,0.140)
  (0.982,0.115,0.149) (0.980,0.120,0.157) (0.979,0.127,0.162) (0.977,0.136,0.165)
  (0.976,0.145,0.164) (0.975,0.154,0.160) (0.975,0.160,0.154) (0.976,0.165,0.146)
  (0.977,0.166,0.136) (0.978,0.163,0.127) (0.980,0.158,0.119) (0.982,0.151,0.113)
  (0.984,0.141,0.110) (0.985,0.132,0.111) (0.986,0.123,0.115)};
			\addplot3[orange!90!black, semithick] coordinates {
  (0.986,-0.123,0.115) (0.986,-0.116,0.122) (0.985,-0.113,0.131) (0.984,-0.112,0.140)
  (0.982,-0.115,0.149) (0.980,-0.120,0.157) (0.979,-0.127,0.162) (0.977,-0.136,0.165)
  (0.976,-0.145,0.164) (0.975,-0.154,0.160) (0.975,-0.160,0.154) (0.976,-0.165,0.146)
  (0.977,-0.166,0.136) (0.978,-0.163,0.127) (0.980,-0.158,0.119) (0.982,-0.151,0.113)
  (0.984,-0.141,0.110) (0.985,-0.132,0.111) (0.986,-0.123,0.115)};
			\addplot3[crimson, thin] coordinates {(0,0,1) (0.930,0.000,-0.368)};
			\addplot3[crimson, thin] coordinates {(0,0,1) (-0.757,0.000,-0.654)};
			\addplot3[teal, thin] coordinates {(0,0,1) (0.296,0.766,-0.571)};
			\addplot3[teal, thin] coordinates {(0,0,1) (0.296,-0.766,-0.571)};
			\addplot3[navy, thin] coordinates {(0,0,1) (-0.443,0.632,-0.636)};
			\addplot3[navy, thin] coordinates {(0,0,1) (-0.443,-0.632,-0.636)};
			\addplot3[orange!90!black, thin] coordinates {(0,0,1) (1.114,0.139,0.000)};
			\addplot3[orange!90!black, thin] coordinates {(0,0,1) (1.114,-0.139,0.000)};
			\addplot3[only marks, mark=o, mark size=1.5pt, crimson] coordinates {(0.679,0.000,0)};
			\addplot3[only marks, mark=*, mark size=2.3pt, mark options={fill=crimson, draw=white, line width=0.4pt}] coordinates {(0.930,0.000,-0.368)};
			\addplot3[only marks, mark=o, mark size=1.5pt, crimson] coordinates {(-0.458,0.000,0)};
			\addplot3[only marks, mark=*, mark size=2.3pt, mark options={fill=crimson, draw=white, line width=0.4pt}] coordinates {(-0.757,0.000,-0.654)};
			\addplot3[only marks, mark=o, mark size=1.5pt, teal] coordinates {(0.189,0.488,0)};
			\addplot3[only marks, mark=*, mark size=2.3pt, mark options={fill=teal, draw=white, line width=0.4pt}] coordinates {(0.296,0.766,-0.571)};
			\addplot3[only marks, mark=o, mark size=1.5pt, teal] coordinates {(0.189,-0.488,0)};
			\addplot3[only marks, mark=*, mark size=2.3pt, mark options={fill=teal, draw=white, line width=0.4pt}] coordinates {(0.296,-0.766,-0.571)};
			\addplot3[only marks, mark=o, mark size=1.5pt, navy] coordinates {(-0.271,0.386,0)};
			\addplot3[only marks, mark=*, mark size=2.3pt, mark options={fill=navy, draw=white, line width=0.4pt}] coordinates {(-0.443,0.632,-0.636)};
			\addplot3[only marks, mark=o, mark size=1.5pt, navy] coordinates {(-0.271,-0.386,0)};
			\addplot3[only marks, mark=*, mark size=2.3pt, mark options={fill=navy, draw=white, line width=0.4pt}] coordinates {(-0.443,-0.632,-0.636)};
			\addplot3[only marks, mark=o, mark size=1.5pt, orange!90!black] coordinates {(1.114,0.139,0)};
			\addplot3[only marks, mark=*, mark size=2.3pt, mark options={fill=orange!90!black, draw=white, line width=0.4pt}] coordinates {(0.986,0.123,0.115)};
			\addplot3[only marks, mark=o, mark size=1.5pt, orange!90!black] coordinates {(1.114,-0.139,0)};
			\addplot3[only marks, mark=*, mark size=2.3pt, mark options={fill=orange!90!black, draw=white, line width=0.4pt}] coordinates {(0.986,-0.123,0.115)};
			\addplot3[only marks, mark=*, mark size=2.9pt, mark options={fill=black, draw=white, line width=0.5pt}] coordinates {(0,0,1)};
			\node[font=\small, anchor=south] at (axis cs:0,0,1.05) {$S_1=\{\infty\}$};
			\node[font=\small, anchor=south west] at (axis cs:-1.55,1.5,0) {$\mathbb C$};
			\node[font=\small, anchor=west] at (axis cs:0.75,-0.75,-0.72) {$S_2=\{a_1,\dots,a_8\}$};
			\node[font=\small, navy, anchor=east] at (axis cs:-0.62,0.55,0.72) {$\mathbb P^1$};
		\end{axis}
	\end{tikzpicture}
	\caption{The pair of Theorem~\ref{t2.2} on $\mathbb P^1$ for $m=8$, $c=\frac12$: the one-point set $S_1$ is the north pole and
		$S_2$ (filled dots) is the stereographic image of the eight roots of $P(z)=\frac12$ (open circles in the plane). The
		curves are the image of $|P(z)|=\frac12$. The theorem compares, for
		$f,g:\mathbb C^n\to\mathbb P^1$, the preimage of $S_1$ and the preimage of $S_2$, with multiplicities.}
	\label{fig:sphere}
\end{figure}

\noindent
Figure~\ref{fig:sphere} shows the two sets for $m=8$ and $c=\frac{1}{2}$.

	\begin{theo}\label{t2.1} Let $f,g:\mathbb{C}^n\to \mathbb{P}^1$ be non-constant meromorphic functions, let $m\geq 9$ be an integer
		and $c\neq 0,1$ a finite complex number. Let $S=\{z:P(z)-c=0\}$, where $P$ is defined by (\ref{as1}).
		If $E_f(S)=E_g(S)$ and $\ol {E}_f(\{\infty\})=\ol {E}_g(\{\infty\})$, then $f\equiv g$.
	\end{theo}
	
	\begin{rem}
		Theorem~\ref{t2.1} yields two finite sets $S_1$ (one element) and $S_2$ (nine elements) such that any two
		non-constant meromorphic functions $f,g$ on $\mathbb{C}^n$ with $\ol{E}_f(S_1)=\ol{E}_g(S_1)$ and $E_f(S_2)=E_g(S_2)$
		are identical.
	\end{rem}

	\section{{\bf Preliminaries on Nevanlinna Theory in $\mathbb{C}^n$}}
	
	\noindent
	Nevanlinna's value distribution theory has been extended to holomorphic and meromorphic mappings from $\mathbb{C}^n$ into complex
	manifolds and projective spaces, and it is now a vigorous research area (see
	\cite{BM-BKMS-2026,BMP-Houston-2026, BMPS-Anpolon-2026, Cao, cao_cheng_peng_2026, Cao-Korhonen-2016, Cao-Peng-2026, cao-Thin, Cao_Xu},
	\cite{Haldar_Mediterian_2023}, \cite{Hu-Yang_2014, Korhonen_2012, LY11, Li-Yang-1996, LS1, Liu--Zhang_2018, FL1},
	\cite{Majumder-2026, Majumder-Das-2025, MDP, MSP, MS-IJPAM-2026, MS-BBMS-2026, Majumder-Sarkar-2027},
	\cite{Xu-Majumder-Sarar-Pramanik-2026, XuHaldar2024, Xu-Wang-2020}).
	Among its applications, normal families and partial differential, difference and differential-difference equations have
	attracted particular attention.
	
	\smallskip
	\noindent
	For $A\subset \mathbb{C}^n$ and $r\ge0$ put (see \cite[pp.~6]{Stoll-1974}) $A[r]=\{z\in A:\|z\|\le r\}$,
	$A(r)=\{z\in A:\|z\|<r\}$, $A\langle r\rangle=\{z\in A:\|z\|=r\}$. Let $\tau(z)=\|z\|^2$. On $\mathbb{C}^n$, $d=\partial+\bar{\partial}$,
	$d^c=\frac{\iota}{4\pi}(\bar{\partial}-\partial)$ and $dd^c=\frac{\iota}{2\pi}\partial\bar{\partial}$. The K\"ahler form is
	$\upsilon= dd^c \tau >0$, and on $\mathbb{C}^n\backslash\{0\}$ we set $\omega = dd^c \log \tau \ge 0$ and
	$\sigma = d^c\log\tau \wedge \omega^{n-1}$ (see \cite[pp.~6]{Stoll-1974}).
	
	\smallskip
	\noindent
	Take $0<R\leq +\infty$ and let $\nu$ be a divisor on $\mathbb{C}^n(R)$ with $A=\operatorname{supp}\nu$. For $t>0$ the counting function is
	\begin{align*}
		n_{\nu}(t)=t^{-2(n-1)}\int_{A[t]}\nu\; \upsilon^{n-1},
	\end{align*}
	and for $0<s<r<R$ the valence function is
	\begin{align*}
		N_{\nu}(r)=N_{\nu}(r,s)=\int_{s}^r n_{\nu}(t)\frac{dt}{t}
	\end{align*}
	(with $s=0$ permitted if $0\not\in \operatorname{supp}\nu$). We write
	\begin{align*} n_{\mu_f^a}(t)=\begin{cases}
			n\big(t,\frac{1}{f-a}\big), &a\in\mathbb{C}\\
			n(t,f), &a=\infty,
		\end{cases}\quad
		N_{\mu_f^a}(r)=\begin{cases}
			N\big(r,\frac{1}{f-a}\big), &a\in\mathbb{C}\\
			N(r,f), &a=\infty,
	\end{cases}\end{align*}
	and for truncated functions
	\begin{align*} n_{\nu}(t)=\begin{cases}
			n_k\big(t,\frac{1}{f-a}\big), &\nu=\mu_{f,k}^a\\
			\ol{n}\big(t,\frac{1}{f-a}\big), &\nu=\mu_{f,1}^a
		\end{cases}\quad
		N_{\nu}(t)=\begin{cases}
			N_k\big(t,\frac{1}{f-a}\big), &\nu=\mu_{f,k}^a\\
			\ol{N}\big(t,\frac{1}{f-a}\big), &\nu=\mu_{f,1}^a.
	\end{cases}\end{align*}
	If $a=\infty$ we write $n_k(t,f)$ and $N_k(t,f)$, and so on.
	
\begin{figure}[ht]
	\centering
	\begin{tikzpicture}
		\begin{axis}[spacefig, name=left, width=9.2cm, view={28}{22}, axis equal image,
			xmin=-1.6, xmax=1.6, ymin=-1.6, ymax=1.6, zmin=-1.6, zmax=1.6,
			colormap={im}{color=(teal!90!black) color=(teal!25!white) color=(sand) color=(orange!50!white) color=(crimson!90!black)},
			point meta min=-1.6, point meta max=1.6]
			\addplot3[surf, z buffer=sort, shader=faceted interp, opacity=0.16, line width=0.1pt, faceted color=navy!55, point meta=z,
			colormap={g}{color=(navy!55) color=(navy!8)}, domain=0:360, y domain=-90:90, samples=25, samples y=13]
			({1.6*cos(x)*cos(y)},{1.6*sin(x)*cos(y)},{1.6*sin(y)});
			\addplot3[surf, z buffer=sort, shader=faceted interp, line width=0.12pt, faceted color=black!55, mesh/cols=37, point meta={-2*x*y}] coordinates {
  (0.00,0.00,-0.46) (0.00,0.00,-0.46) (0.00,0.00,-0.46) (0.00,0.00,-0.46) (0.00,0.00,-0.46) (0.00,0.00,-0.46)
  (0.00,0.00,-0.46) (0.00,0.00,-0.46) (0.00,0.00,-0.46) (0.00,0.00,-0.46) (0.00,0.00,-0.46) (0.00,0.00,-0.46)
  (0.00,0.00,-0.46) (0.00,0.00,-0.46) (0.00,0.00,-0.46) (0.00,0.00,-0.46) (0.00,0.00,-0.46) (0.00,0.00,-0.46)
  (0.00,0.00,-0.46) (0.00,0.00,-0.46) (0.00,0.00,-0.46) (0.00,0.00,-0.46) (0.00,0.00,-0.46) (0.00,0.00,-0.46)
  (0.00,0.00,-0.46) (0.00,0.00,-0.46) (0.00,0.00,-0.46) (0.00,0.00,-0.46) (0.00,0.00,-0.46) (0.00,0.00,-0.46)
  (0.00,0.00,-0.46) (0.00,0.00,-0.46) (0.00,0.00,-0.46) (0.00,0.00,-0.46) (0.00,0.00,-0.46) (0.00,0.00,-0.46)
  (0.00,0.00,-0.46) (0.18,0.00,-0.49) (0.18,0.03,-0.49) (0.18,0.06,-0.49) (0.17,0.10,-0.48) (0.16,0.13,-0.47)
  (0.14,0.17,-0.45) (0.11,0.20,-0.43) (0.08,0.22,-0.42) (0.04,0.24,-0.40) (0.00,0.24,-0.40) (-0.04,0.24,-0.40)
  (-0.08,0.22,-0.42) (-0.11,0.20,-0.43) (-0.14,0.17,-0.45) (-0.16,0.13,-0.47) (-0.17,0.10,-0.48) (-0.18,0.06,-0.49)
  (-0.18,0.03,-0.49) (-0.18,0.00,-0.49) (-0.18,-0.03,-0.49) (-0.18,-0.06,-0.49) (-0.17,-0.10,-0.48) (-0.16,-0.13,-0.47)
  (-0.14,-0.17,-0.45) (-0.11,-0.20,-0.43) (-0.08,-0.22,-0.42) (-0.04,-0.24,-0.40) (0,-0.24,-0.40) (0.04,-0.24,-0.40)
  (0.08,-0.22,-0.42) (0.11,-0.20,-0.43) (0.14,-0.17,-0.45) (0.16,-0.13,-0.47) (0.17,-0.10,-0.48) (0.18,-0.06,-0.49)
  (0.18,-0.03,-0.49) (0.18,0,-0.49) (0.37,0.00,-0.59) (0.37,0.06,-0.59) (0.36,0.13,-0.57) (0.34,0.20,-0.54)
  (0.32,0.26,-0.49) (0.28,0.33,-0.43) (0.23,0.39,-0.35) (0.16,0.44,-0.29) (0.08,0.48,-0.24) (0.00,0.49,-0.22)
  (-0.08,0.48,-0.24) (-0.16,0.44,-0.29) (-0.23,0.39,-0.35) (-0.28,0.33,-0.43) (-0.32,0.26,-0.49) (-0.34,0.20,-0.54)
  (-0.36,0.13,-0.57) (-0.37,0.06,-0.59) (-0.37,0.00,-0.59) (-0.37,-0.06,-0.59) (-0.36,-0.13,-0.57) (-0.34,-0.20,-0.54)
  (-0.32,-0.26,-0.49) (-0.28,-0.33,-0.43) (-0.23,-0.39,-0.35) (-0.16,-0.44,-0.29) (-0.08,-0.48,-0.24) (0,-0.49,-0.22)
  (0.08,-0.48,-0.24) (0.16,-0.44,-0.29) (0.23,-0.39,-0.35) (0.28,-0.33,-0.43) (0.32,-0.26,-0.49) (0.34,-0.20,-0.54)
  (0.36,-0.13,-0.57) (0.37,-0.06,-0.59) (0.37,0,-0.59) (0.51,0.00,-0.71) (0.50,0.09,-0.70) (0.49,0.18,-0.67)
  (0.47,0.27,-0.60) (0.43,0.36,-0.51) (0.38,0.46,-0.40) (0.31,0.54,-0.26) (0.22,0.61,-0.14) (0.12,0.66,-0.04)
  (0.00,0.67,-0.01) (-0.12,0.66,-0.04) (-0.22,0.61,-0.14) (-0.31,0.54,-0.26) (-0.38,0.46,-0.40) (-0.43,0.36,-0.51)
  (-0.47,0.27,-0.60) (-0.49,0.18,-0.67) (-0.50,0.09,-0.70) (-0.51,0.00,-0.71) (-0.50,-0.09,-0.70) (-0.49,-0.18,-0.67)
  (-0.47,-0.27,-0.60) (-0.43,-0.36,-0.51) (-0.38,-0.46,-0.40) (-0.31,-0.54,-0.26) (-0.22,-0.61,-0.14) (-0.12,-0.66,-0.04)
  (0,-0.67,-0.01) (0.12,-0.66,-0.04) (0.22,-0.61,-0.14) (0.31,-0.54,-0.26) (0.38,-0.46,-0.40) (0.43,-0.36,-0.51)
  (0.47,-0.27,-0.60) (0.49,-0.18,-0.67) (0.50,-0.09,-0.70) (0.51,0,-0.71) (0.65,0.00,-0.87) (0.64,0.11,-0.86)
  (0.62,0.23,-0.80) (0.60,0.34,-0.70) (0.55,0.46,-0.55) (0.49,0.58,-0.36) (0.40,0.69,-0.14) (0.28,0.78,0.06)
  (0.15,0.83,0.22) (0.00,0.85,0.27) (-0.15,0.83,0.22) (-0.28,0.78,0.06) (-0.40,0.69,-0.14) (-0.49,0.58,-0.36)
  (-0.55,0.46,-0.55) (-0.60,0.34,-0.70) (-0.62,0.23,-0.80) (-0.64,0.11,-0.86) (-0.65,0.00,-0.87) (-0.64,-0.11,-0.86)
  (-0.62,-0.23,-0.80) (-0.60,-0.34,-0.70) (-0.55,-0.46,-0.55) (-0.49,-0.58,-0.36) (-0.40,-0.69,-0.14) (-0.28,-0.78,0.06)
  (-0.15,-0.83,0.22) (0,-0.85,0.27) (0.15,-0.83,0.22) (0.28,-0.78,0.06) (0.40,-0.69,-0.14) (0.49,-0.58,-0.36)
  (0.55,-0.46,-0.55) (0.60,-0.34,-0.70) (0.62,-0.23,-0.80) (0.64,-0.11,-0.86) (0.65,0,-0.87) (0.78,0.00,-1.07)
  (0.78,0.14,-1.04) (0.76,0.28,-0.96) (0.72,0.42,-0.81) (0.67,0.56,-0.59) (0.59,0.70,-0.31) (0.48,0.83,0.01)
  (0.34,0.94,0.31) (0.18,1.01,0.54) (0.00,1.04,0.62) (-0.18,1.01,0.54) (-0.34,0.94,0.31) (-0.48,0.83,0.01)
  (-0.59,0.70,-0.31) (-0.67,0.56,-0.59) (-0.72,0.42,-0.81) (-0.76,0.28,-0.96) (-0.78,0.14,-1.04) (-0.78,0.00,-1.07)
  (-0.78,-0.14,-1.04) (-0.76,-0.28,-0.96) (-0.72,-0.42,-0.81) (-0.67,-0.56,-0.59) (-0.59,-0.70,-0.31) (-0.48,-0.83,0.01)
  (-0.34,-0.94,0.31) (-0.18,-1.01,0.54) (0,-1.04,0.62) (0.18,-1.01,0.54) (0.34,-0.94,0.31) (0.48,-0.83,0.01)
  (0.59,-0.70,-0.31) (0.67,-0.56,-0.59) (0.72,-0.42,-0.81) (0.76,-0.28,-0.96) (0.78,-0.14,-1.04) (0.78,0,-1.07)
  (0.92,0.00,-1.31) (0.91,0.16,-1.27) (0.89,0.32,-1.15) (0.85,0.49,-0.94) (0.79,0.66,-0.64) (0.70,0.83,-0.25)
  (0.57,0.98,0.19) (0.40,1.11,0.61) (0.21,1.19,0.92) (0.00,1.22,1.03) (-0.21,1.19,0.92) (-0.40,1.11,0.61)
  (-0.57,0.98,0.19) (-0.70,0.83,-0.25) (-0.79,0.66,-0.64) (-0.85,0.49,-0.94) (-0.89,0.32,-1.15) (-0.91,0.16,-1.27)
  (-0.92,0.00,-1.31) (-0.91,-0.16,-1.27) (-0.89,-0.32,-1.15) (-0.85,-0.49,-0.94) (-0.79,-0.66,-0.64) (-0.70,-0.83,-0.25)
  (-0.57,-0.98,0.19) (-0.40,-1.11,0.61) (-0.21,-1.19,0.92) (0,-1.22,1.03) (0.21,-1.19,0.92) (0.40,-1.11,0.61)
  (0.57,-0.98,0.19) (0.70,-0.83,-0.25) (0.79,-0.66,-0.64) (0.85,-0.49,-0.94) (0.89,-0.32,-1.15) (0.91,-0.16,-1.27)
  (0.92,0,-1.31)};
			\addplot3[surf, z buffer=sort, shader=faceted interp, line width=0.12pt, faceted color=black!55, opacity=0.92, mesh/cols=37, point meta={-2*x*y}] coordinates {
  (0.00,0.00,0.68) (0.00,0.00,0.68) (0.00,0.00,0.68) (0.00,0.00,0.68) (0.00,0.00,0.68) (0.00,0.00,0.68)
  (0.00,0.00,0.68) (0.00,0.00,0.68) (0.00,0.00,0.68) (0.00,0.00,0.68) (0.00,0.00,0.68) (0.00,0.00,0.68)
  (0.00,0.00,0.68) (0.00,0.00,0.68) (0.00,0.00,0.68) (0.00,0.00,0.68) (0.00,0.00,0.68) (0.00,0.00,0.68)
  (0.00,0.00,0.68) (0.00,0.00,0.68) (0.00,0.00,0.68) (0.00,0.00,0.68) (0.00,0.00,0.68) (0.00,0.00,0.68)
  (0.00,0.00,0.68) (0.00,0.00,0.68) (0.00,0.00,0.68) (0.00,0.00,0.68) (0.00,0.00,0.68) (0.00,0.00,0.68)
  (0.00,0.00,0.68) (0.00,0.00,0.68) (0.00,0.00,0.68) (0.00,0.00,0.68) (0.00,0.00,0.68) (0.00,0.00,0.68)
  (0.00,0.00,0.68) (0.26,0.00,0.61) (0.25,0.04,0.62) (0.23,0.08,0.63) (0.20,0.11,0.65) (0.16,0.14,0.67)
  (0.13,0.15,0.69) (0.09,0.16,0.70) (0.06,0.16,0.70) (0.03,0.17,0.71) (0.00,0.17,0.71) (-0.03,0.17,0.71)
  (-0.06,0.16,0.70) (-0.09,0.16,0.70) (-0.13,0.15,0.69) (-0.16,0.14,0.67) (-0.20,0.11,0.65) (-0.23,0.08,0.63)
  (-0.25,0.04,0.62) (-0.26,0.00,0.61) (-0.25,-0.04,0.62) (-0.23,-0.08,0.63) (-0.20,-0.11,0.65) (-0.16,-0.14,0.67)
  (-0.13,-0.15,0.69) (-0.09,-0.16,0.70) (-0.06,-0.16,0.70) (-0.03,-0.17,0.71) (0,-0.17,0.71) (0.03,-0.17,0.71)
  (0.06,-0.16,0.70) (0.09,-0.16,0.70) (0.13,-0.15,0.69) (0.16,-0.14,0.67) (0.20,-0.11,0.65) (0.23,-0.08,0.63)
  (0.25,-0.04,0.62) (0.26,0,0.61) (0.51,0.00,0.42) (0.50,0.09,0.44) (0.46,0.17,0.50) (0.39,0.23,0.58)
  (0.32,0.27,0.65) (0.25,0.30,0.71) (0.18,0.32,0.75) (0.12,0.33,0.77) (0.06,0.33,0.79) (0.00,0.33,0.79)
  (-0.06,0.33,0.79) (-0.12,0.33,0.77) (-0.18,0.32,0.75) (-0.25,0.30,0.71) (-0.32,0.27,0.65) (-0.39,0.23,0.58)
  (-0.46,0.17,0.50) (-0.50,0.09,0.44) (-0.51,0.00,0.42) (-0.50,-0.09,0.44) (-0.46,-0.17,0.50) (-0.39,-0.23,0.58)
  (-0.32,-0.27,0.65) (-0.25,-0.30,0.71) (-0.18,-0.32,0.75) (-0.12,-0.33,0.77) (-0.06,-0.33,0.79) (0,-0.33,0.79)
  (0.06,-0.33,0.79) (0.12,-0.33,0.77) (0.18,-0.32,0.75) (0.25,-0.30,0.71) (0.32,-0.27,0.65) (0.39,-0.23,0.58)
  (0.46,-0.17,0.50) (0.50,-0.09,0.44) (0.51,0,0.42) (0.70,0.00,0.18) (0.68,0.12,0.23) (0.63,0.23,0.34)
  (0.54,0.31,0.48) (0.45,0.37,0.62) (0.35,0.41,0.73) (0.25,0.44,0.81) (0.16,0.45,0.85) (0.08,0.45,0.88)
  (0.00,0.46,0.89) (-0.08,0.45,0.88) (-0.16,0.45,0.85) (-0.25,0.44,0.81) (-0.35,0.41,0.73) (-0.45,0.37,0.62)
  (-0.54,0.31,0.48) (-0.63,0.23,0.34) (-0.68,0.12,0.23) (-0.70,0.00,0.18) (-0.68,-0.12,0.23) (-0.63,-0.23,0.34)
  (-0.54,-0.31,0.48) (-0.45,-0.37,0.62) (-0.35,-0.41,0.73) (-0.25,-0.44,0.81) (-0.16,-0.45,0.85) (-0.08,-0.45,0.88)
  (0,-0.46,0.89) (0.08,-0.45,0.88) (0.16,-0.45,0.85) (0.25,-0.44,0.81) (0.35,-0.41,0.73) (0.45,-0.37,0.62)
  (0.54,-0.31,0.48) (0.63,-0.23,0.34) (0.68,-0.12,0.23) (0.70,0,0.18) (0.90,0.00,-0.12) (0.87,0.15,-0.05)
  (0.80,0.29,0.13) (0.69,0.40,0.36) (0.57,0.48,0.58) (0.44,0.52,0.76) (0.32,0.55,0.88) (0.21,0.57,0.96)
  (0.10,0.58,1.00) (0.00,0.58,1.02) (-0.10,0.58,1.00) (-0.21,0.57,0.96) (-0.32,0.55,0.88) (-0.44,0.52,0.76)
  (-0.57,0.48,0.58) (-0.69,0.40,0.36) (-0.80,0.29,0.13) (-0.87,0.15,-0.05) (-0.90,0.00,-0.12) (-0.87,-0.15,-0.05)
  (-0.80,-0.29,0.13) (-0.69,-0.40,0.36) (-0.57,-0.48,0.58) (-0.44,-0.52,0.76) (-0.32,-0.55,0.88) (-0.21,-0.57,0.96)
  (-0.10,-0.58,1.00) (0,-0.58,1.02) (0.10,-0.58,1.00) (0.21,-0.57,0.96) (0.32,-0.55,0.88) (0.44,-0.52,0.76)
  (0.57,-0.48,0.58) (0.69,-0.40,0.36) (0.80,-0.29,0.13) (0.87,-0.15,-0.05) (0.90,0,-0.12) (1.09,0.00,-0.50)
  (1.06,0.19,-0.40) (0.97,0.35,-0.13) (0.84,0.48,0.21) (0.69,0.58,0.54) (0.53,0.64,0.80) (0.39,0.67,0.98)
  (0.25,0.69,1.10) (0.12,0.70,1.16) (0.00,0.71,1.18) (-0.12,0.70,1.16) (-0.25,0.69,1.10) (-0.39,0.67,0.98)
  (-0.53,0.64,0.80) (-0.69,0.58,0.54) (-0.84,0.48,0.21) (-0.97,0.35,-0.13) (-1.06,0.19,-0.40) (-1.09,0.00,-0.50)
  (-1.06,-0.19,-0.40) (-0.97,-0.35,-0.13) (-0.84,-0.48,0.21) (-0.69,-0.58,0.54) (-0.53,-0.64,0.80) (-0.39,-0.67,0.98)
  (-0.25,-0.69,1.10) (-0.12,-0.70,1.16) (0,-0.71,1.18) (0.12,-0.70,1.16) (0.25,-0.69,1.10) (0.39,-0.67,0.98)
  (0.53,-0.64,0.80) (0.69,-0.58,0.54) (0.84,-0.48,0.21) (0.97,-0.35,-0.13) (1.06,-0.19,-0.40) (1.09,0,-0.50)
  (1.28,0.00,-0.96) (1.24,0.22,-0.82) (1.14,0.41,-0.45) (0.99,0.57,0.03) (0.81,0.68,0.49) (0.63,0.75,0.85)
  (0.46,0.79,1.10) (0.30,0.81,1.26) (0.15,0.83,1.34) (0.00,0.83,1.37) (-0.15,0.83,1.34) (-0.30,0.81,1.26)
  (-0.46,0.79,1.10) (-0.63,0.75,0.85) (-0.81,0.68,0.49) (-0.99,0.57,0.03) (-1.14,0.41,-0.45) (-1.24,0.22,-0.82)
  (-1.28,0.00,-0.96) (-1.24,-0.22,-0.82) (-1.14,-0.41,-0.45) (-0.99,-0.57,0.03) (-0.81,-0.68,0.49) (-0.63,-0.75,0.85)
  (-0.46,-0.79,1.10) (-0.30,-0.81,1.26) (-0.15,-0.83,1.34) (0,-0.83,1.37) (0.15,-0.83,1.34) (0.30,-0.81,1.26)
  (0.46,-0.79,1.10) (0.63,-0.75,0.85) (0.81,-0.68,0.49) (0.99,-0.57,0.03) (1.14,-0.41,-0.45) (1.24,-0.22,-0.82)
  (1.28,0,-0.96)};
			\addplot3[black, thick] coordinates {
  (0.92,0.00,-1.31) (0.92,0.08,-1.30) (0.91,0.16,-1.27) (0.91,0.24,-1.22) (0.89,0.32,-1.15) (0.88,0.41,-1.06)
  (0.85,0.49,-0.94) (0.82,0.58,-0.80) (0.79,0.66,-0.64) (0.75,0.75,-0.46) (0.70,0.83,-0.25) (0.64,0.91,-0.04)
  (0.57,0.98,0.19) (0.49,1.05,0.40) (0.40,1.11,0.61) (0.31,1.16,0.78) (0.21,1.19,0.92) (0.11,1.21,1.00)
  (0.00,1.22,1.03) (-0.11,1.21,1.00) (-0.21,1.19,0.92) (-0.31,1.16,0.78) (-0.40,1.11,0.61) (-0.49,1.05,0.40)
  (-0.57,0.98,0.19) (-0.64,0.91,-0.04) (-0.70,0.83,-0.25) (-0.75,0.75,-0.46) (-0.79,0.66,-0.64) (-0.82,0.58,-0.80)
  (-0.85,0.49,-0.94) (-0.88,0.41,-1.06) (-0.89,0.32,-1.15) (-0.91,0.24,-1.22) (-0.91,0.16,-1.27) (-0.92,0.08,-1.30)
  (-0.92,0.00,-1.31) (-0.92,-0.08,-1.30) (-0.91,-0.16,-1.27) (-0.91,-0.24,-1.22) (-0.89,-0.32,-1.15) (-0.88,-0.41,-1.06)
  (-0.85,-0.49,-0.94) (-0.82,-0.58,-0.80) (-0.79,-0.66,-0.64) (-0.75,-0.75,-0.46) (-0.70,-0.83,-0.25) (-0.64,-0.91,-0.04)
  (-0.57,-0.98,0.19) (-0.49,-1.05,0.40) (-0.40,-1.11,0.61) (-0.31,-1.16,0.78) (-0.21,-1.19,0.92) (-0.11,-1.21,1.00)
  (0,-1.22,1.03) (0.11,-1.21,1.00) (0.21,-1.19,0.92) (0.31,-1.16,0.78) (0.40,-1.11,0.61) (0.49,-1.05,0.40)
  (0.57,-0.98,0.19) (0.64,-0.91,-0.04) (0.70,-0.83,-0.25) (0.75,-0.75,-0.46) (0.79,-0.66,-0.64) (0.82,-0.58,-0.80)
  (0.85,-0.49,-0.94) (0.88,-0.41,-1.06) (0.89,-0.32,-1.15) (0.91,-0.24,-1.22) (0.91,-0.16,-1.27) (0.92,-0.08,-1.30)
  (0.92,0,-1.31)};
			\addplot3[black, thick] coordinates {
  (1.28,0.00,-0.96) (1.27,0.11,-0.92) (1.24,0.22,-0.82) (1.20,0.32,-0.65) (1.14,0.41,-0.45) (1.07,0.50,-0.21)
  (0.99,0.57,0.03) (0.90,0.63,0.27) (0.81,0.68,0.49) (0.72,0.72,0.68) (0.63,0.75,0.85) (0.54,0.77,0.98)
  (0.46,0.79,1.10) (0.38,0.80,1.19) (0.30,0.81,1.26) (0.22,0.82,1.31) (0.15,0.83,1.34) (0.07,0.83,1.36)
  (0.00,0.83,1.37) (-0.07,0.83,1.36) (-0.15,0.83,1.34) (-0.22,0.82,1.31) (-0.30,0.81,1.26) (-0.38,0.80,1.19)
  (-0.46,0.79,1.10) (-0.54,0.77,0.98) (-0.63,0.75,0.85) (-0.72,0.72,0.68) (-0.81,0.68,0.49) (-0.90,0.63,0.27)
  (-0.99,0.57,0.03) (-1.07,0.50,-0.21) (-1.14,0.41,-0.45) (-1.20,0.32,-0.65) (-1.24,0.22,-0.82) (-1.27,0.11,-0.92)
  (-1.28,0.00,-0.96) (-1.27,-0.11,-0.92) (-1.24,-0.22,-0.82) (-1.20,-0.32,-0.65) (-1.14,-0.41,-0.45) (-1.07,-0.50,-0.21)
  (-0.99,-0.57,0.03) (-0.90,-0.63,0.27) (-0.81,-0.68,0.49) (-0.72,-0.72,0.68) (-0.63,-0.75,0.85) (-0.54,-0.77,0.98)
  (-0.46,-0.79,1.10) (-0.38,-0.80,1.19) (-0.30,-0.81,1.26) (-0.22,-0.82,1.31) (-0.15,-0.83,1.34) (-0.07,-0.83,1.36)
  (0,-0.83,1.37) (0.07,-0.83,1.36) (0.15,-0.83,1.34) (0.22,-0.82,1.31) (0.30,-0.81,1.26) (0.38,-0.80,1.19)
  (0.46,-0.79,1.10) (0.54,-0.77,0.98) (0.63,-0.75,0.85) (0.72,-0.72,0.68) (0.81,-0.68,0.49) (0.90,-0.63,0.27)
  (0.99,-0.57,0.03) (1.07,-0.50,-0.21) (1.14,-0.41,-0.45) (1.20,-0.32,-0.65) (1.24,-0.22,-0.82) (1.27,-0.11,-0.92)
  (1.28,0,-0.96)};
			\draw[navy, thick] (axis cs:0,0,0) circle [radius=1.6];
			\node[font=\scriptsize, anchor=south] at (axis cs:0,0,1.75) {two of the eight sheets of $A[r]$};
		\end{axis}
		\begin{scope}[shift={($(left.south east)+(1.15,0.55)$)}]
			\fill[gray!7]  (0.32,0.24)--(5.42,0.24)--(5.42,3.3)--(0.32,3.3)--cycle;
			\fill[gray!16] (0,0)--(5.1,0)--(5.42,0.24)--(0.32,0.24)--cycle;
			\foreach \k in {4,8,12,16}{
				\draw[gray!60, dotted] (0,0.17*\k)--(0.32,0.17*\k+0.24)--(5.42,0.17*\k+0.24);
				\node[font=\scriptsize, anchor=east] at (-0.05,0.17*\k) {$\k$};}
			\stepbox{0.685}{0.999}{0.34}{gray}
			\stepbox{0.999}{1.409}{0.85}{gray}
			\stepbox{1.409}{2.060}{0.85}{crimson}
			\stepbox{2.060}{3.239}{1.53}{crimson}
			\stepbox{3.239}{3.493}{1.87}{crimson}
			\stepbox{3.493}{3.838}{1.87}{gray}
			\stepbox{3.838}{4.201}{2.21}{gray}
			\stepbox{4.201}{4.564}{2.38}{gray}
			\stepbox{4.564}{5.033}{2.72}{gray}
			\node[font=\tiny, anchor=north, inner sep=1.5pt] at (0.842,0.34) {$2$};
			\node[font=\tiny, anchor=north, inner sep=1.5pt] at (1.734,0.85) {$5$};
			\node[font=\tiny, anchor=north, inner sep=1.5pt] at (2.649,1.53) {$9$};
			\node[font=\tiny, anchor=north, inner sep=1.5pt] at (3.665,1.87) {$11$};
			\node[font=\tiny, anchor=north, inner sep=1.5pt] at (4.020,2.21) {$13$};
			\node[font=\tiny, anchor=north, inner sep=1.5pt] at (4.383,2.38) {$14$};
			\node[font=\tiny, anchor=north, inner sep=1.5pt] at (4.798,2.72) {$16$};
			\draw[-{Stealth}, thick] (0,0)--(5.75,0) node[below, font=\footnotesize]{$\log t$};
			\draw[-{Stealth}, thick] (0,0)--(0,3.35) node[above, font=\footnotesize]{$n_L(t)$};
			\draw[thick] (1.409,-0.07)--(1.409,0.07) node[below=4pt, font=\scriptsize]{$\log s$};
			\draw[thick] (3.493,-0.07)--(3.493,0.07) node[below=4pt, font=\scriptsize]{$\log r$};
			\node[font=\footnotesize, anchor=south] at (2.9,3.42) {points of $A$ on one line $L$};
		\end{scope}
		\node[draw=navy!60, fill=white, rounded corners=3pt, inner sep=6pt, font=\footnotesize, align=center]
		(form) at ($(left.south)+(0,-2.55)$)
		{$\displaystyle n_\nu(t)=t^{-2(n-1)}\!\int_{A[t]}\nu\,\upsilon^{\,n-1}$\\[7pt]
			$\displaystyle N_\nu(r)=\int_s^r n_\nu(t)\,\frac{dt}{t}$\\[7pt]
			$n_\nu(t)$ = mean of $n_L(t)$ over all\\ complex lines $L$ through $0$};
		\coordinate (BR) at ($(left.south east)+(1.15,-4.6)$);
		\begin{axis}[at={(BR)}, anchor=south west, width=5.75cm, height=3.7cm, scale only axis,
			xmin=-0.8, xmax=1.25, ymin=0, ymax=18.5, axis lines=left, axis line style={-{Stealth[length=2mm]}},
			xlabel={$\log t$}, ylabel={$n_\nu(t)$}, xlabel style={at={(axis description cs:1,0)}, anchor=north east, yshift=-1pt},
			ylabel style={yshift=-6pt}, xtick={-0.288,0.470}, xticklabels={$\log s$,$\log r$}, ytick={0,4,8,12,16},
			tick label style={font=\scriptsize}, label style={font=\footnotesize}, clip=false]
			\addplot[draw=none, fill=crimson!22] coordinates {(-0.288,0)
  (-0.288,5.262) (-0.255,5.545) (-0.222,5.808) (-0.189,6.053) (-0.156,6.283) (-0.123,6.498)
  (-0.090,6.701) (-0.057,6.984) (-0.024,7.426) (0.009,7.845) (0.042,8.243) (0.075,8.624)
  (0.108,8.998) (0.141,9.366) (0.174,9.675) (0.206,9.952) (0.239,10.207) (0.272,10.442)
  (0.305,10.662) (0.338,10.867) (0.371,11.061) (0.404,11.243) (0.437,11.415) (0.470,11.577)  (0.470,0)} -- cycle;
			\addplot[gray, densely dotted, thick] coordinates {(-0.8,16) (1.25,16)};
			\addplot[navy!75, thick, dashed] coordinates {
  (-0.800,0.000) (-0.551,0.000) (-0.551,2.000) (-0.437,2.000) (-0.437,5.000) (-0.051,5.000)
  (-0.051,9.000) (0.378,9.000) (0.378,11.000) (0.596,11.000) (0.596,13.000) (0.728,13.000)
  (0.728,14.000) (0.860,14.000) (0.860,16.000) (1.250,16.000)};
			\addplot[crimson, very thick] coordinates {
  (-0.800,0.000) (-0.782,0.000) (-0.747,0.186) (-0.713,0.557) (-0.678,0.864) (-0.644,1.230)
  (-0.609,1.775) (-0.575,2.224) (-0.541,2.623) (-0.506,2.985) (-0.472,3.316) (-0.437,3.621)
  (-0.403,4.002) (-0.368,4.449) (-0.334,4.822) (-0.299,5.155) (-0.265,5.459) (-0.231,5.740)
  (-0.196,6.000) (-0.162,6.243) (-0.127,6.470) (-0.093,6.684) (-0.058,6.965) (-0.024,7.428)
  (0.010,7.865) (0.045,8.280) (0.079,8.676) (0.114,9.070) (0.148,9.441) (0.183,9.754)
  (0.217,10.036) (0.251,10.295) (0.286,10.534) (0.320,10.757) (0.355,10.966) (0.389,11.161)
  (0.424,11.346) (0.458,11.519) (0.492,11.684) (0.527,11.840) (0.561,11.988) (0.596,12.129)
  (0.630,12.263) (0.665,12.391) (0.699,12.514) (0.734,12.631) (0.768,12.743) (0.802,12.851)
  (0.837,12.955) (0.871,13.054) (0.906,13.150) (0.940,13.242) (0.975,13.331) (1.009,13.417)
  (1.043,13.500) (1.078,13.579) (1.112,13.656) (1.147,13.731) (1.181,13.803) (1.216,13.872)
  (1.250,13.940)};
			\node[font=\footnotesize] at (axis cs:0.12,3.2) {$N_\nu(r)$};
			\node[font=\scriptsize, crimson, anchor=north west] at (axis cs:0.62,12.2) {mean $n_\nu(t)$};
			\node[font=\scriptsize, navy, anchor=south east] at (axis cs:0.36,11.3) {$n_L(t)$};
		\end{axis}
	\end{tikzpicture}
	\caption{Counting in several variables, for $f(z_1,z_2)=z_1^2+z_2$ on $\mathbb C^2$ and the eight-point set $S$ of
		Section~2, so that $A=f^{-1}(S)$ consists of the sheets $z_2=a_j-z_1^2$. Top left: the two sheets with $a_j$ real, in the
		ball $\|z\|\le r$ of $\mathbb C^2=\mathbb R^4$; the axes are $\operatorname{Re}z_1$, $\operatorname{Im}z_1$, $\operatorname{Re}z_2$
		(vertical) and the colour is $\operatorname{Im}z_2$, from negative (green) to positive (orange). Top right: the number
		$n_L(t)$ of points of $A$ with $\|z\|\le t$ on the line $L=\{z_1=z_2\}$; steps closer than $2\%$ are drawn as one, and
		the part over $[\log s,\log r]$ is red. Bottom right:
		the area integral $n_\nu(t)$ is continuous (solid), while $n_L(t)$ jumps (dashed); both tend to $16$. The shaded area over
		$[\log s,\log r]$ is $N_\nu(r)$.}
	\label{fig:valence}
\end{figure}
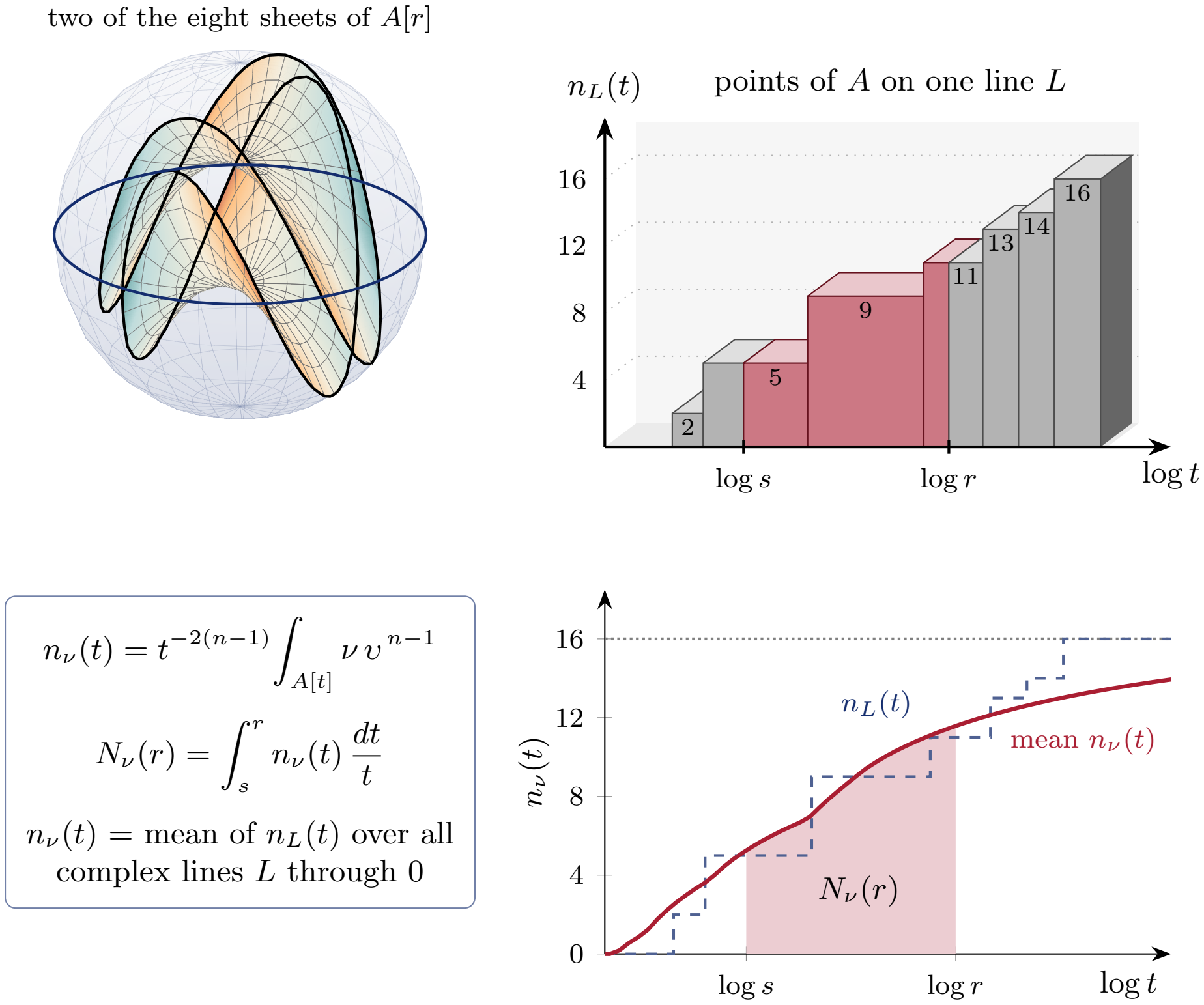

Figure~\ref{fig:valence} compares $n_\nu(t)$ on $\mathbb C^2$ with the one-variable counting function on a complex line.

\noindent
	Let $f\not\equiv 0$ be meromorphic on $\mathbb{C}^n(R)$. The \emph{proximity function} is
	\begin{align*}
		m(r, f)=\int_{\mathbb{C}^n\langle r\rangle} \log^+ |f|\;\sigma \geq  0,
	\end{align*}
	and the \emph{characteristic function} is $T(r,f)=m(r,f)+N(r,f)$. We recall (see \cite[pp.~15]{HY1})
	\begin{align*}
		T\left(r,\frac{1}{f}\right)=T(r,f)-\int_{\mathbb{C}^n\langle s\rangle} \log |f|\;\sigma.
	\end{align*}
	Put $m(r,a;f)=m(r,f)$ if $a=\infty$ and $m(r,a;f)=m\big(r,\frac{1}{f-a}\big)$ if $a\in\mathbb C$. For $a\in\mathbb{C}$ the First Main Theorem reads
	\[m(r,a;f)+N(r,a;f)=T(r,f) + O(1),\]
	where $O(1)$ is bounded for large $r$. In words: whatever the value $a$, the \emph{mass} of $f$ near $a$ splits between how
	closely $f$ approaches $a$ on spheres ($m$) and how often it hits $a$ ($N$), and the total is the same for every $a$.

	\smallskip
	\noindent
	A closed subset $A\subset G\subset \mathbb{C}^n$ is called \emph{analytic} if for each $a\in A$ there exist finitely many holomorphic functions
	$f_1,\ldots,f_l$ on a neighborhood $N(a)$ with
	$A\cap N(a)=\{z\in N(a):f_1(z)=\cdots=f_l(z)=0\}.$
	If these can be chosen with $df_1(a),\ldots,df_l(a)$ linearly independent, $a$ is a \emph{regular point} of $A$; otherwise $a$ is
	\emph{singular}. Let $S(A)$ be the set of singular points and $R(A)=A\backslash S(A)$; if $S(A)=\varnothing$, $A$ is \emph{regular}. Zero sets of
	holomorphic functions are analytic by definition.
	
	\smallskip
	\noindent
	A property holds \emph{generically} if it holds outside an analytic subset of strictly smaller dimension. For a meromorphic $f$ on $\mathbb{C}^n$
	there exist holomorphic $g,h$ with $\dim g^{-1}(\{0\})\cap h^{-1}(\{0\})\leq n-2$ and $f = g/h$; hence common zero factors of $g$ and $h$
	can be cancelled generically.
	
	\smallskip
	\noindent
	Let $S(f)=\{g:\mathbb{C}^n\to\mathbb{P}^1\ \text{meromorphic}:\ \parallel T(r,g)=o(T(r,f))\}$, where $\parallel$ means that the relation holds
	outside a set of finite measure in $\mathbb{R}^+=(0,+\infty)$.

\section {{\bf Auxiliary lemmas}}
\noindent
The following result is the Second Main Theorem.
\begin{lem}\label{l3} \emph{\cite[Lemma 1.2]{HY1}} Let $f:\mathbb{C}^n\to\mathbb{P}^1$ be a non-constant meromorphic function and let $a_1,a_2,\ldots,a_q$ be different points in $\mathbb{P}^1$. Then
\begin{align*} \parallel\; (q-2)T(r,f)\leq \sideset{}{_{j=1}^{q}}{\sum} \ol N(r,a_j;f)+O(\log (rT(r,f))).\end{align*}
\end{lem}

\begin{lem}\label{l4} \emph{\cite[Theorem 1.26]{HLY1}} Let $f:\mathbb{C}^n\to\mathbb{P}^1$ be a non-constant meromorphic function. Let $R(z,w)=\frac{A(z,w)}{B(z,w)}$ be a rational function of $w$ with meromorphic coefficients in $\mathbb C^n$, and put $R_f(z)=R(z,f(z))$. Then
\begin{align*} \parallel\;T\left(r, R_f\right)=\max \{p, q\} T(r, f)+O\Big(\sideset{}{_{j=0}^{p}}{\sum}T(r, a_j)+\sideset{}{_{j=0}^{q}}{\sum}T(r, b_j)\Big).\end{align*}
Here $A(z,w)=\sum_{j=0}^p a_j(z)w^j$ and $B(z,w)=\sum_{j=0}^q b_j(z)w^j$ are coprime polynomials in $w$.
\end{lem}

\begin{lem}\label{l2}\emph{\cite[Lemma 1.37]{HLY1}} Let $f:\mathbb{C}^n\to\mathbb{P}^1$ be a non-constant meromorphic function and let $I=(i_1,i_2,\ldots,i_n)\in \mathbb{Z}^n_+$. Then for any $\varepsilon>0$, we have
\begin{align*}
\parallel\;m\left(r,\partial^I(f)/f\right)\leq |I|\log^+T(r,f)+|I|(1+\varepsilon)\log^+\log T(r,f)+O(1)
\end{align*}
where $\parallel$ indicates that the inequality holds only outside a set of finite measure on $\mathbb{R}^+$.
\end{lem}

\noindent
For meromorphic functions $f_0, \ldots, f_m$ in $\mathbb{C}^n$, we denote its Wronskian determinant by
\begin{align*}\mathbf{W}\left(f_0, \ldots, f_m\right)=\mathbf{W}_{\nu_1 \cdots \nu_m}\left(f_0, \ldots, f_m\right)=\left|\begin{array}{llll}
f_0 & f_1 & \cdots & f_m \\
\partial^{\nu_1} f_0 & \partial^{\nu_1} f_1 & \cdots & \partial^{\nu_1} f_m \\
\ldots \ldots & \ldots & \ldots \ldots & \ldots \ldots \\
\partial^{\nu_m} f_0 & \partial^{\nu_m} f_1 & \cdots & \partial^{\nu_m} f_m
\end{array}\right|.\end{align*}

\noindent
We first recall the following lemma on basic properties of the generalized Wronskian.
\begin{lem}\label{l1a}\emph{\cite[Lemma 1.39]{HLY1}} Let $f_0,f_1,\ldots,f_m$ be linearly independent meromorphic functions in $\mathbb{C}^n$. Write $f=(f_0,f_1,\ldots,f_m)$. Then there are multi-indices $\nu_i\in \mathbb{Z}^n_+(i=1,\ldots,m)$ such that $0<|\nu_i|\leq i$ and $f,\partial^{\nu_1}f,\ldots,\partial^{\nu_m}f$ are linearly independent over $\mathbb{C}$.
\end{lem}

\noindent
If $f_0, f_1, \ldots, f_m$ are linearly independent, then $\mathbf{W}\left(f_0, \ldots, f_m\right) \not \equiv 0$ for the multi-indices $\nu_i \in \mathbb{Z}_{+}^n$ in Lemma \ref{l1a}.

\begin{lem}\label{l6}\emph{\cite{BM-BKMS-2026}} Let $f:\mathbb{C}^n\to \mathbb{P}^1$ and $g:\mathbb{C}^n\to \mathbb{P}^1$ be two non-constant meromorphic functions such that $cF=P(f)$ and $cG=P(g)$, where $P(w)$ is defined as in (\ref{as1}) and $c(\neq 0,1)$ is a finite complex number.
Suppose that $F_1=F$, $F_2=\frac{F-1}{G-1}$ and $F_3=-GF_2$ are linearly independent.
Then for $R>\rho>r>r_0$, we have
\begin{align*} \parallel\;T(r,F)\leq& \sideset{}{_{j=1}^{3}}{\sum}N(r,0;F_j)-N(r,F_2)-N(r,F_3)+N(r,\mathbf{W})
-N(r,0;\mathbf{W})+m(r,f)\\&+m(r,g)-m(r,1;f)-m(r,1;g)+l\log\left\lbrace \Big(\frac{\rho}{r}\Big)^{2n-1}\frac{T(R)}{\rho-r}\right\rbrace+O(1),\end{align*}
where $T(r)=\max\{T(r,f),T(r,g)\}$, $\mathbf{W}=\mathbf{W}_{\nu_1\nu_{2}}(F_1,F_2,F_3)\not\equiv 0$ is the Wronskian determinant and $|\nu_i|>0$ for $i=1,2$ such that $2\leq l=|\nu_1|+|\nu_{2}|\leq 3$.
\end{lem}

\begin{lem}\label{l6a}\emph{\cite{BM-BKMS-2026}} Let $f:\mathbb{C}^n\to \mathbb{P}^1$ and $g:\mathbb{C}^n\to \mathbb{P}^1$ be two non-constant meromorphic functions such that $cF=P(f)$ and $cG=P(g)$, where $P(w)$ is defined as in (\ref{as1}) and $c(\neq 0,1)$ is a finite complex number.
Suppose that $G_1=G$, $G_2=\frac{G-1}{F-1}$ and $G_3=-FG_2$ are linearly independent.
Then for $R>\rho>r>r_0$, we have
\begin{align*} \parallel\;T(r,G)\leq& \sideset{}{_{j=1}^{3}}{\sum}N(r,0;G_j)-N(r,G_2)-N(r,G_3)+N(r,\mathbf{W})
-N(r,0;\mathbf{W})+m(r,f)\\&+m(r,g)-m(r,1;f)-m(r,1;g)+l\log\left\lbrace \Big(\frac{\rho}{r}\Big)^{2n-1}\frac{T(R)}{\rho-r}\right\rbrace+O(1),\end{align*}
where $T(r)=\max\{T(r,f),T(r,g)\}$, $\mathbf{W}=\mathbf{W}_{\nu_1\nu_{2}}(G_1,G_2,G_3)\not\equiv 0$ is the Wronskian determinant and $|\nu_i|>0$ for $i=1,2$ such that $2\leq l=|\nu_1|+|\nu_{2}|\leq 3$.
\end{lem}

\begin{lem}\label{l7}\emph{\cite{FR1}} Let $f:\mathbb{C}^n\to \mathbb{P}^1$ and $g:\mathbb{C}^n\to \mathbb{P}^1$ be two non-constant meromorphic functions and let $m\geq 6$ be an integer. If
\begin{align*} &\frac{(m-1)(m-2)}{2}f^m-m(m-2) f^{m-1}+\frac{m(m-1)}{2} f^{m-2}\\\equiv& \frac{(m-1)(m-2)}{2}g^m-m(m-2)g^{m-1}+\frac{m(m-1)}{2} g^{m-2},\end{align*}
then $f\equiv g$.
\end{lem}

\begin{lem}\label{l5}  Let $f:\mathbb{C}^n\to \mathbb{P}^1$ and $g:\mathbb{C}^n\to \mathbb{P}^1$ be two non-constant meromorphic functions, $m\geq 8$ be an integer and let $c\neq 0,1$ be a finite complex number. Also let $S=\{z:P(z)-c=0\}$, where $P(w)$ is defined as in (\ref{as1}).
If $E_f(S)=E_g(S)$ and $\ol {E}_f(\{\infty\})=\ol {E}_g(\{\infty\})$, then one of the following holds:
\begin{enumerate}
\item[\emph{(i)}] $F\equiv G$;
\item[\emph{(ii)}] $(m-1)\ol N(r,f)\leq 3(T(r,f)+T(r,g))+o(T(r,f))+o(T(r,g)).$
\end{enumerate}
\end{lem}

\begin{proof} Let $F_1=(F-1)/F$ and $G_1=(G-1)/G$. We consider the following two cases.
\smallskip
	
\noindent
{\bf Case 1.} Assume that $F_1$ and $G_1$ are linearly independent. Obviously $F\not\equiv G$. By Lemma \ref{l1a}, there
is $i\in \mathbb{Z}[1,n]$ such that the Wronskian determinant 
\[W(F_1,G_1)=\left|\begin{array}{ll} F_1&G_1\\\partial_{z_i}(F_1)&\partial_{z_i}(G_1)\end{array}\right|\not\equiv 0,\]
i.e.,
\begin{align*} \frac{(F-1)(G-1)}{FG}\left(\frac{\partial_{z_i}(G)}{G(G-1)}-\frac{\partial_{z_i}(F)}{F(F-1)}\right)\not\equiv 0.\end{align*}
Define 
\begin{align}
\label{sm1} V=\frac{\partial_{z_i}(F)}{F(F-1)}-\frac{\partial_{z_i}(G)}{G(G-1)}.
\end{align}
Obviously $V\not\equiv 0$. Since $E_f(S)=E_g(S)$ and $\ol {E}_f(\{\infty\})=\ol {E}_g(\{\infty\})$, from (\ref{as3}), we conclude that $F$, $G$ share $1$ and $f$, $g$ share $\infty$ IM.
\smallskip

\noindent
Define $I=I_{F_1}\cup I_{G_1}$ and
\[\mathbb{S}=\sideset{}{_{a\in\{0,1,\infty\}}}{\bigcup}(\operatorname{supp}\mu_{F_1}^a)_s\cup(\operatorname{supp}\mu_{G_1}^a)_s,\]
where $A_s$ denotes the set of singular points of the analytic set $A$. 
 
\noindent
First we prove the following inequality
\begin{align}\label{sm2}(m-1)\ol N(r,f)\leq N(r,0;V).\end{align}
 
\noindent
Choose $z_0 \in \mathbb{C}^n\backslash (I \cup \mathbb{S})$. 
Suppose $\mu_f^{\infty}(z_0) = k_1 > 0$.  Since $\ol {E}_f(\{\infty\})=\ol {E}_g(\{\infty\})$, we may assume that $\mu_g^{\infty}(z_0) = k_2 > 0$. Clearly $\mu_F^{\infty}(z_0)=mk_1 > 0$ and  $\mu_G^{\infty}(z_0)=mk_2>0$. 
Since $z_0 \notin \mathbb{S}$, there exists a holomorphic coordinate system
$(U; \varphi_1, \ldots, \varphi_n)$ around $z_0$ in $\mathbb{C}^n\backslash(I \cup \mathbb{S})$ such that  
$U \cap \operatorname{supp}\mu_F^{\infty} = \{ z \in U \mid \varphi_1(z) = 0 \}$,
$\varphi_j(z_0) = 0$, $j = 1, \ldots, n$
(see Lemma 2.3 in \cite{FL1}).  See Figure~\ref{fig:local}. Thus, a bi holomorphic coordinate transformation $z_j=z_j(\varphi_1, \ldots, \varphi_n)$, $j=1, \ldots, n$ near $0$ exists such that $z_0=z(0)=(z_1(0), \ldots, z_n(0))$. So we can write
\begin{align*}
F = \varphi_1^{-mk_1}\hat{F}(\varphi_1, \ldots, \varphi_n)\;\;\text{and}\;\;
G = \varphi_1^{-mk_2}\hat{G}(\varphi_1, \ldots, \varphi_n),
\end{align*}
where $\hat{F}$ and $\hat{G}$ are holomorphic and non-vanishing on $\operatorname{supp}\mu_F^{\infty}$. Then we have
\begin{align*}
\partial_{z_i}(F)= \sum_{j=1}^n \frac{\partial F}{\partial \varphi_j}\frac{\partial \varphi_j}{\partial z_i}
= -\frac{mk_1}{\varphi_1^{mk_1+1}}\hat{F}\frac{\partial \varphi_1}{\partial z_i}
+\frac{1}{\varphi_1^{mk_1}} \sum_{j=1}^n \frac{\partial \hat{F}}{\partial \varphi_j}\frac{\partial \varphi_j}{\partial z_i},
\end{align*}
which means $\mu^{\infty}_{\partial_{z_i}(F)}(z_0)\leq mk_1+1$. Consequently
\begin{align}\label{sm4}\mu^{0}_{\partial_{z_i}(F)/F(F-1)}(z_0)\leq mk_1-1.\end{align}
Similarly, we have
\begin{align}\label{sm5}\mu^{0}_{\partial_{z_i}(G)/G(G-1)}(z_0)\leq mk_2-1.\end{align}
In view of \eqref{sm4} and \eqref{sm5}, we deduce from \eqref{sm1} that $z_0$ is a zero of $V$ of multiplicity at least $m-1$ and so $(m-1)\mu_{f,1}^\infty(z_0)\leq \mu_{V}^0(z_0)$. Therefore \eqref{sm2} holds.
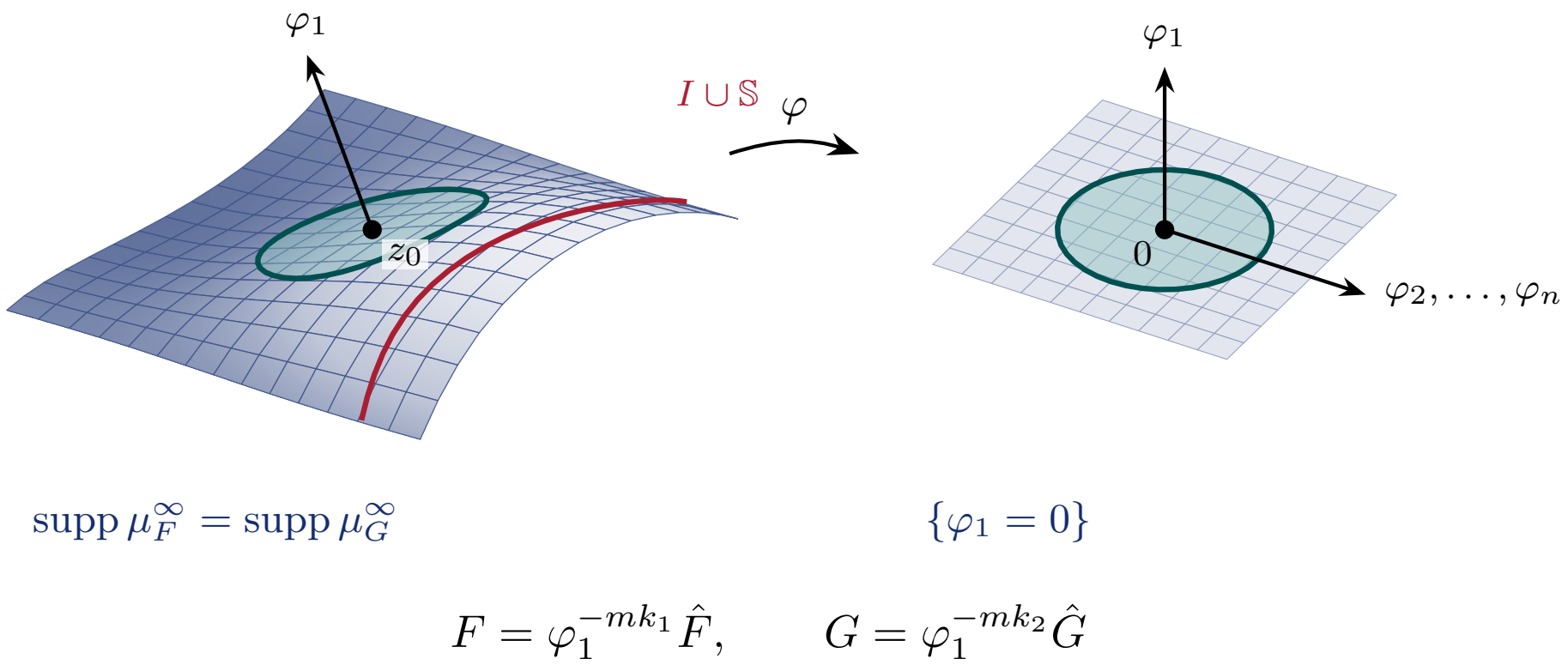
\begin{figure}[H]
	\centering
	\begin{tikzpicture}[declare function={
			ax(\u,\v) = \u+0.22*sin(70*\v);
			ay(\u,\v) = \v-0.12*sin(80*\u);
			az(\u,\v) = 0.45*sin(65*\u)*cos(55*\v)-0.12*\v*\v;
		}]
		\begin{axis}[spacefig, name=A, width=8.6cm, view={30}{34}, axis equal image,
			xmin=-1.5, xmax=1.5, ymin=-1.4, ymax=1.4, zmin=-0.6, zmax=1.1,
			colormap={s}{color=(navy!75) color=(navy!30) color=(navy!8)},
			domain=-1.4:1.4, y domain=-1.4:1.4, samples=15, samples y=15]
			\addplot3[surf, z buffer=sort, shader=faceted interp, line width=0.25pt, faceted color=navy!80, opacity=0.9]
			({ax(x,y)},{ay(x,y)},{az(x,y)});
			\addplot3[crimson, very thick, domain=-1.4:1.4, samples=25, samples y=0] ({ax(1.05+0.12*sin(120*x),x)},{ay(1.05+0.12*sin(120*x),x)},{az(1.05+0.12*sin(120*x),x)+0.015});
			\addplot3[teal!70!black, very thick, domain=0:360, samples=41, samples y=0, fill=teal!45, fill opacity=0.45]
			({ax(0.6*cos(x),0.6*sin(x))},{ay(0.6*cos(x),0.6*sin(x))},{az(0.6*cos(x),0.6*sin(x))+0.015});
			\draw[-{Stealth[length=2mm]}, thick] (axis cs:0,0,0) -- (axis cs:-0.45,0.05,1.0) node[above, font=\scriptsize]{$\varphi_1$};
			\addplot3[only marks, mark=*, mark size=1.9pt, black] coordinates {(0,0,0)};
			\node[font=\scriptsize, anchor=north west, inner sep=1pt, fill=white, fill opacity=0.75, text opacity=1, xshift=2pt, yshift=-2pt] at (axis cs:0,0,0) {$z_0$};
			\node[font=\footnotesize, navy] at (axis cs:0,-1.75,-0.95) {$\operatorname{supp}\mu_F^{\infty}=\operatorname{supp}\mu_G^{\infty}$};
			\node[font=\scriptsize, crimson, anchor=south] at (axis cs:1.45,1.35,0.42) {$I\cup\mathbb S$};
		\end{axis}
		\begin{axis}[spacefig, name=B, at={(A.east)}, anchor=west, xshift=6mm, width=8.6cm, view={30}{34}, axis equal image,
			xmin=-1.5, xmax=1.5, ymin=-1.4, ymax=1.4, zmin=-0.6, zmax=1.1,
			domain=-0.95:0.95, y domain=-0.95:0.95, samples=11, samples y=11]
			\addplot3[surf, z buffer=sort, shader=flat, fill=navy!12, draw=navy!45, line width=0.2pt] ({x},{y},{0});
			\addplot3[teal!70!black, very thick, domain=0:360, samples=41, samples y=0, fill=teal!45, fill opacity=0.45]
			({0.6*cos(x)},{0.6*sin(x)},{0});
			\draw[-{Stealth[length=2mm]}, thick] (axis cs:0,0,0) -- (axis cs:0,0,1.1) node[above, font=\scriptsize]{$\varphi_1$};
			\draw[-{Stealth[length=2mm]}, thick] (axis cs:0,0,0) -- (axis cs:1.3,0,0) node[right, font=\scriptsize]{$\varphi_2,\dots,\varphi_n$};
			\addplot3[only marks, mark=*, mark size=1.9pt, black] coordinates {(0,0,0)};
			\node[font=\scriptsize, anchor=north east, inner sep=2.5pt] at (axis cs:0,0,0) {$0$};
			\node[font=\footnotesize, navy] at (axis cs:0,-1.75,-0.95) {$\{\varphi_1=0\}$};
		\end{axis}
		\draw[-{Stealth[length=2.4mm]}, thick] ($(A.east)+(0mm,3mm)$) to[bend left=18] node[above, font=\footnotesize]{$\varphi$} ($(B.west)+(4mm,3mm)$);
		\node[font=\small] at ($(A.south)!0.5!(B.south)+(0,-9mm)$) {$F=\varphi_1^{-mk_1}\hat F,\qquad G=\varphi_1^{-mk_2}\hat G$};
	\end{tikzpicture}
	\caption{Local coordinates near $z_0\notin I\cup\mathbb S$. The common pole hypersurface of $F$ and $G$ (left) is straightened to
		$\{\varphi_1=0\}$ (right); the green region is the coordinate neighbourhood of $z_0$ in it. The exceptional set $I\cup\mathbb S$
		has codimension at least $2$ in $\mathbb C^n$ and is avoided. Only $\varphi_1$ enters the pole orders $mk_1$ and $mk_2$.}
	\label{fig:local}
\end{figure}

\noindent
Next we prove the following inequality
\begin{align}\label{sm6} N(r,V)\leq \ol N(r,0;F)+\ol N(r,0;G).\end{align}

\noindent
Choose $z_0 \in \mathbb{C}^n\backslash (I \cup \mathbb{S})$. 

\noindent
Let $\mu_F^0(z_0)=l>0$. Since $z_0 \notin \mathbb{S}$, there exists a holomorphic coordinate system
$(U; \varphi_1, \ldots, \varphi_n)$ around $z_0$ in $\mathbb{C}^n\backslash(I \cup \mathbb{S})$ such that  
$U \cap \operatorname{supp}\mu_F^{0} = \{ z \in U \mid \varphi_1(z) = 0 \}$,
$\varphi_j(z_0) = 0$, $j = 1, \ldots, n$. Thus, a biholomorphic coordinate transformation $z_j=z_j(\varphi_1, \ldots, \varphi_n)$, $j=1, \ldots, n$ near $0$ exists such that $z_0=z(0)=(z_1(0), \ldots, z_n(0))$. So we can write
$F = \phi_1^{l}\tilde{F}(\varphi_1, \ldots, \varphi_n)$,
where $\tilde{F}$ is holomorphic and non-vanishing on $\operatorname{supp}\mu_F^{0}$. Then we have
\begin{align*}
\frac{\partial F}{\partial z_i} = \sum_{j=1}^n \frac{\partial F}{\partial \varphi_j}\frac{\partial \varphi_j}{\partial z_i}
= l \varphi_1^{l-1}\tilde{F}\frac{\partial \varphi_1}{\partial z_i}
+ \varphi_1^l \sum_{j=1}^n \frac{\partial \tilde{F}}{\partial \varphi_j}\frac{\partial \varphi_j}{\partial z_i}.
\end{align*}
which means $\mu^{0}_{\partial_{z_i}(F)}(z_0)\leq l-1$. Consequently
\begin{align}\label{sm7}\mu^{\infty}_{\partial_{z_i}(F)/F(F-1)}(z_0)\leq 1\leq \mu_{F,1}^0(z_0).\end{align}

\noindent
Let $\mu_G^0(z_0)>0$. Similarly, we can prove that
\begin{align}\label{sm8}\mu^{\infty}_{\partial_{z_i}(G)/G(G-1)}(z_0)\leq \mu_{G,1}^0(z_0).\end{align}

\noindent
Let $\mu_F^1(z_0)>0$. Since $\operatorname{supp} \mu_F^1=\operatorname{supp}\mu_G^1$, we have $\mu_G^1(z_0)>0$.
By the given condition, we get $\mu^1_F(z_0)=\mu^1_G(z_0)$. In view of \eqref{sm7} and \eqref{sm8}, we deduce from \eqref{sm1} that $\mu^{\infty}_U(z_0)\leq \mu_{F,1}^0(z_0)+\mu_{G,1}^0(z_0)$. Therefore \eqref{sm6} holds.

\noindent
In view of the first main theorem and Lemma \ref{l2}, we deduce from  \eqref{sm2} and \eqref{sm6} that 
\begin{align*}(m-1)\ol N(r,f)\leq N(r,0;U)\leq& T(r,U)+O(1)\\=&N(r,U)+m(r,U)\\\leq&
\ol N(r,0;F)+\ol N(r,0;G)+o(T(r,F))+o(T(r,G))\\\leq&
3(T(r,f)+T(r,g))+o(T(r,f))+o(T(r,g)).
\end{align*}\vspace{1mm}
{\bf Case 2.} Assume that $F_1$ and $G_1$ are linearly dependent.  Since $F_1$ and $G_1$ are non-constant, there exist $c_1\neq 0$ and $c_2\neq 0$ such that $c_1F_1+c_2G_1=0$. Then $\frac{c_1}{c_2}\frac{1}{F}+\frac{1}{G}=1+\frac{c_1}{c_2}$. If $c_1=-c_2$, we have $F\equiv G$. Next suppose $c_1\neq -c_2$ and so
\begin{align}\label{sm9} f_1+f_2=1,\end{align}
where $f_1=\frac{c_1}{c_1+c_2}\frac{1}{F}$ and $f_2=\frac{c_2}{c_1+c_2}\frac{1}{G}$. In view of Lemmas \ref{l3} and \ref{l4}, we deduce from \eqref{sm9} that
\begin{align*}
mT(r,f)=T(r,f_1)+O(1)\leq& \ol N(r,f_1)+\ol N(r,0;f_1)+\ol N(r,1;f_1)+o(T(r,f_1))\\\leq&
\ol N(r,f_1)+\ol N(r,0;f_1)+\ol N(r,0;f_2)+o(T(r,f_1))+o(T(r,f_2))\\\leq&
4T(r,f)+3T(r,g)+o(T(r))\leq 7T(r)+o(T(r)).
\end{align*}
Similarly, we have $mT(r,g)\leq 7T(r)+o(T(r))$. Therefore $mT(r)\leq 7T(r)+o(T(r))$, which contradicts the fact that $m\geq 8$.
\end{proof}

\section {{\bf Proof of Theorem \ref{t2.1}}} 
\noindent
Figure~\ref{fig:tree} shows the structure of the proof.

\begin{figure}[ht]
	\centering
	\begin{tikzpicture}[
		box/.style={rectangle, rounded corners=3pt, draw=navy, thick, fill=sand,
			align=flush center, font=\footnotesize, inner sep=4pt},
		good/.style={box, draw=teal, fill=teal!12, text width=3.0cm, minimum height=2.8cm},
		bad/.style={box, draw=crimson, fill=crimson!10, text width=3.0cm, minimum height=2.8cm},
		arr/.style={-{Stealth[length=2.2mm]}, thick, navy}]
		\node[box, text width=6cm] (root) at (0,0) {Are $F-1$ and $G-1$ linearly dependent?};
		\node[box, text width=5cm] (c1) at (-3.6,-1.8) {\textbf{Case 1: yes}\\ $G-1=d(F-1)$};
		\node[box, text width=5cm] (c2) at (3.6,-1.8) {\textbf{Case 2: no}\\ study $F_1,F_2,F_3$};
		\node[good] (l1) at (-5.4,-4.2) {$d=1$.\\ Then $F\equiv G$, so $f\equiv g$ by Lemma~\ref{l7}.};
		\node[bad] (l2) at (-1.8,-4.2) {$d\neq 1$.\\ $mT(r)\le 7T(r)+o(T(r))$,\\ a contradiction.};
		\node[bad] (l3) at (1.8,-4.2) {Sub-case 2.1: $F_1,F_2,F_3$ dependent.\\ Then $G=\frac{AF+B}{CF+D}$, which gives a contradiction.};
		\node[bad] (l4) at (5.4,-4.2) {Sub-case 2.2: $F_1,F_2,F_3$ independent.\\ $mT(r)\le \frac{6(m+2)}{m-1}T(r)+o(T(r))$, a contradiction for $m\ge 9$.};
		\draw[arr] (root.south) -- (c1.north);
		\draw[arr] (root.south) -- (c2.north);
		\draw[arr] (c1.south) -- (l1.north);
		\draw[arr] (c1.south) -- (l2.north);
		\draw[arr] (c2.south) -- (l3.north);
		\draw[arr] (c2.south) -- (l4.north);
	\end{tikzpicture}
	\caption{Structure of the proof of Theorem~\ref{t2.1}. Green: the conclusion $f\equiv g$. Red: a contradiction. The proof of Theorem~\ref{t2.2} follows the same tree; only the last constant changes to $\frac{6(m+1)}{m-1}$.}
	\label{fig:tree}
\end{figure}
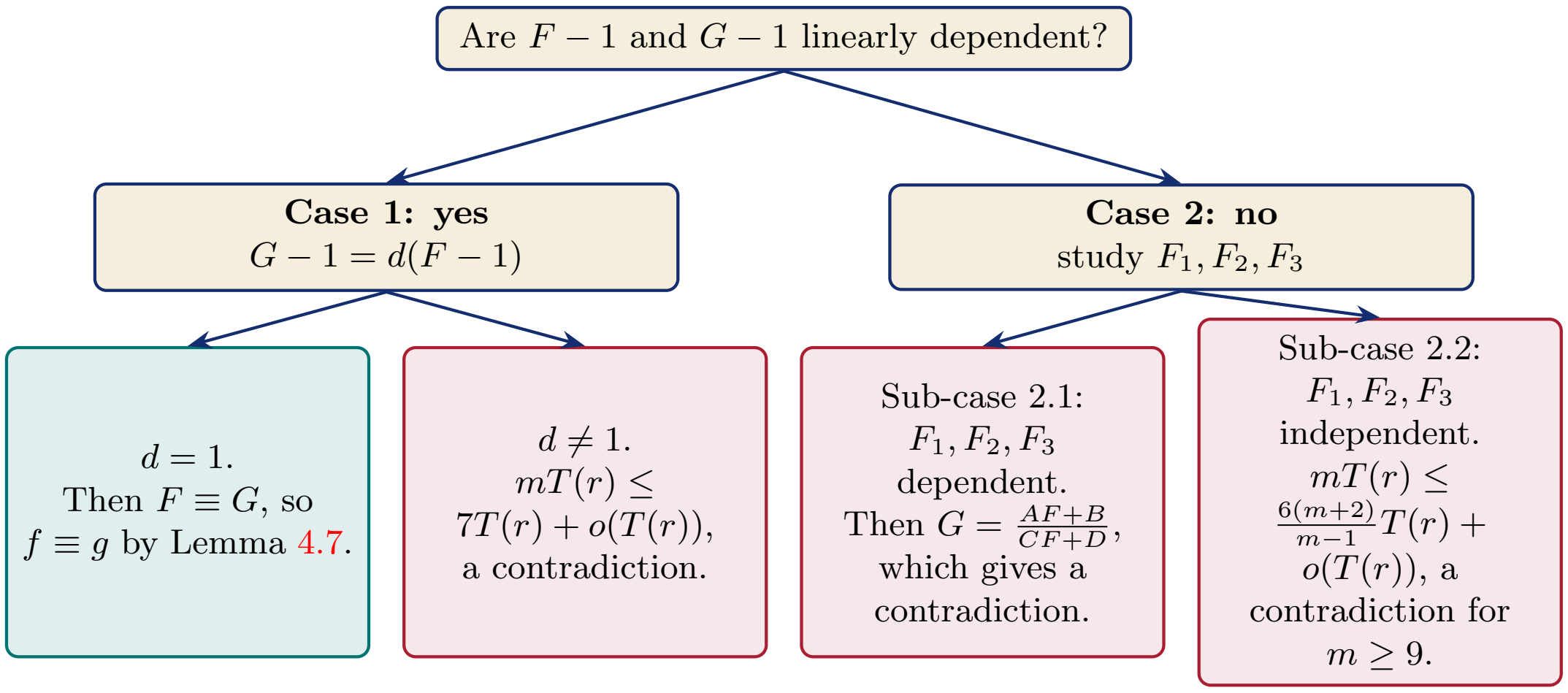
\begin{proof} Set $S=\left\lbrace w: P(w)=c\right\rbrace$, where $P(w)$ is defined as in (\ref{as1}).  
Since $E(S,f)=E(S,g)$ and $\ol {E}_f(\{\infty\})=\ol {E}_g(\{\infty\})$, from (\ref{as3}), we conclude that $F$, $G$ share $1$ CM and $f$, $g$ share $\infty$ IM. By Lemma \ref{l4}, we get 
\begin{align}\label{as4} 
\parallel\;T(r,F)=mT(r,f)+O(1)\;\;\text{and}\;\;\parallel\;T(r,G)=mT(r,g)+O(1).
\end{align}

\noindent 
Now we consider following two cases.

\noindent
{\bf Case 1.} Let $F-1$ and $G-1$ be linearly dependent. Since $F$ and $G$ are non-constant, there exist $c_1\neq 0$ and $c_2\neq 0$ such that $c_1(F-1)+c_2(G-1)=0$. Then
\begin{align}\label{rbb1} G-1=d(F-1),\end{align}
where $d=-\frac{c_1}{c_2}$. If $d=1$, then $F\equiv G$ and so by Lemma \ref{l7}, we get $f\equiv g$. Next let $d\neq 1$. Then (\ref{rbb1}) gives 
$\parallel \ol N\big(r,0;G\big)=\ol N\big(r,\frac{d-1}{d};F\big)$ and so by Lemma \ref{l3}, (\ref{as1a}) and (\ref{as4}), we get
\begin{align*} \parallel\; mT(r,f)+O(1)=&T(r,F)\\\leq& \ol N(r,0;F)+\ol N(r,F)+\ol N\Big(r,\frac{d-1}{d};F\Big)+o(T(r,F))\\\leq&
\ol N(r,F)+\ol N(r,0;F)+\ol N(r,0;G)+o(T(r,f))\\
\leq& \ol N(r,f)+\ol N(r,0;f)+\ol N(r,0;g)+\ol N(r,0;(f-\alpha_1)(f-\alpha_2))\nonumber\\&+\ol N(r,0;(g-\alpha_1)(g-\alpha_2))+o(T(r,f))\nonumber\\\leq&
7T(r)+o(T(r)).\end{align*}

\noindent
Similarly, we have $\parallel mT(r,g)+O(1)\leq 7T(r)+o(T(r))$.
Consequently $\parallel mT(r)+O(1)\leq 7T(r)+o(T(r))$, which contradicts the fact that $m\geq 8$.\par

\noindent
{\bf Case 2.} Let $F-1$ and $G-1$ be linearly independent. Obviously $F\not\equiv G$. Suppose 
\begin{align}\label{rbb2} F_1=F,\;\;F_2=\frac{F-1}{G-1}\;\;\text{and}\;\;F_3=-GF_2.\end{align}

\noindent
We now consider following two sub-cases.

\noindent
{\bf Sub-case 2.1.} Let $F_1$, $F_2$ and $F_3$ be linearly dependent. Then there exists $(c_1,c_2,c_3)\in\mathbb{C}^3\backslash\{0\}$ such that $c_1F_1+c_2F_2+c_3F_3=0$. Let us take $c_1-c_2=A$, $c_2=B$, $c_1-c_3=C$ and $c_3=D$. Then we have
\begin{align}\label{rbb17} G\equiv \frac{AF+B}{CF+D}.\end{align}
Clearly $AD-BC\neq 0$. Applying Lemma \ref{l4} to (\ref{rbb17}), we obtain 
\begin{align}\label{rbb18} \parallel\;mT(r,g)=mT(r,f)+O(1).\end{align}

\noindent
Following sub-cases are now considered.\par

\noindent
{\bf Sub-case 2.1.1.} Let $AC\neq 0$. Then from (\ref{rbb17}), we get $G-\frac{A}{C}=\frac{B-AD/C}{CF+D}$. Clearly 
$\parallel \ol{N}\big(r,A/C;G\big)=\ol N(r,F)$ and so
using Lemmas \ref{l3}, \ref{l4}, (\ref{as1a}) and (\ref{rbb18}), we get  
\begin{align*} \parallel\;mT(r,g)+O(1)\leq& \ol{N}(r,G)+\ol N(r,A/C;G)+\ol N(r,0;G)+o(T(r,G))\nonumber\\
=& \ol N(r,F)+\ol N(r,G)+\ol N(r,0;G)+o(T(r,g))\\\leq&
T(r,f)+4T(r,g)+o(T(r,g))\\\leq&
5T(r,g)+o(T(r,g)),\end{align*}
which is impossible since $m\geq 8$.

\noindent
{\bf Sub-case 2.1.2.} Let $A\neq 0$ and $C=0$. Then from (\ref{rbb17}), we have $G\equiv (AF+B)/D$. 

\noindent
Let $B\neq 0$. Clearly $\parallel \ol N(r,B/D;G)=\ol N(r,0;F)$ and so
using Lemmas \ref{l3}, \ref{l4}, (\ref{as1a}) and (\ref{rbb18}), we get 
\begin{align*} \parallel\;mT(r,g)+O(1)\leq& \ol N(r,G)+\ol N(r,B/D;G)+\ol N(r,0;G)+o(T(r,g))\nonumber\\
=& \ol N(r,G)+\ol N(r,0;F)+\ol N(r,0;G)+o(T(r,g))\\\leq& 7T(r,g)+o(T(r,g)),\end{align*}
which is impossible since $m\geq 8$.

\noindent
Let $B=0$. Then $G\equiv AF/D.$ First we suppose $1$ is not a Picard exceptional value of $F$. Since $F$ and $G$ share $1$ CM, it follows that there exists $\hat z\in\mathbb{C}^n$ such that $F(\hat z)=1$ and $G(\hat z)=1$. Since $G\equiv AF/D$, we have $A/D=1$ and so $F\equiv G$, which is impossible. Next we suppose $1$ is a Picard exceptional value of $F$.
Using Lemmas \ref{l3}, \ref{l4} and (\ref{as1a}), we get 
\begin{align*} \parallel\;mT(r,f)+O(1)\leq \ol N(r,F)+\ol N(r,0;F)+o(T(r,f))\leq 4T(r,f)+o(T(r,f)),\end{align*}
which is impossible since $m\geq 8$.

\noindent
{\bf Sub-case 2.1.3.} Let $A=0$ and $C\neq 0$. Then $G\equiv B/(CF+D)$. 

\noindent
Let $D\neq 0$. Clearly $\parallel \ol N\big(r,B/D;G\big)=\ol N(r,0;F)$ and so
using Lemmas \ref{l3}, \ref{l4}, (\ref{as1a}) and (\ref{rbb18}), we get 
\begin{align*} \parallel\;mT(r,g)+O(1)\leq& \ol N(r,G)+\ol N\big(r,B/D;G\big)+\ol N(r,0;G)+o(T(r,f))\nonumber\\
=& \ol N(r,G)+\ol N(r,0;F)+\ol N(r,0;G)+0(T(r,f))\\\leq&
7T(r,g)+o(T(r,g)),\end{align*}
which is impossible since $m\geq 8$.

\noindent
Let $D=0$. Then $G=B/CF$. 

\noindent
First we suppose $1$ is not a Picard exceptional value of $F$. Clearly there exists $\hat z\in\mathbb{C}^n$ such that $F(\hat z)=1$ and $G(\hat z)=1$. Since $G=B/CF$, we have $B/C=1$ and so $FG\equiv 1$, i.e.,
\begin{align}\label{rbb19} \frac{(m-1)^2(m-2)^2}{4}f^{m-2}(f-\alpha_1)(f-\alpha_2)g^{m-2}(g-\alpha_1)(g-\alpha_2)\equiv c^2.\end{align}

\noindent
Since $\ol{E}_f(\{\infty\})=\ol{E}_g(\{\infty\})$, it follows from \eqref{rbb19} that $\ol N(r,0;f)=0$ and $\ol N(r,\alpha_i;f)=0$ for $i=1,2$.
Then using Lemma \ref{l3}, we get
\begin{align*} \parallel\;T(r,f)\leq& \ol N(r,0;f)+\ol N(r,\alpha_1;f)+\ol N(r,\alpha_2;f)+o(T(r,f))=o(T(r,f)),\end{align*}
which is impossible.

\noindent
Next we suppose $1$ is a Picard exceptional value of $F$.
Using Lemmas \ref{l3}, \ref{l4} and (\ref{as1a}), we get 
\begin{align*} \parallel\;mT(r,f)+O(1)\leq \ol N(r,F)+\ol N(r,0;F)+o(T(r,f))\leq 4T(r,f)+o(T(r,f)),\end{align*}
which is impossible since $m\geq 8$.

\noindent
{\bf Sub-case 2.2.} Let $F_1$, $F_2$ and $F_3$ be linearly independent. Clearly (\ref{rbb2}) gives $F_1+F_2+F_3=1$ and so by Lemma \ref{l6}, we have 
\begin{align}\label{rbb3} \parallel\; T(r,F)\leq &N(r,F_1)+\sideset{}{_{k=1}^{3}}{\sum} \Big\lbrace N(r,0;F_k)-N(r,F_k)\Big\rbrace+ N(r,\mathbf{W})- N(r,0;\mathbf{W})\\&+m(r,f)+m(r,g)-m(r,1;f)-m(r,1;g)\nonumber\\&
+(|\nu_1|+|\nu_2|)\log \left\lbrace \Big(\frac{\rho}{r}\Big)^{2m-1}\frac{T(R)}{\rho-r} \right\rbrace+ O(1)\nonumber,
\end{align}
where $|\nu_i|>0$ for $i=1,2$ such that $2\leq |\nu_1|+|\nu_2|\leq 3$ 
and
\begin{align*} \mathbf{W}= \begin{vmatrix} F_1&F_2&F_3\\
\partial^{\nu_1}F_1&\partial^{\nu_1}F_2&\partial^{\nu_1}F_3\\
\partial^{\nu_2}F_1&\partial^{\nu_2}F_2&\partial^{\nu_2}F_3
\end{vmatrix}.
\end{align*}

\noindent
Since $F_1+F_2+F_3=1$, we have
\begin{align}\label{rbb4} \mathbf{W}=\partial^{\nu_1}F_1 \partial^{\nu_2}F_2 - \partial^{\nu_1}F_2 \partial^{\nu_2}F_1 \end{align}
and
\begin{align}\label{rbb5} \mathbf{W}=\partial^{\nu_1}F_3 \partial^{\nu_2}F_1 - \partial^{\nu_1}F_1 \partial^{\nu_2}F_3.\end{align}

\noindent
Note that 
\begin{align}\label{rbb8a1} F_3=\frac{-1}{c}((cG-1)F_2+F_2)=\frac{-1}{c}(F_4+F_2),\end{align}
where $F_4=(cG-1)F_2$ and so from (\ref{as3}), we get
\begin{align}\label{rbb8a2} F_4=(cG-1)F_2=(P(g)-1)F_2.\end{align}

\noindent
Now from (\ref{rbb4}), (\ref{rbb5}) and (\ref{rbb8a1}), we have
\begin{align}\label{rbb8a3} (c-1)\mathbf{W}=-\partial^{\nu_1}F_4\partial^{\nu_2}F_1+\partial^{\nu_1}F_1\partial^{\nu_2}F_4.\end{align}
Clearly from (\ref{rbb2}) and (\ref{rbb8a2}), we get
\begin{align}\label{rbb6b}\partial_{z_i}F_4=\frac{(G-1)\left(c(F-1)\partial_{z_i} G+(cG-1)\partial_{z_i}F\right)-(cG-1)(F-1)\partial_{z_i} G}{(G-1)^2}.\end{align}

\noindent
We now prove the following inequality
\begin{align}\label{rbb8}\mu:=\sideset{}{_{k=1}^{3}}{\sum}\mu_{F_k}^0-\mu_{F_2}^{\infty}-\mu_{F_3}^\infty+\mu_{\mathbf{W}}^\infty-\mu_{\mathbf{W}}^0\leq \mu_{F,2}^0+\mu_{G,2}^0+3\mu_{F,1}^\infty-\mu^1_f-\mu^1_g:=\nu.\end{align}

\noindent
Note that generically, we have 
\begin{align}\label{rbb8a}\mu_{F_2}^0=\max\{\mu_{G}^{\infty}-\mu^{\infty}_F,0\}\;\text{and}\;\mu_{F_2}^{\infty}=\max\{\mu_{F}^{\infty}-\mu^{\infty}_G,0\}.\end{align}

\noindent
Define $I=I_F\cup I_G\cup I_{F_2}\cup I_{F_3}$ and
\[\mathbb{S}=\sideset{}{_{a\in\{0,1,\infty\}}}{\bigcup}(\operatorname{supp}\mu_F^a)_s\cup(\operatorname{supp}\mu_G^a)_s,\]
where $A_s$ denotes the set of singular points of the analytic set $A$. It suffices to prove (\ref{rbb8}) 
on $\mathbb{C}^n\backslash(I\cup \mathbb{S})$, since $\dim (I\cup \mathbb{S})\leq n-2$. Take $z_0\in \mathbb{C}^n-(I\cup \mathbb{S})$.

\noindent
First suppose $\mu_F^1(z_0)>0$. Since $\operatorname{supp} \mu_F^1=\operatorname{supp}\mu_G^1$, we have $\mu_G^1(z_0)>0$.
By the given condition, we get $\mu^1_F(z_0)=\mu^1_G(z_0)$. Also $\mu^1_f(z_0)=0$ and $\mu^1_g(z_0)=0$. Therefore $\mu(z_0)\leq 0$ and so inequality (\ref{rbb8}) holds.

\noindent
Next suppose $\mu_F^1(z_0)=0$. Then $\mu_G^1(z_0)=0$. 
Now we will prove the inequality (\ref{rbb8}) by distinguishing following sub-cases.\par

\noindent
{\bf Sub-case 2.2.1.} Let $\mu_{F,1}^\infty(z_0)=\mu_{G,1}^\infty(z_0)=0$. In this case, from (\ref{rbb8a}), we have $\mu(z_0)=\mu^0_{F_1}(z_0)+\mu^0_{F_3}(z_0)-\mu_{\mathbf{W}}^0(z_0)=\mu_F^0(z_0)+\mu_G^0(z_0)-\mu_{\mathbf{W}}^0(z_0)$. We know that $|\nu_i|>0$ for $i=1,2$ such that $2\leq |\nu_1|+|\nu_2|\leq 3$. For the sake of simplicity, we may assume that $\partial^{\nu_1}=\partial_{z_i}$ for some $i\in\mathbb{Z}[1,n]$. First suppose $|\nu_2|=1$. Let $\partial^{\nu_2}=\partial_{z_j}$ for some $j\in\mathbb{Z}[1,n]$. In this case, from (\ref{rbbb6a}), we deduce that if $\mu^1_f(z_0)>0$, then $z_0$ is a zero of both $\partial_{z_i}F_1$ and $\partial_{z_j}F_1$ of multiplicity at least $2$. Next suppose $|\nu_2|=2$. By Corollary 1.40 \cite{HLY1} and the remark after
Lemma 1.41 \cite{HLY1}, we may assume $\partial^{\nu_2}=\partial_{z_j}\partial_{z_i}$ for some $j\in\mathbb{Z}[1,n]$.
In this case, from (\ref{rbbb6a}) and (\ref{rbbb6b}), we deduce that if $\mu^1_f(z_0)>0$, then $z_0$ is a zero of $\partial_{z_i}F_1$ and $\partial_{z_j}\partial_{z_i}F_1$ of multiplicities at least $2$ and $1$ respectively. Consequently, generically we have
\begin{align}\label{rbb6a} 2\mu^1_f\leq \mu^0_{\partial_{z_i}F_1}\;\;\text{and}\;\;\mu^1_f\leq\mu^0_{\partial_{z_j}\partial_{z_i}F_1}.\end{align}

\noindent
Therefore from (\ref{rbb5}) and (\ref{rbb6a}), we generically have 
\begin{align*}\mu_{\mathbf{W}}^0(z_0)\geq &\mu_{F_1}^0(z_0)-\mu_{F_1,2}^0(z_0)+\mu_{F_3}^0(z_0)-\mu_{F_3,2}^0(z_0)+\mu^1_f(z_0)\\
=& \mu_F^0(z_0)-\mu_{F,2}^0(z_0)+\mu_G^0(z_0)-\mu_{G,2}^0(z_0)+\mu^1_f(z_0).\end{align*}

\noindent
On the other hand from (\ref{as2}) and (\ref{as3}), we have $cG-1=(g-1)^3Q_{m-3}(g)$. Again we get $\partial_{z_i}G=\frac{m(m-1)(m-2)}{2c}(g-1)^2g^{m-3}\partial_{z_i}(g)$. 
Now from (\ref{rbb6b}), we see that if $\mu^1_g(z_0)>0$, then $z_0$ is a zero of $\partial_{z_i}(F_4)$ of multiplicity at least $2$ and so $z_0$ is also a zero of $\partial_{z_j}\partial_{z_i}(F_4)$ of multiplicity at least $1$. Therefore we have generically
\begin{align}\label{rbb6c} 2\mu^1_g\leq \mu^0_{\partial_{z_i}F_4}\;\;\text{and}\;\;\mu^1_g\leq\mu^0_{\partial_{z_j}\partial_{z_i}F_4}.\end{align}
Now from (\ref{rbb8a3}), (\ref{rbb6a}) and (\ref{rbb6c}), we generically have
\begin{align*}\mu_{\mathbf{W}}^0(z_0)\geq \mu_F^0(z_0)-\mu_{F,2}^0(z_0)+\mu^1_f(z_0)+\mu^1_g(z_0).\end{align*}

\noindent
Consequently
\begin{align*}\mu_{\mathbf{W}}^0(z_0)\geq \mu_F^0(z_0)-\mu_{F,2}^0(z_0)+\mu_G^0(z_0)-\mu_{G,2}^0(z_0)+\mu^1_f(z_0)+\mu^1_g(z_0).\end{align*}

\noindent
Hence $\mu(z_0)\leq \mu_{F,2}^0(z_0)+\mu_{G,2}^0(z_0)-\mu^1_f(z_0)-\mu^1_g(z_0)=\nu(z_0)$ and so inequality (\ref{rbb8}) holds.\par
\smallskip

\noindent
{\bf Sub-case 2.2.2.} Let $\mu_{F,1}^{\infty}(z_0)=\mu_{G,1}^{\infty}(z_0)>0$. In this case, we have 
\begin{align}\label{rbb15}\mu(z_0)=\mu_{F_2}^0(z_0)-\mu_{F_2}^{\infty}(z_0)-\mu_{F_3}^{\infty}(z_0)+\mu_{\mathbf{W}}^{\infty}(z_0)-\mu_{\mathbf{W}}^0(z_0).\end{align}

\noindent
Let $\mu_F^{\infty}(z_0)=\mu_G^{\infty}(z_0)$. Now from (\ref{rbb2}), we have
$\mu_{F_2}^0(z_0)=\mu_{F_2}^{\infty}(z_0)=0$. Then from (\ref{rbb4}), we get $\mu_{\mathbf{W}}^{0}(z_0)=0$ and
$\mu_{\mathbf{W}}^{\infty}(z_0) \leq \mu_F^{\infty}(z_0)+2$.
Since $\mu_{F_3}^{\infty}(z_0)=\mu_F^{\infty}(z_0)$, from (\ref{rbb15}), we have
\[\mu(z_0) \leq-\mu_F^{\infty}(z_0)+\mu_{\mathbf{W}}^{\infty}(z_0)-+\mu_{\mathbf{W}}^{0}(z_0) \leq 2 \leq \mu_{F, 1}^{\infty}(z_0)+\mu_{G, 1}^{\infty}(z_0)< 3\mu_{F, 1}^{\infty}(z_0)\leq \nu(z_0),\]
which shows that inequality (\ref{rbb8}) holds.\par
\smallskip

\noindent
Let $\mu_F^{\infty}(z_0)<\mu_G^{\infty}(z_0)$. Then from (\ref{rbb4}), we have either
\[\mu_{\mathbf{W}}^{\infty}(z_0) \leq 2 \mu_F^{\infty}(z_0)-\mu_G^{\infty}(z_0)+3\;\;\text {if}\; \mu_{\mathbf{W}}^0(z_0)=0\]
or
\[\mu_{\mathbf{W}}^0(z_0) \geq \mu_G^{\infty}(z_0)-2 \mu_F^{\infty}(z_0)-3\;\;\text {if}\;\;
\mu_{\mathbf{W}}^{\infty}(z_0)=0.\]

\noindent
Therefore in either case, we must have
\begin{align*}
\mu(z_0)=\mu_G^{\infty}(z_0)-2 \mu_F^{\infty}(z_0)+\mu_{\mathbf{W}}^{\infty}(z_0)-\mu_{\mathbf{W}}^0(z_0)\leq 3 \leq 3\mu_{F, 1}^{\infty}(z_0)\leq \nu(z_0),
\end{align*}
which shows that inequality (\ref{rbb8}) holds.
\smallskip

\noindent
Let $\mu_F^{\infty}(z_0)>\mu_G^{\infty}(z_0)$. Then from (\ref{rbb4}), we get
$\mu_{\mathbf{W}}^{\infty}(z_0) \leq 2 \mu_F^{\infty}(z_0)-\mu_G^{\infty}(z_0)+3$
and hence 
\[\mu(z_0)=\mu_G^{\infty}(z_0)-2 \mu_F^{\infty}(z_0)+\mu_{\mathbf{W}}^{\infty}(z_0)\leq 3 \leq 3\mu_{F, 1}^{\infty}(z_0)\leq \nu(z_0),\]
which shows that inequality (\ref{rbb8}) holds.

\noindent
The preceding discussion establishes that inequality \eqref{rbb8} holds; consequently, we conclude that
\begin{align}\label{rbb16} &\parallel\;N(r,F_1)+\sideset{}{_{k=1}^{3}}{\sum}\Big\lbrace N(r,0;F_k)-N(r,F_k)\Big\rbrace+ N(r,\mathbf{W})- N(r,0;\mathbf{W})\\\leq&
N_2(r,0;F)+N_2(r,0;G)+3\ol N(r, F)-N(r,1;f)-N(r,1;g).\nonumber
\end{align}

\noindent
Now using first main theorem, Lemmas \ref{l4}, \ref{l5}, (\ref{as1a}), (\ref{rbb3}) and (\ref{rbb16}), we get 
\begin{align}\label{rbb16a} & \parallel\;mT(r,f)+O(1)\\=&T(r, F)\nonumber\\\leq& N_2(r,0;F)+N_2(r,0;G)+3\ol N(r,f)-N(r,1;f)-N(r,1;g)\nonumber\\&+m(r,f)+m(r,g)-m(r,1;f)-m(r,1;g)+o(T(r))\nonumber\\\leq&
3\frac{m+2}{m-1}\left(T(r,f)+T(r,g)\right)+o(T(r))\leq 6\frac{m+2}{m-1}T(r)+o(T(r))\nonumber.\end{align}

\noindent
Let $G_1=G$, $G_2=\frac{G-1}{F-1}$ and $G_3=-FG_2$. If $G_1$, $G_2$ and $G_3$ are linearly dependent, then proceeding in the same way as done in the proof of Sub-case 2.1, we get a contradiction. Next we suppose that $G_1$, $G_2$ and $G_3$ are linearly independent. In this case, one can easily prove that
\begin{align}\label{rbb16x} &\parallel\;N(r,G_1)+\sideset{}{_{k=1}^{3}}{\sum}\Big\lbrace N(r,0;G_k)-N(r,G_k)\Big\rbrace+ N(r,\mathbf{W})- N(r,0;\mathbf{W})\\\leq&
N_2(r,0;F)+N_2(r,0;G)+3\ol N(r, g)-N(r,1;f)-N(r,1;g),\nonumber\end{align}
where $\mathbf{W}=\mathbf{W}_{\nu_1\nu_{2}}(G_1,G_2,G_3)\not\equiv 0$.
Now using first main theorem, Lemmas \ref{l4}, \ref{l6a}, \ref{l5}, (\ref{as1a}) and (\ref{rbb16x}), we get 
\[mT(r,g)+O(1)\leq 6\frac{m+2}{m-1}T(r)+o(T(r))\]
and so from (\ref{rbb16a}), we obtain 
\[mT(r)+O(1)\leq 6\frac{m+2}{m-1}T(r)+o(T(r)),\]
 which contradicts the fact that $m\geq 9$.
\end{proof}

\section {{\bf Proof of Theorem \ref{t2.2}}} 
\begin{proof} Set $S=\left\lbrace z: P(w)=c\right\rbrace$, where $P(w)$ is defined as in (\ref{as1}).  
Since $E(S,f)=E(S,g)$ and $E_f(\{\infty\})=E_g(\{\infty\})$, from (\ref{as3}), we conclude that $F$, $G$ share $1$ and $f$, $g$ share $\infty$ CM.

\noindent 
Now we consider following two cases.

\noindent
{\bf Case 1.} Let $F-1$ and $G-1$ be linearly dependent. Proceeding in the same manner as in the proof of Case 1 of Theorem \ref{t2.1}, we get $f\equiv g$.

\noindent
{\bf Case 2.} Let $F-1$ and $G-1$ be linearly independent. Clearly $F\not\equiv G$. \noindent
We now consider following two sub-cases.

\noindent
{\bf Sub-case 2.1.} Let $F_1$, $F_2$ and $F_3$ be linearly dependent, where $F_1$, $F_2$ and $F_3$ are defined by \eqref{rbb2}. By an argument similar to that in Sub-case 2.1 of Theorem \ref{t2.1}, we get a contradiction.

\noindent
{\bf Sub-case 2.2.} Let $F_1$, $F_2$ and $F_3$ be linearly independent. Following the argument in Sub-case 2.2 of Theorem \ref{t2.1} gives
\begin{align}\label{rbb16c} \parallel\;mT(r,f)+O(1)=&T(r, F)\\\leq& N_2(r,0;F)+N_2(r,0;G)+2\ol N(r,f)-N(r,1;f)-N(r,1;g)\nonumber\\&+m(r,f)+m(r,g)-m(r,1;f)-m(r,1;g)+o(T(r))\nonumber\\\leq&
6\frac{m+1}{m-1}T(r)+o(T(r))\nonumber.\end{align}

\noindent
Let $G_1=G$, $G_2=\frac{G-1}{F-1}$ and $G_3=-FG_2$. If $G_1$, $G_2$ and $G_3$ are linearly dependent, then proceeding in the same way as done in the proof of Sub-case 2.1, we get a contradiction. Next we suppose that $G_1$, $G_2$ and $G_3$ are linearly independent. In this case, one can easily prove that
\[mT(r,g)+O(1)\leq 6\frac{m+1}{m-1}T(r)+o(T(r))\]
and so from (\ref{rbb16c}), we obtain 
\[mT(r)+O(1)\leq 6\frac{m+1}{m-1}T(r)+o(T(r)),\]
 which contradicts the fact that $m\geq 8$.
 \begin{rem}
 	The proofs end with $mT(r)\le \kappa(m)\,T(r)+o(T(r))$, where
 	$\kappa(m)=\frac{6(m+2)}{m-1}$ in Theorem~\ref{t2.1} and $\kappa(m)=\frac{6(m+1)}{m-1}$ in Theorem~\ref{t2.2}.
 	This is a contradiction exactly when $m>\kappa(m)$. Since $m-1>0$:
 	\begin{align*}
 		m>\tfrac{6(m+1)}{m-1}&\iff m^2-7m-6>0\iff m>\tfrac{7+\sqrt{73}}{2}\approx 7.77,\\
 		m>\tfrac{6(m+2)}{m-1}&\iff m^2-7m-12>0\iff m>\tfrac{7+\sqrt{97}}{2}\approx 8.42.
 	\end{align*}
 	Hence $m\ge 8$ in Theorem~\ref{t2.2} and $m\ge 9$ in Theorem~\ref{t2.1}.
 \end{rem}
 
\end{proof}

\vspace{0.1in}

\noindent
{\bf Compliance of Ethical Standards:}\par

\noindent
{\bf Conflict of Interest.} The authors declare that there is no conflict of interest regarding the publication of this paper.\par

\noindent
{\bf Data availability statement.} Data sharing not applicable to this article as no data sets were generated or analysed during the current study.

\end{document}